\documentclass[11pt]{article}
\ifdefined\pdfglyphtounicode
  \IfFileExists{glyphtounicode-cmex.tex}{\input{glyphtounicode-cmex.tex}}{}
\fi
\usepackage[T1]{fontenc}
\usepackage[utf8]{inputenc}
\usepackage{lmodern}
\usepackage{amsmath,amssymb,amsthm,mathtools,mathrsfs}
\usepackage[margin=1.05in]{geometry}
\usepackage{microtype,booktabs,longtable,array,enumitem}
\usepackage{xcolor}
\usepackage{tikz}
\usepackage{hyperref}
\hypersetup{colorlinks=true,linkcolor=blue!45!black,citecolor=blue!45!black,urlcolor=blue!45!black,pdfauthor={Tian Huang},pdftitle={Correlations and exact coincidences of geodesic lengths on random hyperbolic surfaces}}
\usepackage[nameinlink,noabbrev]{cleveref}
\newtheorem{theorem}{Theorem}[section]
\newtheorem{proposition}[theorem]{Proposition}
\newtheorem{lemma}[theorem]{Lemma}
\newtheorem{corollary}[theorem]{Corollary}
\theoremstyle{definition}
\newtheorem{definition}[theorem]{Definition}
\numberwithin{equation}{section}
\newcommand{\TV}{\mathrm{TV}}
\newcommand{\WP}{\mathrm{WP}}
\newcommand{\Sym}{\operatorname{Sym}}

\newcommand{\E}{\mathbb E}
\newcommand{\R}{\mathbb R}
\newcommand{\Z}{\mathbb Z}

\newcommand{\1}{\mathbf 1}
\newcommand{\dd}{\,\mathrm d}
\newcommand{\sg}{\mathrm{sg}}
\newcommand{\cc}{\mathrm{cc}}
\newcommand{\loc}{\mathrm{loc}}
\DeclareMathOperator{\arcosh}{arcosh}
\DeclareMathOperator{\arsinh}{arsinh}
\setlist{topsep=4pt,itemsep=2pt}

\title{Correlations and exact coincidences\\
of geodesic lengths on random hyperbolic surfaces}
\author{Tian Huang}
\date{}
\begin{document}
\maketitle
\begin{abstract}
We compute the first correction to Poisson statistics for pairs of
geodesic lengths on random closed hyperbolic surfaces. We use normalized
Weil--Petersson measure and count primitive closed geodesics up to
reversal. As the genus \(g\) grows, the second factorial cumulant
measure is \(g^{-1}\kappa_1+O_b(g^{-2})\) in total variation on each
fixed window \((0,b]^2\). One term in \(\kappa_1\) has a strictly
negative continuous density. The other is a positive measure arising
from pairs of pants and one-holed tori.

For a Borel set \(I\subseteq(0,b]\), let \(C_I\) count ordered pairs
of distinct geodesics with a common length in \(I\). Restricting the
expansion to the diagonal gives \(\mathbb E_g C_I=c(I)/g+O_b(g^{-2})\),
where \(c(I)=\kappa_1(\{(x,x):x\in I\})\).
The measure \(c\) is absolutely continuous with support
\([2\arcosh 3,\infty)\). Below \(2\arcosh 5\) we compute its density
explicitly from pairs of figure-eights on one-holed tori.

We determine \(\mathbb P_g(C_I\in A)\) to first order, uniformly in
\(I\) and \(A\subseteq\{1,2,\ldots\}\). Counting each contributing
subsurface once gives \(\mathbb P_g(C_I>0)=p(I)/g+O_b(g^{-2})\).
Since \(C_I/2\) counts unordered pairs, \(p(I)\le c(I)/2\).
We prove that the inequality is strict precisely when
\(I\cap(2\arcosh(3\sqrt2),\infty)\) has positive Lebesgue measure.
Different cuts of one torus can then yield distinct repeated lengths in \(I\).
\end{abstract}
\tableofcontents
\section{Introduction and main results}\label{sec:intro}

Let \(X\) be a closed oriented hyperbolic surface of genus \(g\),
sampled from \(\mathcal M_g\) according to normalized Weil--Petersson
(WP) measure. We count primitive closed geodesics up to reversal.
Mirzakhani and Petri \cite[Theorem~4.1]{MP} proved that the counts
in disjoint bounded length intervals converge jointly to independent
Poisson random variables as \(g\to\infty\).

The limiting Poisson process has intensity density \eqref{eq:m0},
so almost surely no length occurs twice.
Yet on an embedded one-holed torus with geodesic boundary, the
hyperelliptic involution exchanges two figure-eights of equal length
\cite[proof of Lemma~2.8]{Anderson}. A figure-eight is a closed
geodesic with a single self-intersection, a transverse double point.
How often does a fixed interval contain a repeated length?

Fix \(b>0\). For \(g\ge3\), the expected counting measure for
ordered pairs of disjoint simple closed geodesics has a density
in the two lengths by \eqref{geom:simple-pair}. Its diagonal mass
is zero, so almost surely no such pair has equal lengths.
The expected number of remaining ordered pairs of distinct geodesics
with both lengths in \((0,b]\) is \(O_b(g^{-1})\)
\cite[Proposition~4.5]{MP}. Thus the probability of a repeated
length in \((0,b]\) is \(O_b(g^{-1})\).

We compute the coefficients of \(g^{-1}\) in this probability and
in the expected number of unordered pairs of equal length in \((0,b]\).
The two coefficients agree precisely when \(b\le 2\arcosh(3\sqrt2)\).
For larger \(b\) the probability coefficient is strictly smaller.
Indeed, the one-holed tori carrying two distinct repeated lengths
in \((0,b]\) form a set of positive measure in the moduli space
with variable boundary length (Section~\ref{sec:exact-collisions}).

Let \(\nu_g\) be the expected counting measure of the points
\((\ell_\gamma,\ell_\eta)\) associated with ordered pairs of
distinct geodesics \(\gamma,\eta\). We expand \(\nu_g\) on
\((0,b]^2\) to first order in \(1/g\), with an \(O_b(g^{-2})\)
error in total variation. Half the mass on the diagonal gives
the expected number of unordered pairs of equal length.
To compute the probability to first order, we count each
contributing subsurface once.

\subsection{The length process and its moment measures}

Write \(\mathbb P_g\) and \(\E_g\) for WP probability and expectation,
and \(\ell_\gamma=\ell_X(\gamma)\). A closed geodesic is \emph{primitive}
if it is not a proper power. Each primitive closed geodesic \(\gamma\),
counted up to reversal, contributes one atom at \(\ell_\gamma\) to
the length process. Sums over \(\gamma\ne\eta\) count ordered pairs
of distinct such geodesics. We call a pair a \emph{collision} if
\(\ell_\gamma=\ell_\eta\).

Set \(W_b=(0,b]^2\). For bounded Borel tests
\(f,H\) supported in \((0,b]\) and \(W_b\), respectively, define
\begin{align}
 N_f(X)&=\sum_{\gamma}f(\ell_\gamma),&
 \mu_g(f)&=\E_g N_f, \label{eq:one-observable}\\
 \nu_g(H)&=\E_g\sum_{\gamma\ne\eta}
 H(\ell_\gamma,\ell_\eta),&
 \kappa_g&=\nu_g-\mu_g\otimes\mu_g. \label{eq:pair-observable}
\end{align}
The counting bound used in \eqref{geom:fixed-genus-domination}
makes the intensity \(\mu_g\) finite on \((0,b]\) and the second
factorial moment measure \(\nu_g\) finite on \(W_b\).
Throughout, we specify signed measures by their compatible finite
restrictions to \((0,b]\) or \(W_b\), as appropriate, for all \(b>0\).

The second factorial cumulant measure \(\kappa_g\), also called the
\emph{connected two-point measure}, vanishes for a Poisson process.
For disjoint intervals \(I,J\subseteq(0,b]\), the covariance of the
counts is \(\kappa_g(I\times J)\). For overlapping intervals the
geodesics counted in both contribute an additional \(\mu_g(I\cap J)\).

Tests may be complex-valued. We use the pointwise supremum norm and write
\(\|\lambda\|_{\TV(W_b)}=|\lambda|(W_b)=
\sup_{\|H\|_\infty\le1}|\lambda(H)|\) for Borel tests on \(W_b\).

For the coordinate swap \(\mathfrak{s}(x,y)=(y,x)\), we write
\(\Sym M=M+\mathfrak{s}_*M\).

\subsection{The first correction to Poisson statistics}

With geodesics counted up to reversal, the limiting intensity is
\(\mu_0\) \cite[Theorem~4.1, p.~2]{MP}, where
\begin{equation}\label{eq:m0}
 S(x)=\frac{\sinh(x/2)}{x/2},\quad S(0)=1,\quad C(x)=\cosh(x/2),
 \quad m_0(x)=\frac{x}{2}S(x)^2,\quad \mu_0=m_0(x)\,dx.
\end{equation}
Thus \(m_0(x)=(\cosh x-1)/x\).

Let \(I_g\) be the contribution to \(\nu_g\) from pairs of disjoint
simple closed geodesics with connected complement (\(\cc\)).
These pairs account for the entire leading term of \(\nu_g\).
Both geodesics are nonseparating, so we
compare \(I_g\) with \(\mu_g^{\mathrm{ns}}\otimes\mu_g^{\mathrm{ns}}\),
where \(\mu_g^{\mathrm{ns}}\) is the intensity of nonseparating
simple geodesics. Expanding the nonseparating term of
\eqref{geom:simple-one-point} as in \eqref{ana:j1-volume} gives
the first correction \(g^{-1}j_1(x)\,dx\), where
\begin{equation}\label{eq:j1}
 j_1(x)=\frac{x}{2\pi^2}\left\{2S(x)(C(x)+1)-C(x)^2\right\}.
\end{equation}

Both \(I_g\) and \(\mu_g^{\mathrm{ns}}\otimes\mu_g^{\mathrm{ns}}\)
have leading term \(\mu_0\otimes\mu_0\). By \eqref{ana:smooth-cancellation},
the coefficient of \(g^{-1}\) in their difference has the strictly
negative density
\begin{equation}\label{eq:Kcc}
 K_{\cc}(x,y)=-\frac{xy}{2\pi^2}S(x)S(y)\bigl(C(x)C(y)+1\bigr).
\end{equation}

\begin{theorem}[First-order expansion]\label{thm:expansion}
There are locally finite signed measures \(\mu_1\) on \((0,\infty)\) and
\(\nu_1,\kappa_1\) on \((0,\infty)^2\), the latter two symmetric, such that
for every fixed \(b>0\) there exist a positive constant \(C_b\) and
an integer \(g_b\) with
\begin{align}
 \|\mu_g-\mu_0-g^{-1}\mu_1\|_{\TV((0,b])}&\le C_b g^{-2},
                                                        \label{eq:one-TV}\\
 \|\nu_g-\mu_0\otimes\mu_0-g^{-1}\nu_1\|_{\TV(W_b)}
                                      &\le C_b g^{-2}, \label{eq:raw-TV}\\
 \|\kappa_g-g^{-1}\kappa_1\|_{\TV(W_b)}&\le C_b g^{-2}    \label{eq:connected-TV}
\end{align}
for all integers \(g\ge g_b\). The coefficient measures are independent of
\(b\) and satisfy
\begin{equation}\label{eq:coeff-relations}
 \mu_1=j_1(x)\,dx+\sigma,\qquad
 \nu_1=\kappa_1+\Sym(\mu_1\otimes\mu_0),\qquad
 \kappa_1=K_{\cc}(x,y)\,dx\,dy+Q_{\loc},
\end{equation}
where \(\sigma\) and \(Q_{\loc}\) are positive. More precisely,
\begin{equation}\label{eq:Qlocal}
 Q_{\loc}=\Sym\mathcal S_{\mathrm{in}}+\Pi_1+\Pi_2+\Pi_3
                 +\Sym(M_1+M_2+M_3+M_6).
\end{equation}
Section~\ref{sec:coefficients} gives integral formulas for these measures.
\end{theorem}

The measure \(\sigma\) accounts for simple geodesics bounding a
one-holed torus and for nonsimple geodesics. Ten of the thirteen terms
of \(Q_{\loc}\) involve a \emph{cuff}, the geodesic on \(X\)
represented by a boundary circle. The two terms in
\(\Sym\mathcal S_{\mathrm{in}}\) pair a torus boundary with a simple
interior geodesic. The eight mixed terms pair a cuff with a geodesic
that fills the corresponding subsurface. The terms \(M_4,M_5,M_7\)
in \eqref{eq:exterior} pair a filling geodesic with a simple one
in the exterior. They are absent from \eqref{eq:Qlocal} because
they and their transposes cancel at first order when we subtract
\(\mu_g\otimes\mu_g\).

The remaining three measures \(\Pi_i\) count both orders of
interior pairs whose union is connected and fills the subsurface
(see the definition before \eqref{eq:pants-single-kernel}).
Only these three measures can give mass to the length diagonal,
by \eqref{eq:Kcc}, \eqref{eq:Sin} and Proposition~\ref{eff:mixed-null}.

\subsection{Exact length collisions}\label{sec:exact-collisions}

Let \(\Delta=\{(x,x):x>0\}\) and \(\iota(x)=(x,x)\). For bounded Borel
\(\varphi\) supported in \((0,b]\), define
\[
 C_\varphi(X)=\sum_{\gamma\ne\eta}
       \varphi(\ell_\gamma)\1_{\{\ell_\gamma=\ell_\eta\}},
 \qquad H_\varphi(x,y)=\varphi(x)\1_{\{x=y\}}.
\]
For a Borel set \(I\subseteq(0,b]\), write \(C_I=C_{\1_I}\).
If \(m_X(\ell)\) denotes the multiplicity of \(\ell\) in the primitive
unoriented length spectrum of \(X\), then
\(C_\varphi=\sum_\ell m_X(\ell)(m_X(\ell)-1)\varphi(\ell)\).
Thus \(C_I/2\) counts unordered pairs of equal length in \(I\).

For \(g\ge3\), \(\mu_g\) is
\hyperlink{ana-absolute-continuity}{absolutely continuous}
(Section~\ref{sec:one-point-expansion}), hence atomless.
It follows that \((\mu_g\otimes\mu_g)(\Delta\cap W_b)=0\) and
\(\E_g C_\varphi=\nu_g(H_\varphi)=\kappa_g(H_\varphi)\).
Since \(\|H_\varphi\|_\infty=\|\varphi\|_\infty\), the total variation bound
\eqref{eq:connected-TV} controls the error for this diagonal test.

\paragraph*{Which pairs contribute?}
We call a pair of pants \emph{ordinary} if its boundary circles
represent three distinct geodesics on \(X\), possibly of equal length.
In \(\Pi_1\) the two geodesics fill an ordinary pair of pants with
connected complement. In \(\Pi_2\) the pants are \emph{self-glued}.
We identify the first two boundary circles of a pair of pants with
boundary lengths \((t,t,u)\) to form a one-holed torus. The two
geodesics fill the pants before gluing and avoid the identified cuff,
so their lengths are independent of the twist. In \(\Pi_3\) the two
geodesics jointly fill the torus itself.

Fix two distinct interior classes on the marked subsurface.
Their lengths agree either throughout the parameter space or only
on a set of Lebesgue measure zero (Lemma~\ref{eff:actual-identities}).
To distinguish these cases we use the trace coordinates of
Section~\ref{sec:trace-identities}.
Here \(X,Y,Z\) temporarily denote the traces of \(A,B,AB\), where
\(A,B\in\mathrm{SL}_2(\R)\) lift the holonomies of generators
\(\mathsf a,\mathsf b\) of the fundamental group of the subsurface.
On a pair of pants we choose peripheral generators and lifts as in
\eqref{eff:pants-traces}, with \(X,Y>2\) and \(Z<-2\). Self-gluing
imposes \(Y=X\). For \(\Pi_3\) the torus boundary length varies,
so the trace coordinates range over an open set in three dimensions.
The trace \(p_w(X,Y,Z)=\operatorname{tr}w(A,B)\) is a polynomial,
and the length of the geodesic represented by \(w\) is
\(2\arcosh(|p_w|/2)\).

\begin{theorem}[Collision coefficient]\label{thm:collisions}
There is a nonnegative locally finite measure \(c\) on \((0,\infty)\) such
that
\begin{equation}\label{eq:collision-formula}
 \kappa_1|_\Delta=\iota_*c,\qquad
 c(\varphi)=(\Pi_1+\Pi_2+\Pi_3)(H_\varphi),
\end{equation}
and
\begin{equation}\label{eq:collision-asymptotic}
 \E_g C_\varphi=g^{-1}c(\varphi)
             +O_b(g^{-2})\|\varphi\|_\infty.
\end{equation}
To obtain \(\Pi_i|_\Delta\), retain exactly those ordered pairs of
classes in the sum defining \(\Pi_i\) whose representative words
\(v,w\) satisfy the corresponding polynomial identity.
\[
 \begin{array}{ll}
  \Pi_1,\Pi_3 & p_v(X,Y,Z)=p_w(X,Y,Z),\\
  \Pi_2       & p_v(X,X,Z)=p_w(X,X,Z).
 \end{array}
\]
\end{theorem}

Equal lengths give equal squared traces. A polynomial identity
\(p_v^2=p_w^2\) implies \(p_v=\pm p_w\). At \(A=B=\mathrm{Id}\)
every word has trace \(2\), which rules out the minus sign even
after the substitution \(Y=X\) (Lemma~\ref{eff:actual-identities}).

To see how the opening example arises, cut a one-holed torus along a nonperipheral
simple closed geodesic. Label the two copies of the cut as the
first two boundary circles. The words \(\mathsf{aab}\) and \(\mathsf{abb}\)
represent two figure-eights on this pair of pants. Their traces
\(XZ-Y\) and \(YZ-X\) are both negative and differ by
\((X-Y)(Z+1)\). Thus the lengths agree identically after self-gluing.
On an ordinary pair of pants they agree only when the first two
cuffs have equal lengths.

Proposition~\ref{examples:positive-collisions} shows that \(c\) is
absolutely continuous with support \([L_1,\infty)\), where
\(L_1=2\arcosh 3\). Put \(L_2=2\arcosh 5\). The density of \(c\)
equals the figure-eight density \(\rho_8\) in \eqref{eq:initial-density}
almost everywhere on \((0,L_2)\) and strictly exceeds \(\rho_8\)
almost everywhere on \((L_2,\infty)\).

\paragraph*{Collision counts and probabilities.}
Different cuts of one torus can produce distinct repeated lengths.
In \(\Pi_2\) the two geodesics avoid a common cut, while in
\(\Pi_3\) they fill the torus. For the probability calculation
we count collisions of both kinds on the underlying torus, with
no cut distinguished.

Let \(Y\) be a pair of pants or a one-holed torus. Write \(D_I(Y)\)
for the number of ordered pairs of distinct nonsimple primitive
unoriented geodesics in its interior with a common length in \(I\).
The measure \(\Lambda\) in \eqref{eq:subsurface-measure} is defined on
the disjoint union of these two moduli spaces, with variable boundary
lengths and unlabeled boundaries.

Fix \(b>0\). By Theorem~\ref{thm:probability}, uniformly over Borel
sets \(I\subseteq(0,b]\) and all \(A\subseteq\{1,2,\ldots\}\),
\begin{equation}\label{eq:collision-law}
 \mathbb P_g(C_I\in A)=g^{-1}\Lambda\{D_I\in A\}+O_b(g^{-2})
\end{equation}
as \(g\to\infty\). Taking \(A=\{1,2,\ldots\}\) and using the mean
formula in the same theorem, we find that the coefficient \(p(I)\)
of \(g^{-1}\) in \(\mathbb P_g(C_I>0)\) satisfies
\[
 p(I)=\Lambda\{D_I>0\}\le\frac12\int D_I\,\dd\Lambda=\frac{c(I)}2.
\]
If \(D_I(Y)=2k>0\), the integrands for \(p(I)\) and \(c(I)/2\)
take the values \(1\) and \(k\), respectively.
Thus \(p(I)<c(I)/2\) precisely when \(\Lambda\{D_I\ge4\}>0\).
By Theorem~\ref{thm:probability}, this is equivalent to
\(I\cap(L_*,\infty)\) having positive Lebesgue measure, where
\[
 L_1<L_*=2\arcosh(3\sqrt2)<L_2.
\]
In particular, for \(I=(0,b]\) with \(L_*<b\le L_2\), we have
\(p(I)<c(I)/2\) even though figure-eight pairs account for all of
\(c(I)\). For every \(b>L_*\) there exist disjoint open intervals
\(I_1,I_2\subseteq(0,b]\) such that, on a set of tori of positive
\(\Lambda\)-measure, one repeated length lies in \(I_1\) and
another in \(I_2\). Hence \(p\) is not additive on \((0,b]\).

\subsection{Effective formulas and count fluctuations}

To compute the local terms we need bounds on word length that
are uniform in the boundary lengths. For \(\Pi_3\) and \(M_6\)
we mark a nonperipheral simple closed geodesic of length at most
\(2b\) and average over all such marks
(Lemmas~\ref{eff:short-mark} and~\ref{eff:short-unfold}).
We read words in the chosen generators from
crossings with two arcs that cut the marked torus into a disk.
As the boundary shrinks, these arcs may grow arbitrarily long,
but the portions that can meet geodesics of length at most
\(4b\) stay uniformly bounded. This larger cutoff includes
the auxiliary curves used to test whether the observed
geodesics fill the torus.

\begin{theorem}[Effective coefficients]\label{thm:effective}
For rational \(b>0\) one can enumerate finite lists of words in
generators of the fundamental groups of pairs of pants and one-holed
tori. These lists give exact integral formulas for \(Q_{\loc}\) on
\(W_b\) and depend only on \(b\), even as the torus boundary length
tends to zero.

Let \(R=I\times J\), where \(I,J\) are intervals with positive
rational endpoints. Given \(R\) and a positive rational \(\varepsilon\),
a terminating algorithm returns a rational interval of width at most
\(\varepsilon\) containing \(\kappa_1(R)\). The same holds for \(c(I)\).
\end{theorem}

The word length bounds in \eqref{eff:pants-N} and
\eqref{eff:torus-N} grow exponentially with \(b\), and the number
of cyclically reduced words grows exponentially with the word length.

Section~\ref{sec:analytic-examples} proves two bounds without
exhaustive enumeration. For the first we count three explicit
pairs on self-glued pants. For the second we integrate an upper
bound on the density of \(\kappa_1\) over a window extending
down to zero. We obtain
\begin{equation}\label{eq:analytic-signs}
 c([4,5])>\frac{11}{10\pi^2}>\frac{11}{100},\qquad
 \kappa_1(W_{1/4})\le-\frac7{8192\pi^2}<0.
\end{equation}

\paragraph*{Covariance and variance.}
The first correction to the covariance of two length statistics
follows directly from Theorem~\ref{thm:expansion}.
\begin{corollary}[Covariance]\label{cor:covariance}
For bounded Borel \(f,h\) supported in \((0,b]\),
\begin{equation}\label{eq:covariance}
 \operatorname{Cov}_g(N_f,N_h)
 =\mu_0(fh)+g^{-1}\{\mu_1(fh)+\kappa_1(f\otimes h)\}
       +O_b(g^{-2})\|f\|_\infty\|h\|_\infty .
\end{equation}
We use bilinear covariance. For sesquilinear covariance replace
\(h\) by \(\overline h\) on the right.
\end{corollary}

For a Borel set \(I\subseteq(0,b]\), let \(N=N_{\1_I}\). By
\eqref{eq:pair-observable} and \eqref{eq:connected-TV},
\[
 \operatorname{Var}_g N-\E_g N
 =\kappa_g(I\times I)=g^{-1}\kappa_1(I\times I)+O_b(g^{-2}).
\]
For \(I=(0,b]\) with \(0<b<2\arsinh 1\) fixed, the variance is smaller
than the mean for all sufficiently large \(g\), since \(\kappa_1\)
has strictly negative density on \(W_b\)
(Proposition~\ref{examples:negative-connected}).

For short intervals above \(L_1\), the diagonal mass reverses this
inequality at large genus. Fix a compact interval \(J\subseteq(L_1,b]\)
and set \(r=\min_J\rho_8\) and \(M=\max_{J\times J}|K_{\cc}|\).
By \eqref{eq:initial-density}, \(r>0\).
For any Borel set \(I\subseteq J\) of Lebesgue measure \(\delta\),
the positive measure \(Q_{\loc}\) contributes \(c(I)\) on the
diagonal by \eqref{eq:coeff-relations} and \eqref{eq:collision-formula}.
Thus Proposition~\ref{examples:positive-collisions} gives
\[
 \kappa_1(I\times I)\ge c(I)-M\delta^2\ge r\delta-M\delta^2.
\]
If \(0<\delta\le r/(2M)\), then for \(g\ge g_b\), \eqref{eq:connected-TV} gives
\(\operatorname{Var}_g N-\E_g N\ge r\delta/(2g)-C_b/g^2\).
This is positive whenever \(g\delta>2C_b/r\).

\subsection{Relation to earlier work}

\paragraph*{From fixed types to the connected measure.}
For ordered multiloops of a fixed local type, Anantharaman and Monk
\cite[Section~5.5]{AMI} allow tests depending
jointly on all the lengths. A loop and a multiloop filling the
same surface have the same boundary weight. The estimate in
\cite[Proposition~5.22]{AMI}
controls the integrated absolute error in the expansion of this
weight on \(\sum_i x_i\le L\), where the \(x_i\) are boundary
lengths. The two boundary lengths of each complementary annulus
are identified before integration. For a fixed topological support
without annular components, a uniform bound on the counting kernel
gives a total variation estimate for the joint length measure
of each local type on a bounded window.

Since we count geodesics up to reversal, our one-point coefficient
is half the oriented coefficient in \cite[Theorem~6.3]{AMI}
(see \eqref{ana:one-matching}). We compare with G.~Huang's orbital
weights \cite[Section~3]{HuangGaps} after \eqref{eq:sigma}.

Rudnick \cite{Rudnick23,Rudnick26} separates disjoint simple pairs
with connected complement from the other pairs of distinct geodesics
in his variance calculations. At a fixed cutoff in the norm
\(e^{\ell_\gamma}\), the latter pairs contribute \(O(g^{-1})\) in
expectation to the weighted sum \cite[Section~4.2]{Rudnick26}.
His off-diagonal sum runs over \(\gamma\ne\eta\) and can therefore
include pairs on the length diagonal \(\ell_\gamma=\ell_\eta\).

T.~Huang \cite[Theorem~3.4]{HuangEffective} compares weighted
factorial moments of simple geodesic lengths with those of the
Poisson process of intensity \(\mu_0\), allowing both the order and
the length cutoff to grow. For ordered pairs and fixed \(b\), the error
for the product test \(f\otimes h\) on \(W_b\) is
\(O_b(g^{-1})\|f\|_\infty\|h\|_\infty\) for real weights \(f,h\).

For all primitive geodesics, earlier estimates imply
\(\|\nu_g-\mu_0\otimes\mu_0\|_{\TV(W_b)}=O_b(g^{-1})\).
Indeed, on \(W_b\) the density of \(I_g\) relative to
\(\mu_0\otimes\mu_0\) is \(1+O_b(g^{-1})\)
by \cite[(2.9) and (2.12)]{HuangEffective}. Disjoint simple pairs with
disconnected complement contribute mass \(O_b(g^{-1})\) by
\cite[(2.20)]{HuangEffective}, as do the remaining pairs by
\cite[Proposition~4.5]{MP}.

To identify the first correction, we group pairs by type.
A local type describes the pair on its supporting surface.
For lengths in \((0,b]\), the intersection estimates in
\cite[proof of Proposition~4.5, pp.~15--16]{MP} bound the size
of the graph traced by the pair. There are only finitely many
choices of cyclic orders, labeled walks and boundary circles to
cap by disks. Hence only finitely many local types occur.
The topological type in Section~\ref{sec:support} also records
the attachments and genera of the complementary components.
These genera can vary with \(g\).

Summing over these genera gives \eqref{eq:raw-TV} with an
\(O_b(g^{-2})\) remainder in total variation. We compute the
cancellations in \(\nu_g-\mu_g\otimes\mu_g\) to identify
\(\kappa_1\) and its diagonal mass. The collision law
\eqref{eq:collision-law} also uses the bound \eqref{ana:positive-omission}
on the expected number of omitted pairs before centering.

\paragraph*{Repeated lengths and figure-eights.}
For a generic metric the simple length spectrum has no repetitions
\cite[Theorems~1.1--1.2]{McShaneParlier}. Nonsimple curves can
have identical length functions (see \cite[Example~8.2]{Horowitz}
and \cite[Table~1]{Chas}), and the length spectrum has unbounded
multiplicities \cite{Randol}.
In a free group of rank two, reversing the order of the letters
preserves the trace
\cite[Lemma~2.1]{GinzburgRudnick} but can change the unoriented class.
Reversing the orientation of the geodesic also inverts each letter.
For length equivalence and trace
computations, see \cite{Leininger,Goldman09,Kapovich}.

On a closed surface of genus at least three, a distinct curve with
the same length as a given figure-eight for every metric must be
its image under the hyperelliptic involution of an embedded one-holed
torus \cite[Theorem~1.1]{Anderson}. Rivin \cite[(16)]{Rivin}
gives the trace relation for the common length. The corresponding
one-point integral occurs in \cite[(7.8)]{AMI}.
Proposition~\ref{examples:positive-collisions} determines the range
in which the pairs of figure-eights exchanged by this involution
account for the entire collision density.

He, Shen, Wu and Xue \cite[Figure~2(c) and Lemma~3.4]{HeShenWuXue}
bound the contribution of self-glued pants to the expected number
of figure-eights of length at most \(L\). G.~Huang
\cite[Theorem~1.1]{HuangFigureEight} proves a Poisson limit for
figure-eight lengths centered at \(\log g-\log\log g\).
The same paper \cite[(2.20)]{HuangFigureEight} counts ordered pairs of
distinct figure-eights of length at most \(L\) on the same ordinary
pair of pants with connected complement, without requiring their
lengths to agree. We recover the formula with no lower cutoff on
cuff lengths from \eqref{geom:pants-calibration}.

\paragraph*{Other length ranges and count statistics.}
As \(g\to\infty\),
Monk and Thomas \cite[Corollary~1]{MonkThomas} bound the probability
of a repeated length in \([0,a\log g]\) by
\(O((\log g)^2/g^{1-a})\) for \(0<a<1\).
For \(L=L(g)\to\infty\) with \(L\le C\log g\), Wu and Xue
\cite[Theorem~58]{WuXue} bound the expected number of intersecting
pairs of distinct primitive geodesics of total length at most \(L\)
by \(O_{C,\varepsilon}(e^{(1+\varepsilon)L}/g)\) for every
\(\varepsilon>0\). For fixed \(b\), Theorem~\ref{thm:probability}
gives a first-order formula for the collision probability,
uniformly over Borel sets \(I\subseteq(0,b]\).

For generic metrics of fixed genus \(g\ge6\), Hao \cite[Theorem~A]{Hao} gives
a lower bound for the number of distinct primitive length values
up to \(L\). Related results include a central limit theorem for
weighted counts in norm intervals \cite[Theorem~1.1]{Leung} and
estimates for counts with homology restrictions
\cite{RudnickHomology,Pirani}.

On surfaces with \(n\) cusps and \(n/\sqrt g\to a\in(0,\infty)\),
Wang et al.~\cite[Theorem~14.10 and (14.24)]{WangEtAl} obtain a
limiting length process that is the sum of a Poisson process and
an independent cluster process. They compute the variance minus
the mean of the limiting count on \([0,L]\). In the same cusped
regime, Gatignol and Thomas \cite[Theorem~1.3]{GatignolThomas}
obtain a joint limit with Poisson marginals for counts in disjoint
closed intervals below \(2\arsinh 1\). For closed surfaces and
fixed \(L>0\), the variance of the count on \((0,L]\) minus its
mean tends to zero. Corollary~\ref{cor:covariance} identifies
the coefficient of \(g^{-1}\) as \(\kappa_1(W_L)\).

\subsection{Outline of the proof}

Section~\ref{sec:coefficients} defines the coefficients.
Section~\ref{sec:support} partitions ordered pairs by topological type.
For proper supports we cut along each distinct cuff. Formula~\eqref{geom:unfolding-formula}
sums over admissible interior classes and divides by the number of
label-preserving graph automorphisms.

Section~\ref{sec:analysis} discards pairs for which a support
component has complexity \(-\chi>3\). We then retain only ranks
zero and one, where the rank \eqref{ana:rank} is the total
complexity outside a complementary component of maximal complexity.
Rank zero gives disjoint simple pairs with connected complement.
For large \(g\), a configuration of rank one has a unique component
of complexity one. This component is a pair of pants or a one-holed
torus and can lie either in the support or in the complement
(Table~\ref{ana:endpoint-table}).

For the retained families, \eqref{ana:kernel-operator} converts
the error in the volume expansion into a total variation bound.
We use the one-point expansion in Section~\ref{sec:one-point-expansion} to subtract
\(\mu_g\otimes\mu_g\). At order \(g^{-1}\) the eight exterior
terms cancel, leaving \(K_{\cc}(x,y)\,dx\,dy\) and the thirteen
local terms in \eqref{eq:Qlocal}. This proves Theorem~\ref{thm:expansion}.

Section~\ref{sec:trace-identities} proves the trace criterion of
Theorem~\ref{thm:collisions} without quantitative word bounds.
Section~\ref{sec:trace-integrals} combines this criterion with the
finite word lists to obtain the rational enclosures in
Theorem~\ref{thm:effective}. Section~\ref{sec:analytic-examples}
determines the sign of \(\kappa_1\) near the origin and the
support of \(c\). It also identifies the density of \(c\) below
\(L_2\) and proves the bounds in \eqref{eq:analytic-signs}.

For the probability estimate we use \eqref{ana:positive-omission}
before centering. Each nonsimple geodesic counted on a contributing
subsurface determines that subsurface. In a retained pair of
nonsimple geodesics both determine the same subsurface. Choosing
one from each of two distinct contributing subsurfaces therefore
gives an omitted pair, even if the lengths differ. Since the
expected number of omitted pairs in \(W_b\) is \(O_b(g^{-2})\),
so is the probability that two distinct subsurfaces contribute.

A single torus can contribute several unordered pairs. Up to a
\(\Lambda\)-null set, collisions at lengths at most \(L_*\) arise
from figure-eight pairs, and the collar inequality permits at most
one contributing cut on a torus. For each \(s>L_*\),
Section~\ref{sec:collision-probability} constructs a marked torus
on which two cuts give figure-eight pairs of the same length \(s\).
The two lengths and the twist give local coordinates near
\((s,s,0)\). If \(I\cap(L_*,\infty)\) has positive Lebesgue
measure, choose \(s>L_*\) to be a density point of this set.
In these coordinates the two lengths can vary independently.
Thus tori carrying two distinct repeated lengths in \(I\) form
a set of positive \(\Lambda\)-measure, so \(p(I)<c(I)/2\).

\section{Coefficient measures and local conventions}\label{sec:coefficients}

We give integral formulas for the measures in Theorem~\ref{thm:expansion}.
For the pair measure \(\nu_g\), we set aside the contribution \(I_g\)
of disjoint simple geodesics with connected complement. The remaining
first-order terms come from pairs on a single subsurface or from pairs
with a simple geodesic in the exterior. The exterior terms cancel
when we subtract \(\mu_g\otimes\mu_g\).

\subsection{Supports, cuffs and WP measure}

Let \(U\) be a closed geodesic or the union of two closed geodesics
on \(X\). Take a sufficiently small closed regular neighborhood \(N\)
of \(U\) and adjoin all disk components of \(X\setminus\operatorname{int}N\).
This determines the \emph{disk-filled support} of \(U\) up to isotopy
(see \eqref{geom:disk-support}). Each boundary circle determines a
\emph{cuff}, the unique geodesic in its unoriented free homotopy class
on \(X\).

We give a single observed geodesic the label \(1\). In an ordered
pair \((\gamma_1,\gamma_2)\) of distinct primitive geodesics,
\(\gamma_i\) carries the label \(i\). The boundary circles of
a complementary annulus determine the same cuff. The annulus itself
contributes no label. An annular component of the support carries a
simple geodesic whose label we assign to its cuff.

For \(2h-2+n>0\), let \(\mathcal M_{h,n}(\mathbf r)\) be the moduli space of
genus-\(h\) hyperbolic surfaces with labeled geodesic boundaries of
lengths \(\mathbf r=(r_1,\ldots,r_n)\), up to orientation-preserving
isometries respecting the labels. The boundary circles are unparametrized
and retain their labels even when their lengths coincide.
Write \(d\omega_{h,n}\) for WP orbifold measure, \(V_{h,n}(\mathbf r)\)
for its total mass and \(V_g=V_{g,0}\). In the volume polynomial
\(V_{h,n}(\mathbf r)\), a zero entry of \(\mathbf r\) represents
a cusp. Thus \(V_{h,n}(0)\) is the volume with \(n\) labeled cusps.
We use the normalization
\begin{equation}\label{eq:torus-normalization}
 V_{0,3}=1,\qquad
 d\omega_{1,1}=\tfrac12\,d\operatorname{Vol}_{1,1}^{\WP},\qquad
 V_{1,1}(u)=\frac{\pi^2}{12}+\frac{u^2}{48}.
\end{equation}
Here \(d\operatorname{Vol}_{1,1}^{\WP}\) denotes WP measure before
division by the order of the generic stabilizer. The factor \(1/2\)
accounts for the hyperelliptic involution
\cite[Section~2.3.4, Remark~2.7 and p.~65 before (9.4)]{AMI}.
It enters once per one-holed torus component of the cut surface,
through \(d\omega_{1,1}\) or its total mass \(V_{1,1}\).

\subsection{Counting kernels on pairs of pants and one-holed tori}

Let \(Y\) be a compact hyperbolic surface with possibly empty
geodesic boundary. An \emph{interior class} is a nontrivial free
homotopy class whose geodesic representative lies in the interior of
\(Y\). We write \(\alpha\) for both the class and its representative
and \(\ell_\alpha\) for its length. A nonempty finite union of
interior closed geodesics \emph{fills} \(Y\) if removing a sufficiently
small open regular neighborhood of the union leaves only disks and
annuli, each annulus containing exactly one boundary component of \(Y\).

Take \(f,H\) as in \eqref{eq:one-observable}--\eqref{eq:pair-observable}.
The lengths \(\mathbf r=(r_1,r_2,r_3)\in(0,\infty)^3\) determine
a hyperbolic pair of pants \(P=P(\mathbf r)\) up to isometry.
The sum \(A_f\) runs over filling geodesics and \(U_H\) over ordered
pairs of distinct geodesics whose union is connected and fills \(P\).
In \(F_H\) and its torus analogue \(E_H\) we fix the second argument
\(s>0\) of \(H\) and sum over the filling geodesic. The length \(s\)
is that of a cuff in \eqref{eq:mixed} or of a simple exterior
geodesic in \eqref{eq:exterior}.
\begin{align}
 A_f(\mathbf r)
 &=\sum_{\substack{\alpha\ {\rm interior,\ primitive,\ unoriented}\\
                              \alpha\ {\rm fills}\ P}}
       f(\ell_\alpha), \label{eq:pants-single-kernel}\\
 U_H(\mathbf r)
 &=\sum_{\substack{\alpha\ne\beta\ {\rm interior,\ primitive,\ unoriented}\\
                       \alpha\cup\beta\ {\rm connected,\ fills}\ P}}
       H(\ell_\alpha,\ell_\beta), \label{eq:pants-pair-kernel}\\
 F_H(\mathbf r;s)&=A_{H(\,\cdot\,,s)}(\mathbf r). \label{eq:pants-mark-kernel}
\end{align}
The boundary length \(u>0\) does not determine the metric on a
one-holed torus. We therefore integrate the corresponding sums over
\(\mathcal M_{1,1}(u)\) with respect to \(d\omega_{1,1}\).
\begin{align}
 B_f(u)
 &=\int_{\mathcal M_{1,1}(u)}
   \sum_{\substack{\alpha\ {\rm interior,\ primitive,\ unoriented}\\
                                  \alpha\ {\rm fills}\ Y}}
       f(\ell_\alpha)\,d\omega_{1,1}(Y), \label{eq:torus-single-kernel}\\
 T_H(u)
 &=\int_{\mathcal M_{1,1}(u)}
   \sum_{\substack{\alpha\ne\beta\ {\rm interior,\ primitive,\ unoriented}\\
                           \alpha\cup\beta\ {\rm connected,\ fills}\ Y}}
       H(\ell_\alpha,\ell_\beta)\,d\omega_{1,1}(Y),\label{eq:torus-pair-kernel}\\
 E_H(u;s)&=B_{H(\,\cdot\,,s)}(u).\label{eq:torus-mark-kernel}
\end{align}
Two simple closed geodesics meeting once fill the torus together,
although neither fills it alone. Such pairs also occur in
\cite[Section~5.3]{AMGap}.

For each metric we count every admissible unoriented class or ordered pair once.
Relabeling the boundaries shows that \(A_f,U_H\) and, for fixed \(s\),
\(F_H(\,\cdot\,;s)\) are symmetric in \(r_1,r_2,r_3\).
Both orders occur, so \(U_{H\circ\mathfrak{s}}=U_H\) and \(T_{H\circ\mathfrak{s}}=T_H\)
even for nonsymmetric \(H\).

The kernels are defined pointwise for all positive lengths.
The argument after \eqref{geom:kernel} gives joint Borel measurability
in these lengths, including \(s\). Thus substitutions such as
\(F_H(t,t,u;t)\) give well-defined Borel functions of \(t,u\).
Lemma~\ref{ana:kernel} gives absolute convergence on fixed windows.

\emph{Integration over cuff lengths.}
Each distinct cuff of length \(r\) gives one factor \(r\,dr\)
after twist integration. In the leading volume ratio, each boundary
circle of length \(r\) on the complementary component whose genus
grows with \(g\) contributes a factor \(S(r)\). For ordinary pants
with connected complement the three distinct cuffs thus give
\begin{equation}\label{eq:lambda3}
 d\lambda_3(\mathbf r)=r_1r_2r_3\,dr_1\,dr_2\,dr_3,\qquad
 S_3(\mathbf r)=S(r_1)S(r_2)S(r_3).
\end{equation}
We integrate each cuff length over \((0,\infty)\). The tests
restrict the observed lengths. For self-glued pants, the interior
geodesic or the union of the two interior geodesics must fill
\(P(t,t,u)\) before gluing. The two identified circles give one
cuff and hence one factor \(t\,dt\). Only the boundary of length
\(u\) meets the exterior, so the volume ratio contributes \(S(u)\)
and no factor \(S(t)\).

\subsection{The one-point correction}

The three nonsimple contributions to \(\mu_1\) correspond, in order,
to geodesics filling an ordinary pair of pants with connected
complement, a pair of pants before self-gluing or a one-holed torus.
\begin{align}
 \eta_P(f)&=\frac1{48\pi^2}
               \int A_f(\mathbf r)S_3(\mathbf r)\,d\lambda_3(\mathbf r),
                                                        \label{eq:etaP}\\
 \eta_{\sg}(f)&=\frac1{16\pi^2}
               \int A_f(t,t,u)S(u)\,tu\,dt\,du,            \label{eq:etasg}\\
 \eta_T(f)&=\frac1{8\pi^2}\int B_f(u)S(u)u\,du.           \label{eq:etaT}
\end{align}
Lemma~\ref{ana:fixed-shift} gives the common factor \(1/(8\pi^2)\).
The symmetry factors are \(1/6,1/2,1\), respectively, as in
\eqref{geom:pants-calibration}--\eqref{geom:torus-calibration}.
We may permute the three cuffs in the first case and exchange the
two identified circles in the second. In the third, \(B_f\) already
accounts for the torus involution through \eqref{eq:torus-normalization}.

At this order the density \(s_{\mathrm{sep}}\) for separating simple
geodesics comes entirely from those bounding a one-holed torus.
\begin{equation}\label{eq:sigma}
 s_{\mathrm{sep}}(x)=\frac{xV_{1,1}(x)S(x)}{8\pi^2},
 \qquad
 \sigma=s_{\mathrm{sep}}(x)\,dx+\eta_P+\eta_{\sg}+\eta_T.
\end{equation}
Section~\ref{sec:one-point-expansion} proves
\(\mu_1=j_1(x)\,dx+\sigma\) and the absolute continuity of all
four summands of \(\sigma\).

In G.~Huang's notation \cite[(3.44)--(3.45), (3.49)]{HuangGaps},
\(w(x)=xS(x)\) and \(v(x)=V_{1,1}(x)\). For closed surfaces this gives
\(j_1(x)+s_{\mathrm{sep}}(x)=xk_0(x)/2\).
The three integrals defining \(Z_0\) in \cite[(3.50)]{HuangGaps}
have the same geometric weights as \(\eta_T,\eta_P,\eta_{\sg}\),
in that order. In \cite[(3.23)]{HuangGaps}, the sum \(A_H(Y)\)
over filling geodesics assigns length-dependent weights to both
orientations and all positive iterates. Here we count each primitive
unoriented filling geodesic once.

\subsection{The thirteen local terms in \texorpdfstring{\(Q_{\loc}\)}{Qloc}}

In \eqref{eq:Qlocal} each \(\Pi_i\) already includes both orders.
We add a transpose for \(\mathcal S_{\mathrm{in}}\) and for each
of the four mixed measures.

Consider a one-holed torus with boundary length \(x\) and a simple
interior geodesic of length \(y\). Cutting along this geodesic gives
a pair of pants with boundary lengths \((x,y,y)\) and \(V_{0,3}=1\).
This is the \(h=g-1\) term in \eqref{geom:simple-pair-B}.
Exchanging the two copies of the cut of length \(y\) gives a
factor \(1/2\). Only the boundary of length \(x\) meets the
exterior. With the boundary geodesic first, we obtain
\begin{equation}\label{eq:Sin}
 \mathcal S_{\mathrm{in}}(dx\,dy)
      =\frac{xy}{16\pi^2}S(x)\,dx\,dy.
\end{equation}
For two interior geodesics whose union is connected and fills the
subsurface, the symmetry factors are the same as in
\eqref{eq:etaP}--\eqref{eq:etaT}. Replacing \(A_f\) by \(U_H\)
and \(B_f\) by \(T_H\) gives
\begin{equation}\label{eq:Pi}
 \begin{aligned}
 \Pi_1(H)&=\frac1{48\pi^2}\int U_H(\mathbf r)S_3(\mathbf r)\,d\lambda_3,\\
 \Pi_2(H)&=\frac1{16\pi^2}\int U_H(t,t,u)S(u)\,tu\,dt\,du,\\
 \Pi_3(H)&=\frac1{8\pi^2}\int T_H(u)S(u)u\,du.
 \end{aligned}
\end{equation}
In \(M_1,M_2,M_3,M_6\) we put the filling geodesic first and
the cuff second.
\begin{equation}\label{eq:mixed}
 \begin{aligned}
 M_1(H)&=\frac1{16\pi^2}\int F_H(\mathbf r;r_1)S_3(\mathbf r)\,d\lambda_3,\\
 M_2(H)&=\frac1{16\pi^2}\int F_H(t,t,u;t)S(u)\,tu\,dt\,du,\\
 M_3(H)&=\frac1{16\pi^2}\int F_H(t,t,u;u)S(u)\,tu\,dt\,du,\\
 M_6(H)&=\frac1{8\pi^2}\int E_H(u;u)S(u)u\,du.
 \end{aligned}
\end{equation}
In \(M_1\) the three choices of cuff give equal integrals after
relabeling, so the prefactor is \(3/(48\pi^2)=1/(16\pi^2)\).
One term in the inclusion--exclusion formula of Anantharaman and
Monk \cite[Notation~5.3 and (5.9)]{AMGap} records a filling curve
together with all three boundary circles of a pair of pants.
In \(M_1\) we pair the curve with one cuff at a time.

In \(M_2\) the two identified circles represent a single cuff.
The remaining boundary gives \(M_3\), even when \(u=t\).
In \(M_6\) the first geodesic fills the torus itself and the
second is its boundary.

\subsection{Exterior terms and the coefficient \texorpdfstring{\(\nu_1\)}{ν₁}}

Let \(Y\) be a subsurface of \(X\) with geodesic boundary and
connected exterior \(Z=\overline{X\setminus Y}\). We put the
exterior geodesic second. It lies in the interior of \(Z\) and
is simple and nonseparating in \(Z\). The four measures below
and their transposes give the eight exterior terms.

In \(\mathcal S_{\mathrm{out}}\) the first geodesic bounds the
one-holed torus \(Y\). In \(M_4\) it fills an ordinary pair of pants
\(Y\). In \(M_5\) it fills a pair of pants before self-gluing, and
\(Y\) is the resulting torus. In \(M_7\) it fills the torus \(Y\)
itself. The corresponding contributions to \(\nu_1\) are
\begin{equation}\label{eq:Sout}
 \mathcal S_{\mathrm{out}}(dx\,dy)
  =\frac{xy}{16\pi^2}V_{1,1}(x)S(x)S(y)^2\,dx\,dy
\end{equation}
and
\begin{equation}\label{eq:exterior}
 \begin{aligned}
 M_4(H)&=\frac1{96\pi^2}\int
       F_H(\mathbf r;s)S_3(\mathbf r)S(s)^2s\,ds\,d\lambda_3,\\
 M_5(H)&=\frac1{32\pi^2}\int
       F_H(t,t,u;s)S(u)S(s)^2tus\,dt\,du\,ds,\\
 M_7(H)&=\frac1{16\pi^2}\int
       E_H(u;s)S(u)S(s)^2us\,du\,ds .
 \end{aligned}
\end{equation}
Each measure is a product, as shown in \eqref{ana:exterior-products}.
In the order displayed, the first factors are
\(s_{\mathrm{sep}}(x)\,dx,\eta_P,\eta_{\sg},\eta_T\), the four
summands of \(\sigma\) in \eqref{eq:sigma}. The second factor
is always \(\mu_0(ds)=sS(s)^2\,ds/2\), with \(s=y\) in \eqref{eq:Sout}.

The thirteen local and eight exterior terms give the positive measure
\begin{equation}\label{eq:Q1}
 Q_1=\Sym(\mathcal S_{\mathrm{out}}+\mathcal S_{\mathrm{in}})
         +\Pi_1+\Pi_2+\Pi_3+\sum_{j=1}^7\Sym M_j.
\end{equation}
By \eqref{ana:raw-expansion}, \(\nu_1=a_{\cc}(x,y)\,dx\,dy+Q_1\).
In the expansion \eqref{ana:acc-volume}--\eqref{ana:Ig-expansion}
of \(I_g\), the coefficient of \(g^{-1}\) has density \(a_{\cc}\).
The calculation in \eqref{ana:smooth-cancellation} gives
\begin{equation}\label{eq:acc}
 a_{\cc}(x,y)
     =j_1(x)m_0(y)+m_0(x)j_1(y)+K_{\cc}(x,y).
\end{equation}
Subtracting \(\Sym(\mu_1\otimes\mu_0)\) from \(\nu_1\) removes
the two products involving \(j_1\) in \eqref{eq:acc} and, by
\eqref{ana:Q1-split}, the exterior terms in \(Q_1\).
This leaves \(\kappa_1=K_{\cc}(x,y)\,dx\,dy+Q_{\loc}\), as in
\eqref{eq:coeff-relations}.

\section{Canonical supports and exact unfolding}\label{sec:support}

Several boundary circles of the support of an ordered pair can
represent the same geodesic on $X$. We cut once along each distinct
cuff and record both sides of the cut. To recover the pair we
also record which labels lie on cuffs and which interior classes
carry the remaining labels. For proper supports and $g\ge3$ this
gives the unfolding formula \eqref{geom:unfolding-formula}.

Le Guilloux \cite[Theorem~2.8]{LeGuilloux} gives an integration
formula for single loops. Anantharaman and Monk allow disconnected
supports and boundary identifications (see \cite[\S5.5, pp.~40--41]{AMI}
and \cite[\S\S12.4.1--12.4.2]{AMII}). Wu and Xue
\cite[pp.~48--49]{WuXue} treat intersecting pairs, including the
case of two boundary circles with the same geodesic image.

\subsection{From an ordered pair to its cut record}

Fix an ordered pair $(\gamma_1,\gamma_2)$ of distinct primitive unoriented
geodesics on $X$ and write $\ell_i=\ell_X(\gamma_i)$. Let $U$ be the
union of their images. By uniqueness of geodesic continuation the two
geodesics share no arc. Taking all self-intersections and mutual
intersections as vertices makes $U$ a finite embedded graph, possibly
with circle components. For a sufficiently small closed regular
neighborhood $N(U)$, the disk-filled support of Section~\ref{sec:coefficients} is
\begin{equation}\label{geom:disk-support}
 S=N(U)\ \cup\!
 \bigcup_{\substack{D\text{ a component of }X\setminus\operatorname{int}N(U)\\
                         D\text{ a disk}}} D.
\end{equation}
The isotopy class of $S$ is independent of the choice of such a
neighborhood. Since $X$ is closed, $U$ fills $X$ exactly when $S=X$.

Adjoining disks cannot join distinct components of $N(U)$, so $S$ is
connected exactly when the two images meet. Every boundary circle of
$S$ is essential in $X$. Indeed, if one bounded a disk, no component
of $S$ could lie in that disk, since each contains an essential
geodesic. In particular the adjacent component of $S$ lies outside
the disk. The disk would therefore be complementary and would already
have been adjoined in \eqref{geom:disk-support}.

A simple geodesic disjoint from the other geodesic has annular
support. Conversely, an annular component of $S$ carries just such a
geodesic, since an annulus has only one primitive unoriented essential
class. All nonannular components
of $S$ and of $\overline{X\setminus S}$ have negative Euler characteristic.

For $S\ne X$, form the bipartite incidence graph with a selected vertex
for each component of $S$ and a complementary vertex for each component
of $\overline{X\setminus S}$. For each boundary circle of $S$, join the
two incident vertices by an edge. Record the genus and curve labels
at each vertex. The incidence graph is connected, and every annular
vertex has degree two. A cycle of annular vertices would therefore
be the entire graph, forcing $\chi(X)=0$.

Suppress all annular vertices. Each maximal chain of them becomes
one edge between the adjacent nonannular vertices, which may coincide.
A selected annulus transfers the label of its core geodesic to this
edge as a \emph{mark}. Write $\Gamma$ for the reduced graph and $E$
for its edge set. Its selected vertices correspond to the nonannular
components of $S$.

The boundary circles along a chain are freely homotopic through
its annuli. Conversely, two distinct boundary circles of $S$ in
the same unoriented free homotopy class in $X$ cobound an annulus.
All intervening boundary circles are essential and subdivide this
annulus into annuli. Thus the edges of $\Gamma$ correspond bijectively
to the distinct cuffs, which form a multicurve $C$.

The vertices of $\Gamma$ correspond to the components of $X$ cut
along $C$. Write $P$ and $Q$ for the sets of selected and complementary
vertices, respectively. A \emph{flag} is one end of an edge and
corresponds to one boundary circle of the cut surface. A loop has
two flags at the same vertex. For parallel boundary circles see
\cite[proof of Lemma~I.3]{WangEtAl}.
A vertex of genus $h$ with $n$ incident flags has signature $(h,n)$.
Every vertex is stable, that is, $2h-2+n>0$.

A flag is selected if its vertex is selected. A mark belongs to the
edge as a whole. Every unmarked edge has a selected flag, since a
chain with two complementary ends passes through a selected annulus.
No edge bears two marks, since the corresponding simple geodesics
would coincide. A cuff separates $X$ exactly when its edge is a
bridge of $\Gamma$. If $S=X$, take $C=\varnothing$ and let
$\Gamma$ consist of one selected vertex carrying both labels.

\begin{definition}\label{geom:admissible-record}
An \emph{admissible cut record} on a fixed $X$ consists of a
possibly empty geodesic multicurve $C$ (an unordered set of distinct,
disjoint, unoriented simple closed geodesics), a choice of selected
components of $X$ cut along $C$, and an assignment of the labels $1,2$.
Each label is assigned exactly once, either to a primitive unoriented
interior class in a selected component or to a cuff of $C$, which it marks.

Each selected component carries at least one class. The classes
assigned to it are distinct and their geodesic representatives have
connected union and fill the component. Each cuff bears at most one
mark and must be marked if neither side is selected.

If $C=\varnothing$, both labels are interior and the two geodesics
have connected union and fill $X$. If there are no selected components,
$C$ consists of two cuffs, one for each label.
\end{definition}

\begin{lemma}[Local and ambient classes]\label{geom:primitive-transfer}
A primitive interior geodesic of a cut component remains primitive in
$X$. Distinct primitive unoriented interior classes remain distinct
in $X$, whether they lie in the same component or in different
components. None represents a cuff.
\end{lemma}
\begin{proof}
The inclusion of the interior into $X$ is a local isometry with
image disjoint from the cuffs, even when two boundary circles of
the same component are identified. An interior geodesic is thus
a geodesic in $X$. If it
were a proper power in $X$, its primitive root would have the same
image and lie in the same interior, contradicting primitivity there.
Two primitive geodesics in the same unoriented class in $X$ have
the same image by uniqueness. This image determines both the cut
component and the primitive unoriented class in it.
\end{proof}

\begin{proposition}[Canonical cut record]\label{geom:cut-record}
The construction above is a bijection from ordered pairs of distinct primitive
unoriented geodesics on $X$ to admissible cut records. For
$C\ne\varnothing$, the reduced graph $\Gamma$ is connected and stable
and satisfies
\begin{equation}\label{geom:euler}
 \sum_v(2h_v-2+n_v)=2g-2,
 \qquad g=\sum_vh_v+b_1(\Gamma).
\end{equation}
\end{proposition}
\begin{proof}
If $S=X$, admissibility follows from \eqref{geom:disk-support} and
connectedness. Otherwise choose a topological representative $C_0$
of $C$ by taking one boundary circle of $S$ from each unmarked
class and the core geodesic from each marked class. Cutting along
$C_0$ changes the nonannular components of $S$ only by boundary collars.

Call the observed geodesics in these components the interior
geodesics. Each boundary class has zero geometric intersection with
both observed geodesics. A simple interior geodesic meets the other
observed geodesic, so it cannot coincide with a cuff. By minimal
position, $C$ therefore misses the interior geodesics, as does $C_0$.

We can isotope $C_0$ to $C$ while fixing the interior geodesics.
Keep the marked cores fixed and put the remaining circles in
transverse position with $C$ away from the interior geodesics.
Remove innermost bigons, then slide disjoint parallel circles
across the annuli they bound. An interior geodesic meeting such a
bigon or annulus would lie entirely inside it, since it misses the
boundary. A disk contains no essential closed geodesic. In the
annulus the geodesic would represent a power of the cuff class
and hence have the same image as the cuff, which we have excluded.

Thus in each selected component the assigned geodesics have
connected union and a thin neighborhood of that union leaves only
disks and boundary collars. If an assigned class were a proper power,
or if two assigned classes agreed, the same would hold in $X$.
This proves admissibility.

Conversely, given an admissible record, take for each label the
geodesic representing its interior class or the cuff it marks.
Lemma~\ref{geom:primitive-transfer} gives two distinct primitive
geodesics on $X$. We show that applying the construction to
this ordered pair recovers the record.

In each selected component, fill the complementary disks of a thin
neighborhood of the union of the assigned geodesics. This leaves a
collar at each boundary circle. A marked cuff contributes a selected
annulus between the two sides of the cut. Across an unmarked cuff, two collars merge
into one complementary annulus, or a single collar joins the adjacent
complementary component.

The table lists the resulting chains up to reversal. Here $P,Q$
indicate the endpoint types and $A_P,A_Q$ denote selected and
complementary annuli, respectively.
\[
\begin{array}{c|c|l}
\text{Mark}&\text{Endpoint types}&\text{Chain before suppression}\\ \hline
\text{none}&P,Q&P-Q\\
\text{none}&P,P&P-A_Q-P\\
\text{none}&Q,Q&\text{forbidden}\\
\text{one}&Q,Q&Q-A_P-Q\\
\text{one}&P,Q&P-A_Q-A_P-Q\\
\text{one}&P,P&P-A_Q-A_P-A_Q-P.
\end{array}
\]
Definition~\ref{geom:admissible-record} excludes an unmarked edge
with two complementary ends, which would be an extraneous cut.
In the last row the two ends belong to the same vertex, since only
one label remains for the selected components. Suppressing the
annuli therefore returns the given record. Reading the labels in
the record of a pair recovers the original geodesics in order.

Gluing along circles preserves the sum of Euler characteristics.
Together with $\sum_v n_v=2|E|$ and $b_1(\Gamma)=|E|-|P|-|Q|+1$,
this gives \eqref{geom:euler}.
\end{proof}

\paragraph*{\hypertarget{geom-single-curve}{Recovering a subsurface from one curve.}}
For a single nonsimple primitive geodesic $\gamma$, the construction
records one selected component and its boundary identifications.
If $\gamma$ lies in the interior of an embedded pair of pants or
one-holed torus $Y$ with geodesic boundary, then $\gamma$
determines $Y$ uniquely.

Indeed, the disk-filled support $S$ of $\gamma$ lies in the interior
of $Y$ since every boundary circle of $Y$ is essential in $X$.
It is connected and is neither a disk nor an annulus, so
$\chi(S)\le-1$. No component of $Y\setminus\operatorname{int} S$
is a disk. Since $\chi(Y)=-1$, additivity gives $\chi(S)=-1$
and all complementary components in $Y$ are annuli.
Each circle of $\partial Y$ is joined by an annulus to a circle
of $\partial S$. Any remaining annulus joins two circles of
$\partial S$. Since $S$ has at most three boundary circles, this
can occur only when $S$ is a pair of pants and $Y$ is a one-holed
torus. Cutting along the core of this annulus leaves $S$ with
collars attached. The core is therefore nonseparating in $Y$ and
hence in $X$, whereas $\partial Y$ separates $X$.

Thus the cuffs represented by exactly one boundary circle of $S$
form $\partial Y$. Any repeated cuff lies in the interior of $Y$.
It follows that $\gamma$ determines $\partial Y$ and hence the
closure $Y$ of the component of $X\setminus\partial Y$ containing
$\gamma$. We use this uniqueness in Section~\ref{sec:collision-probability}.

\noindent\leavevmode\hypertarget{geom-metric-independence}{\textbf{Independence of the metric.}}
On a marked surface the two free homotopy classes determine the
isotopy class of the cuff multicurve, the selected components,
the marks and the assigned interior classes. To see this, straighten the
cuffs in a second hyperbolic metric and transport the selected pieces
and classes by the resulting isotopy.

In each selected piece $Y$, the following argument applies to any
finite collection of distinct primitive unoriented interior classes
whose geodesics have connected union and fill $Y$. Straighten the
classes in the new metric. Their union remains connected because
two distinct geodesics meet exactly when their classes have positive
geometric intersection number.

Every boundary circle of the new disk-filled support in $Y$ is
noncontractible in $Y$ by the argument after \eqref{geom:disk-support}.
A peripheral circle cuts off a collar disjoint from the connected
union, which contains a nonperipheral geodesic. If all boundary
circles are peripheral, only boundary collars remain outside the
support and the union fills $Y$.

Otherwise a nonperipheral boundary circle has zero geometric
intersection with every class in the collection. In the original
metric its simple geodesic representative misses every geodesic in
the collection unless it coincides with one. In that case the
others miss it, so a nearby parallel copy misses the entire union.
Such an essential nonperipheral curve can lie in neither a disk nor
a boundary collar, contradicting filling. Thus the union still fills
$Y$. For the original pair the transported record is therefore
admissible, and Proposition~\ref{geom:cut-record} proves the assertion.

\emph{Graph templates and complexity.}
The reduced graph forgets the interior classes but retains the
incidences, vertex genera, selected vertices and label locations.
A \emph{graph template} also forgets the complementary genera.
We use $-\chi=2h-2+n$ as the \emph{complexity} of a component of
signature $(h,n)$.

For the disk-filled support of a single loop and its perimeter,
see \cite[Definition~4.1 and Lemmas~4.3--4.4]{AMI}.
He, Wu and Xue \cite[Proposition~3.1]{HeWuXue} bound the perimeter
for a finite union of geodesics. The next lemma also accounts for
simple geodesics recorded as marks.
\begin{lemma}[Perimeter and finite templates]\label{geom:perimeter}
For each edge $e$, let $t_e$ be the cuff length and $a_e$ the number
of selected flags. Set $m_e=1$ if $e$ is marked and $m_e=0$ otherwise.
Then $a_e+m_e\ge1$. The weight $w_e=a_e+2m_e$ counts the boundary
circles of $S$ representing the cuff $e$, and
\begin{equation}\label{geom:perimeter-inequality}
 \sum_e w_et_e\le2(\ell_1+\ell_2).
\end{equation}
If $\ell_1,\ell_2\le b$, the cuff lengths therefore belong to
\begin{equation}\label{geom:cuff-domain}
 D_{\Gamma,b}=\{t\in(0,\infty)^{E}:\ \sum_e w_et_e\le4b\}.
\end{equation}
Writing $k$ for the number of marked edges and
$K=\sum_{v\in P}(2h_v-2+n_v)$ for the total selected complexity, we have
\begin{equation}\label{geom:edge-bound}
 |P|+k\le2,\qquad |E|\le K+2|P|+k\le K+4.
\end{equation}
If each selected component has complexity at most three, only
finitely many graph templates occur, each with at most ten edges
and twenty flags. The complementary genera must satisfy stability
and \eqref{geom:euler}.
\end{lemma}
\begin{proof}
For the fixed pair, take strips of half-width $\varepsilon$ around
the interior geodesics and disks of radius $R\varepsilon$ at all
crossings. The finitely many crossing angles are positive. Choose
$R$ large enough that for all sufficiently small $\varepsilon$ the
strips are disjoint outside these disks. Along an arc of length
$\ell$ each parallel side has length $\ell\cosh\varepsilon+
O(\varepsilon)$ after trimming. The circular arcs have total length
$O(\varepsilon)$. Since no arcs are shared, the perimeter tends to
twice the total length of the interior geodesics. Filling disks
removes boundary circles. Straightening the remaining circles can
only decrease their lengths. Counting each boundary occurrence
separately gives
\[
 \sum_ea_et_e\le2\sum_{i\text{ an interior label}}\ell_i.
\]
An isolated simple geodesic contributes the two boundary circles of
its annular support, giving the term $2m_et_e$ in
\eqref{geom:perimeter-inequality}. In particular a marked loop at a
selected vertex contributes $4t_e$ from its two selected flags and
its two annular boundaries.

Each selected component requires a label, as does each marked edge, so
$|P|+k\le2$. Every unmarked edge has a selected flag. Since
$n_v\le(2h_v-2+n_v)+2$, we have
$|E|\le\sum_{v\in P}n_v+k\le K+2|P|+k$. Under the componentwise cutoff,
$K\le 3|P|\le6$ and $|E|\le10$. A connected graph with at most ten
edges has at most eleven vertices and twenty flags. The selected signatures
are bounded as well, so only finitely many templates occur.
\end{proof}

\emph{The whole-surface case.}
If $S=X$, lift each complementary disk $D$ of the thin neighborhood
to the hyperbolic plane. Then
$\operatorname{area}(D)\le\operatorname{length}(\partial D)$.
As $\varepsilon\to0$, the neighborhood has vanishing area and its
perimeter tends to $2(\ell_1+\ell_2)$. Gauss--Bonnet gives
\begin{equation}\label{geom:whole-surface}
 4\pi(g-1)\le2(\ell_1+\ell_2).
\end{equation}
Thus $S=X$ is impossible on $W_b$ once $g>1+b/\pi$.

\subsection{Topological types and the counting kernel}

Two records have the same \emph{topological type} if an
orientation-preserving homeomorphism identifies their multicurves,
selected components, marks and assigned classes while preserving
each label. There are countably many types in genus $g$, since there
are countably many pairs of free homotopy classes on a marked surface.

For each type $\mathfrak t$, let $\nu_{g,\mathfrak t}$ be the measure
obtained by restricting the count in \eqref{eq:pair-observable} to
that type. On a marked chart each type selects a fixed countable
set of pairs, and their ordered lengths vary continuously. By
Proposition~\ref{geom:cut-record} the types partition the ordered
pairs even when different pairs have the same lengths. Tonelli's
theorem therefore gives, for nonnegative Borel tests,
\begin{equation}\label{geom:measure-partition}
 \nu_g=\sum_{\mathfrak t}\nu_{g,\mathfrak t},
\end{equation}
including the case $S=X$.

For $S\ne X$ we group the types by their reduced graph $\Gamma$.
The graph specifies where the labels occur but leaves the interior
classes free to vary. We sum over these classes for fixed cuff lengths.

Fix such a graph, so $E\ne\varnothing$. For $t\in(0,\infty)^E$,
let $x_v(t)$ be the vector of boundary lengths indexed by the flags
at $v$. A loop gives two entries of the same length. For $v\in P$
let $J_v$ be the set of curve labels assigned to its interior.

Choose representatives of the selected surfaces
$Y_v\in\mathcal M_{h_v,n_v}(x_v(t))$, and write $Y=(Y_v)_{v\in P}$.
An assignment chooses a primitive unoriented interior class on
$Y_v$ for each $i\in J_v$. At each selected vertex these classes must
be distinct and their geodesic representatives must have connected
union and fill $Y_v$. Write $\mathscr C_\Gamma(Y)$ for the set
of all such assignments.
For $c\in\mathscr C_\Gamma(Y)$, let $\mathcal L(c,t,Y)$ be the ordered
pair of observed lengths, using the cuff length for each label
on an edge. For Borel $A\subset(0,\infty)^2$, define
\begin{equation}\label{geom:kernel}
 K_\Gamma(t;A)=
 \int_{\prod_{v\in P}\mathcal M_{h_v,n_v}(x_v(t))}
 \sum_{c\in\mathscr C_\Gamma(Y)}
       \mathbf1_A\bigl(\mathcal L(c,t,Y)\bigr)
 \prod_{v\in P}\dd\omega_{h_v,n_v}(Y_v).
\end{equation}
We count each assignment once, even if several give the same length
vector. An isometry between representatives transports the assignments
bijectively and preserves their ordered lengths. If $P=\varnothing$,
the unique empty assignment gives a unit point mass at the ordered
pair of marked cuff lengths. For $H$ nonnegative Borel or integrable
against the kernel, write $K_\Gamma(t;H)=\int H\dd K_\Gamma(t;\cdot)$.

\emph{Measurability.} Use Fenchel--Nielsen coordinates on the
marked cut surfaces, allowing the boundary lengths to vary.
Substitute $x_v(t)$, retaining the boundary labels even when lengths
coincide. By \hyperlink{geom-metric-independence}{metric independence},
the countable set of admissible assignments is fixed on each chart.
The ordered length maps are continuous, so the sum in
\eqref{geom:kernel} is Borel.
The sum is invariant under changes of marking. Choose a locally
finite partition of unity on a countable orbifold atlas. In each
chart multiply the sum by the corresponding function in the partition
and the smooth fiber density, then divide by the order of the chart
group. Extend by zero and integrate in the fiber coordinates. By Tonelli's theorem
the result is Borel in $t$. Summing over the charts gives a Borel
kernel for every positive $t$. For $F_H$ and $E_H$ of
Section~\ref{sec:coefficients}, retain $s$ as an extra parameter and
apply the same argument to the positive and negative parts of
$\Re H$ and $\Im H$. This gives joint measurability.

\emph{Support and finiteness.}
Choose complementary metrics with the prescribed boundary lengths
and glue all pieces with arbitrary twists. Each assignment gives an
admissible record on the resulting surface. Lemma~\ref{geom:perimeter}
therefore gives $K_\Gamma(t;W_b)=0$ for $t\notin D_{\Gamma,b}$.

By \cite[Lemma~2.2]{AMI}, a bordered surface of signature $(h,n)$
has at most $205(2h-2+n)e^b$ primitive interior geodesics of length
at most $b$. For bounded Borel $H$ supported in $W_b$, the sum in
\eqref{geom:kernel} with $|H|$ in place of $\mathbf1_A$ is at most
$\|H\|_\infty\prod_{v\in P}[205(2h_v-2+n_v)e^b]^{|J_v|}$.
Each moduli space in \eqref{geom:kernel} has finite volume, so
$K_\Gamma(t;W_b)<\infty$ for every fixed $t$. On the closed
surface $X$ the same count gives
\begin{equation}\label{geom:fixed-genus-domination}
 \left|\sum_{\gamma_1\ne\gamma_2}H(\ell_1,\ell_2)\right|
 \le [205(2g-2)e^b]^2\|H\|_\infty.
\end{equation}
Applying \eqref{geom:fixed-genus-domination} to $|H|$ extends
\eqref{geom:measure-partition} to bounded Borel tests supported in $W_b$
by absolute convergence.

\subsection{Graph symmetries and the unfolding formula}\label{sec:graph-symmetries}

Let $\mathfrak A_\Gamma$ be the group of permutations of vertices
and flags preserving incidence, the pairing of flags, vertex genera
and the distinction between selected and complementary vertices.
Each label stays on its assigned vertex or edge. Two unmarked parallel
edges may be interchanged. The two flags of a marked loop may
also be exchanged because the mark belongs to the edge.
Each such relabeling of the boundary data induces a bijection
between the corresponding sets of assignments in
\eqref{geom:kernel}.

For $g\ge3$ we use the normalization \eqref{eq:torus-normalization}
on all cut components, as in the integration formula for ordered,
oriented multicurves
\cite[Theorem~2.5, Remarks~2.7--2.8 and \S2.3.4]{AMI}.
We also give a version of the formula that restricts the sum
to a prescribed set of assignments. We use it in the next
subsection to count pairs of figure-eights on a pair of pants.

\begin{proposition}[Exact unfolding]\label{geom:unfolding}
Fix $g\ge3$ and let $\Gamma$ be the reduced graph of an admissible
record in genus $g$ with at least one edge. Let $P_{\Gamma,g}$ be
the sum of $\nu_{g,\mathfrak t}$ over the types in \eqref{geom:measure-partition}
whose reduced graph is isomorphic to $\Gamma$. Then
\begin{equation}\label{geom:unfolding-formula}
 P_{\Gamma,g}(H)=\frac1{|\mathfrak A_\Gamma|V_g}
 \int_{(0,\infty)^E}
 K_\Gamma(t;H)
 \prod_{v\in Q}V_{h_v,n_v}(x_v(t))
 \prod_{e\in E}t_e\,\dd t_e.
\end{equation}
The identity holds for nonnegative Borel tests and for bounded Borel
tests supported in $W_b$.

Let $\mathcal B$ be a set of triples $(t,Y,c)$, Borel in marked
charts and invariant under mapping classes of the selected surfaces
fixing each boundary component setwise and under the relabelings
induced by $\mathfrak A_\Gamma$. Define $P^{\mathcal B}_{\Gamma,g}$
by inserting $\1_{\mathcal B}(t,Y,c)$ in the pair count before
averaging, and $K^{\mathcal B}_\Gamma$ by inserting the same factor
in the sum in \eqref{geom:kernel}. Then \eqref{geom:unfolding-formula}
holds with $P^{\mathcal B}_{\Gamma,g}$ and $K^{\mathcal B}_\Gamma$
in place of $P_{\Gamma,g}$ and $K_\Gamma$, respectively.
\end{proposition}
\begin{proof}
On an oriented surface of genus $g$, a realization $R$ of $\Gamma$
specifies a multicurve $C$ up to isotopy, the selected components
and the label locations. Its graph is isomorphic to $\Gamma$, but
$R$ specifies neither an isomorphism nor the interior classes.
Let $G$ be the orientation-preserving mapping class group and
$G_\Gamma$ the stabilizer of $R$. Temporarily order and orient the
cuffs of $C$. Let $G_0$ be the subgroup fixing each oriented cuff. The observed
geodesics remain labeled and unoriented, including marked cuffs.

The surface orientation distinguishes the two sides of each
oriented cuff. Hence $G_0$ fixes both flags of every edge. Since $\Gamma$ is
connected and has an edge, every vertex is incident to a fixed flag.
Conversely, an element of $G_\Gamma$ fixing each flag individually fixes
every cuff with its orientation. Every automorphism in $\mathfrak A_\Gamma$
is realized by orientation-preserving homeomorphisms between the
corresponding cut components, since their signatures agree. Adjusting
these maps in boundary collars makes them compatible with the gluing.
We therefore have the exact sequence
\begin{equation}\label{geom:flag-exact-sequence}
 1\longrightarrow G_0\longrightarrow G_\Gamma
 \longrightarrow\mathfrak A_\Gamma\longrightarrow1.
\end{equation}

The same gluing argument shows that $G$ acts transitively on the
realizations of $\Gamma$. By Proposition~\ref{geom:cut-record},
the pairs with realization $R$ are indexed by its admissible
interior assignments.

Fix $\mathcal B$, allowing $\1_{\mathcal B}\equiv1$ for the
unrestricted case. Let $\mathcal T$ denote Teichm\"uller space.
For nonnegative $H$ and a marked metric $X$, put
\[
 f_R(X)=\sum_{\substack{c\in\mathscr C_\Gamma(Y)\\(t,Y,c)\in\mathcal B}}
             H(\mathcal L(c,t,Y)).
\]
Here $t$ and $Y$ are obtained by cutting $X$ along the geodesic
representatives of the cuffs of $R$. The two invariance conditions
make the sum independent of the markings of the cut pieces and of
the identification of the graph with $\Gamma$. On marked charts
the sum is Borel because the assignments form a countable set,
the length maps are continuous and $\mathcal B$ is Borel.
The left action of $G$ gives $f_{\phi R}(X)=f_R(\phi^{-1}X)$,
so $f_R$ is $G_\Gamma$-invariant.
Writing $\dd\omega$ for unnormalized WP orbifold measure on each
quotient, we obtain
\[
\begin{aligned}
 V_g P^{\mathcal B}_{\Gamma,g}(H)
 &=\int_{G\backslash\mathcal T}
     \sum_{\phi G_\Gamma\in G/G_\Gamma}
     f_R(\phi^{-1}X)\dd\omega(X)\\
 &=\int_{G_\Gamma\backslash\mathcal T} f_R\dd\omega
 =\frac{1}{|\mathfrak A_\Gamma|}
   \int_{G_0\backslash\mathcal T} f_R\dd\omega .
\end{aligned}
\]
The second equality unfolds the orbit of $R$. The last uses
\eqref{geom:flag-exact-sequence} and the degree of the orbifold
cover, including at points with nontrivial stabilizers.

It remains to integrate over $G_0\backslash\mathcal T$.
For the cutting homomorphism, regard each boundary circle of the
cut surface as a labeled puncture. Since the cuffs are disjoint,
essential and pairwise nonisotopic, the kernel is generated by
the cuff twists \cite[Proposition~3.20]{FarbMargalit}. The image
of $G_0$ is the product of the mapping class groups of the cut
components with each boundary circle preserved setwise throughout
isotopy. Indeed, $G_0$ fixes every flag, and representatives fixed
in boundary collars glue.

By Wolpert's formula in Fenchel--Nielsen coordinates
\cite[Theorem~2.1]{MP}, the WP measure factors into the cut-surface
measures and $\prod_e\dd t_e\,\dd\theta_e$. A Dehn twist shifts
$\theta_e$ by $t_e$. Modulo the cuff twists, $\theta_e$ thus lies
on a circle of length $t_e$. The finite group $G_{\rm chart}$
of a chart on the cut moduli spaces can still act on these circles.
For example,
the hyperelliptic involution of a one-holed torus rotates its boundary
by half a turn, translating the gluing twist there by $t_e/2$.

Since $G_{\rm chart}$ preserves the twist measures and permutes
the assignments, we integrate over the full twist circles and
divide by $|G_{\rm chart}|$ once. The cut-surface measures already
include this factor by \eqref{eq:torus-normalization}. No further
division by assignment stabilizers is needed.

The restriction $\mathcal B$ involves neither the gluing twists
nor the complementary metrics. Integration over the twist circles
gives $\prod_e t_e$. Integration over the complementary and
selected metrics gives the volumes $V_{h_v,n_v}(x_v(t))$ and
the kernel $K^{\mathcal B}_\Gamma(t;H)$, respectively. This proves
\eqref{geom:unfolding-formula} with the stated restriction by
Tonelli's theorem. For bounded Borel tests supported in $W_b$,
apply the formula to $|H|$. The unrestricted count in
\eqref{geom:fixed-genus-domination} bounds the restricted sum
for $|H|$, so the integral converges absolutely and the identity
follows by linearity.
\end{proof}

\emph{Single curves.}
For one curve with proper support, the proof of
Proposition~\ref{geom:unfolding} applies with one length variable
and the window $(0,b]$. The label marks a cuff for a simple geodesic
and specifies a filling interior class for a nonsimple one.

\paragraph*{\hypertarget{geom-subsurface-unfolding}{Unfolding for a distinguished subsurface.}}
For $g\ge3$ we can also use \eqref{geom:unfolding-formula} to count
connected proper subsurfaces of negative Euler characteristic with
essential boundary. Cut along one
representative of each boundary class and distinguish the vertex
corresponding to the subsurface. Each complementary annulus gives
a loop at this vertex. Conversely, trim boundary collars from the
distinguished cut component before regluing, including a collar
at each end of every loop. This recovers the original subsurface
up to ambient isotopy, independently of the collar choices.

The construction is equivariant under the mapping class group.
For a fixed graph the orbit sum counts each isotopy class once,
with its boundary numbering if one is prescribed. Automorphisms
must preserve the distinguished vertex and any such numbering.
If the boundary circles have distinct cuffs, the closure of the
distinguished component is the unique embedded representative of the class
with geodesic boundary. In either case replace the assignment sum by a
nonnegative invariant Borel function of the cuff lengths and the
distinguished piece.

\emph{Genus assignments.}
Fix $g$ and a graph template. Number the complementary vertices
to list the nonnegative genus vectors $\mathbf q$ satisfying
stability and \eqref{geom:euler}. The template automorphism group
$\mathfrak A_0$ acts on these vectors. The stabilizer of $\mathbf q$
is the automorphism group of the graph with those genera restored.
Let $\mathcal I_{\mathbf q}$ denote the right side of
\eqref{geom:unfolding-formula}, retaining the full kernel and omitting
only the factor $1/|\mathfrak A_\Gamma|$. A template automorphism permutes
the cuff variables and transports the assignments, preserving the
volume and twist factors. Thus $\mathcal I_{\mathbf q}$ is constant
on each orbit. By the orbit--stabilizer theorem,
\begin{equation}\label{geom:genus-assignments}
 \frac1{|\mathfrak A_0|}\sum_{\mathbf q\text{ labeled}}\mathcal I_{\mathbf q}
 =\sum_{[\mathbf q]}
 \frac{\mathcal I_{\mathbf q}}
 {|\operatorname{Stab}_{\mathfrak A_0}(\mathbf q)|}.
\end{equation}

\subsection{Unfolding for simple curves and local pairs}

Assume $g\ge3$. A simple geodesic gives a single marked edge and
no selected vertex. Proposition~\ref{geom:unfolding} with one label
gives the nonseparating and separating intensities
\begin{equation}\label{geom:simple-one-point}
 \dd\mu_g^{\mathrm{ns}}(x)=\frac{x}{2V_g}V_{g-1,2}(x,x)\,\dd x,
 \qquad
 \dd\mu_g^{\mathrm{sep}}(x)=\frac{x}{2V_g}
 \sum_{h=1}^{g-1}V_{h,1}(x)V_{g-h,1}(x)\,\dd x.
\end{equation}
Exchanging the two sides of a nonseparating cuff gives the factor $1/2$.
For a separating cuff, the half-sum in \eqref{geom:simple-one-point}
comes from \eqref{geom:genus-assignments}. An unequal split appears
twice, with genera $h$ and $g-h$ interchanged. An equal split appears
once and has a stabilizer of order two.

\pagebreak[3]
Let $\nu_g^{SS}$ be the contribution to $\nu_g$ from ordered pairs
of distinct disjoint simple geodesics. The underlying graph has one
of four shapes, namely two loops at one vertex ($A_g$), a bridge
and a loop ($B_g$),
two parallel edges ($C_g$) and a chain ($D_g$). Either label can
lie on the bridge in the second case. Thus
\begin{equation}\label{geom:simple-pair}
 \dd\nu_g^{SS}(x,y)=\frac{xy}{V_g}
 [A_g(x,y)+B_g(x,y)+B_g(y,x)+C_g(x,y)+D_g(x,y)]\,\dd x\,\dd y,
\end{equation}
where
\begin{align}
 A_g(x,y)&=\tfrac14V_{g-2,4}(x,x,y,y),\label{geom:simple-pair-A}\\
 B_g(x,y)&=\tfrac12\sum_{h=1}^{g-1}
 V_{h,1}(x)V_{g-h-1,3}(x,y,y),\label{geom:simple-pair-B}\\
 C_g(x,y)&=\tfrac12\sum_{h=1}^{g-2}
 V_{h,2}(x,y)V_{g-1-h,2}(x,y),\label{geom:simple-pair-C}\\
 D_g(x,y)&=\sum_{\substack{h,k\ge1\\h+k\le g-1}}
 V_{h,1}(x)V_{g-h-k,2}(x,y)V_{k,1}(y).
 \label{geom:simple-pair-D}
\end{align}
In particular, the measures in \eqref{geom:simple-one-point} and
\eqref{geom:simple-pair} are absolutely continuous with respect to
$dx$ and $dx\,dy$, respectively.

For two labeled loops at one vertex the complement is connected.
The loops can be reversed independently, giving the factor $1/4$ in
$A_g$. This term contributes $I_g(dx\,dy)=xyA_g(x,y)\,dx\,dy/V_g$.

In $B_g(x,y)$ the first geodesic gives the bridge and the second
the loop. The side of the bridge disjoint from the second geodesic
has genus $h$. Cutting the other side along the second geodesic
gives a surface of signature $(g-h-1,3)$. Reversing the loop gives
the factor $1/2$, and reversing the pair order gives $B_g(y,x)$.

In the template for $C_g$, exchanging the vertices sends $h$ to
$g-1-h$. Only at equal genera does this exchange preserve the genus
assignment. Hence \eqref{geom:genus-assignments} gives the same
half-sum in \eqref{geom:simple-pair-C} as in
\eqref{geom:simple-one-point}, now with total vertex genus $g-1$.

In the chain giving $D_g$, the edge labels distinguish the leaves
even when their genera agree. Stability requires $h,k\ge1$ at the
leaves and $g-h-k\ge1$ at the middle vertex. A genus-zero vertex of valence
two would identify the two geodesics, whereas a genus-zero vertex
of valence three is allowed in $B_g$.

\emph{The two endpoints of $B_g(x,y)$.}
The first geodesic bounds a one-holed torus exactly when $h=1$ or
$h=g-1$. For $h=1$, the second geodesic lies in the exterior of
the torus and is nonseparating there. The contribution to
\eqref{geom:simple-pair} has density
\[
 \frac{xy}{2V_g}V_{1,1}(x)V_{g-2,3}(x,y,y).
\]
For $h=g-1$, the second geodesic lies in the interior of the torus.
Cutting along it gives a pair of pants, so $V_{0,3}=1$ and the density is
\[
 \frac{xy}{2V_g}V_{g-1,1}(x).
\]
After the volume expansion, these two endpoints give
$\mathcal S_{\mathrm{out}}$ in \eqref{eq:Sout} and
$\mathcal S_{\mathrm{in}}$ in \eqref{eq:Sin}, respectively.

\pagebreak[3]
\emph{Pairs in a selected component.}
Suppose the two interior geodesics have connected union and fill
a component of complexity one. We consider ordinary pants with
connected complement, self-glued pants and a one-holed torus.
In the second case the pair must fill the pants before gluing.
The kernels of Section~\ref{sec:coefficients} give, respectively,
\begin{align}
 \mathcal P_g(H)&=\frac1{6V_g}\int U_H(\mathbf r)
 V_{g-2,3}(\mathbf r)\prod_{i=1}^3r_i\,\dd r_i,
 \label{geom:pants-calibration}\\
 \mathcal P_g^{\mathrm{sg}}(H)&=\frac1{2V_g}\int U_H(t,t,u)
 V_{g-1,1}(u)tu\,\dd t\,\dd u,
 \label{geom:selfglued-calibration}\\
 \mathcal T_g(H)&=\frac1{V_g}\int T_H(u)
 V_{g-1,1}(u)u\,\dd u.
 \label{geom:torus-calibration}
\end{align}
Cuff permutations give $1/6$ in \eqref{geom:pants-calibration}.
In \eqref{geom:selfglued-calibration} the identified circles give
one factor $t\dd t$, and exchanging the loop flags gives $1/2$.
In \eqref{geom:torus-calibration} the selected torus cannot be
exchanged with its complement. Its involution is already counted
in $T_H$ by \eqref{eq:torus-normalization}.

\emph{A filling geodesic and a cuff.}
For ordinary pants with connected complement, suppose the first
geodesic fills the pants and the second is a cuff. The contribution
to $\nu_g(H)$ is
\begin{equation}\label{geom:marked-cuff-calibration}
 \frac1{2V_g}\int F_H(\mathbf r;r_1)V_{g-2,3}(\mathbf r)
                         \prod_{i=1}^3r_i\,\dd r_i.
\end{equation}
Only the two unmarked cuffs may be exchanged. Equivalently, the
three possible marks give equal integrals with weight $1/6$ each.
This is the finite-genus contribution underlying $M_1$ in
\eqref{eq:mixed}.

For self-glued pants, replace $U_H(t,t,u)$ in
\eqref{geom:selfglued-calibration} by $F_H(t,t,u;t)$ for the
identified cuff ($M_2$) or $F_H(t,t,u;u)$ for the other cuff ($M_3$).
Either mark allows the loop flags to be exchanged, giving $1/2$.
In $M_2$, \eqref{geom:perimeter-inequality} reads
$4t+u\le2(\ell_1+t)$, but the cuff gives only one factor $t\dd t$.
If the first geodesic fills the torus and the second is its
boundary ($M_6$), replace $T_H(u)$ in \eqref{geom:torus-calibration} by $E_H(u;u)$.

Reversing the pair replaces $H$ by $H\circ\mathfrak{s}$ and
preserves the symmetry factor.

\emph{Pairs of figure-eights.} Take $H=\1_{(0,L]^2}$ and restrict $U_H$ in
\eqref{geom:pants-calibration} to ordered pairs of distinct
figure-eights. Each fills the pants and winds around two cuffs
\cite[\S2.4]{HeShenWuXue}. A second figure-eight can lie in neither
a complementary disk nor a boundary collar, so the two intersect
and fill the pants. The omitted cuff determines each figure-eight.
Thus cuff permutations act transitively on the six ordered pairs.
Some may exceed the length bound at fixed cuff lengths. Since
$V_{g-2,3}(\mathbf r)$ and the integration measure are symmetric,
permuting the variables gives six equal integrals. Their sum
cancels $1/6$ and recovers G.~Huang's formula
\cite[proof of Proposition~2.4, (2.20)]{HuangFigureEight}
with the lower cutoff on cuff lengths set to zero.

Section~\ref{sec:two-point-expansion} uses these formulas to
derive the entries in Table~\ref{ana:endpoint-table}.

\section{The first-order expansion of the connected two-point measure}\label{sec:analysis}

Fix $b>0$. We first discard pairs for which some component of the
support has complexity $-\chi>3$. Estimate \eqref{ana:high-tail-three}
bounds the cost of this cutoff. Among the remaining pairs we retain
those of rank zero or one, as defined in \eqref{ana:rank}.
By \eqref{ana:positive-omission} the expected number of pairs in
$W_b$ discarded in either step is $O_b(g^{-2})$.
Section~\ref{sec:collision-probability} uses this bound before
centering, even for pairs of unequal lengths.

We expand the contributions of the retained families to $\nu_g$.
We then expand the intensity $\mu_g$ and subtract $\mu_g\otimes\mu_g$
from $\nu_g$ to prove Theorem~\ref{thm:expansion}.

We write $O_b^{\TV}(g^{-k})$ for a signed measure whose total variation
on $(0,b]$ or $W_b=(0,b]^2$, as appropriate, is $O_b(g^{-k})$.
No positive lower bound on length is required.

\subsection{A complexity cutoff for pairs}

For an ordered pair $p=(\gamma_1,\gamma_2)$ let $S(p)$ be its
disk-filled support \eqref{geom:disk-support}. For each integer
$r\ge1$, define $\nu_g^{\le r}$ by restricting the sum in
\eqref{eq:pair-observable} to pairs for which every nonannular
component of $S(p)$ has complexity at most $r$. Thus a pair with
two disjoint components of complexity two passes the cutoff $r=3$.
A pair with $S(p)=X$ is discarded whenever $2g-2>r$.

Use the same construction for any finite union of closed geodesics.
Let $E_r(L)$ be the event that some finite collection of closed
geodesics of total length at most $L$ has a connected union whose
disk-filled support has complexity greater than $r$.
It suffices to consider distinct primitive unoriented geodesics, since
removing repetitions and passing to primitive roots preserve the union
and do not increase the total length.

On a marked chart there are countably many finite lists of such
classes. Two distinct classes give adjacent vertices in the
intersection graph precisely when their geometric intersection
number is positive. Thus connectivity of the union is independent
of the metric. A single simple geodesic has annular support.
For any other connected union, cutting along the distinct cuffs of
its support gives a piece filled by the union, possibly $X$ itself.
The \hyperlink{geom-metric-independence}{argument following
Proposition~\ref*{geom:cut-record}} shows that the union fills the
corresponding piece in every metric. Thus the support complexity is
constant for each list with connected union. The total length varies
continuously, so $E_r(L)$ is Borel.

\emph{A probability bound for connected unions.}
We use $r=3$ for pairs and $r=2$ for single geodesics.
Following Anantharaman and Monk's argument for filling multiloops
\cite[Proposition~6.4]{AMI}, we make the power of $L$ explicit and
choose the genus threshold independently of $L$. For each integer
$r\ge1$ there are constants $B_r>0$ and $g_r$ such that for every $L\ge1$,
\begin{equation}\label{ana:event}
 \mathbb P_g(E_r(L))\le B_r L^{5r+9}e^L g^{-(r+1)}
 \qquad(g\ge g_r).
\end{equation}

\begin{proof}[Proof of \eqref{ana:event}]
Put $q=r+1$ and take $2g-2>2q$. On $E_r(L)$ we first extract a
connected subsurface of complexity $q$ and perimeter at most $2L$
(compare \cite[Lemma~4.19]{AMMobius}).
Subdivide the union at all intersections, putting a vertex on any
circle without intersections. The resulting connected graph has total
edge length at most $L$. Start with a spanning tree and add the other
edges one at a time. For the current graph $G$, let $S_G$ be its
regular neighborhood with all complementary disks filled, and let
$d(G)$ be the number of disks filled. Then
$-\chi(S_G)=-\chi(G)-d(G)$.

Each new edge attaches a band to the \emph{unfilled} neighborhood
and cuts one complementary component along an arc. Cutting a disk
produces two disks, and cutting any other component leaves the
existing disks intact. Thus $d(G)$ cannot decrease. Since $-\chi(G)$
increases by one, $-\chi(S_G)$ increases by at most one. It starts
at $-1$ and ends at a value at least $q$, so it attains $q$.

At the first such stage $S_G$ is proper since $q<2g-2$.
A boundary circle cannot bound a disk on the complementary side, as
all such disks have been filled. If it bounded a disk containing $S_G$,
each other boundary circle would cut off a complementary disk inside it.
Thus $S_G$ itself would be a disk, contrary to $q>0$.
All boundary circles are therefore essential.
As in Lemma~\ref{geom:perimeter}, take narrow strips along the edges and
disks of radius $\varepsilon$ at the vertices. If $\ell(G)$ is the
sum of the edge lengths, the perimeter is at most
$2\ell(G)+O_G(\varepsilon)$, including the arcs at vertices of
degree one. Filling disks and straightening the remaining circles can
only decrease this length. Letting $\varepsilon\downarrow0$ gives the
bound $2L$, counting parallel boundary circles separately.

We now bound the expected number of such subsurfaces. For
$2h-2+n=q$ and $n\ge1$, let $N_{h,n}(X,L)$ count isotopy classes
of connected subsurfaces of signature $(h,n)$ whose boundary circles
are essential and have geodesic representatives of total length at
most $2L$, counted with multiplicity. Then
$\mathbb P_g(E_r(L))\le\sum_{h,n}\E_g N_{h,n}(X,L)$.

To estimate each expectation, number the $n$ boundary circles and group
the subsurfaces by the partition of these circles among the complementary
components and by the genera of those components. Denote the set of
possible data by $\mathcal R_g(h,n)$, as in
\cite[Definition~4.13]{AMI}. Numbering the circles increases
the count by at most $n!$, which is bounded in terms of $q$.

Let $x_i$ be the length of the geodesic representative of the
$i$th boundary circle. Apply the
\hyperlink{geom-subsurface-unfolding}{unfolding formula} for a distinguished subsurface
in Section~\ref{sec:graph-symmetries} on $\sum_i x_i\le2L$.
Numbering the boundary circles fixes every flag at the selected
vertex. The two boundary circles of a complementary annulus give
one loop in the reduced graph. Its cuff of length $t$ contributes
$2t$ to the perimeter and one factor $t\,\dd t$ to the integral
\cite[Notation~4.17 and (5.4)]{AMI}.
We identify these lengths before estimating the volumes, as in
\cite[Lemma~4.2, discussion of (4.8)]{HeEtAl}. With $a$ such annuli
there are $n-a$ independent lengths. Integrating their length
factors gives $O_q(L^{2(n-a)})$, hence $O_q(L^{2n})$ for $L\ge1$.

The volume polynomial of the subsurface has degree $6h-6+2n=3q-n$
in the boundary lengths. The stable complementary components have
total boundary length at most $\sum_i x_i\le2L$. By
\cite[(2.8)--(2.9)]{AMI}, their volume product is at most $e^L$
times its value at zero. Writing $(g_j,n_j)$ for the complementary
signatures, we obtain
\[
 \E_g N_{h,n}(X,L)
 \le C_q L^{2n}(1+2L)^{3q-n}e^L
 \frac{V_{h,n}(0)}{V_g}
 \sum_{R\in\mathcal R_g(h,n)}
 \prod_{j:\,2g_j-2+n_j>0} V_{g_j,n_j}(0).
\]
The distinguished subsurface alone contributes $q$ to the rank
in \cite[Definition~5.17]{AMI}. Thus every $R$ has rank at least
$q$. By \cite[Lemma~5.21]{AMI} at order $q$, the sum over $R$,
including the factor $V_{h,n}(0)/V_g$, is $O_q(g^{-q})$.
Bounding $3q-n$ by $3q$ and using
$2n+3q=5r+9-4h\le5r+9$ proves \eqref{ana:event}.
Taking the maximum of the genus thresholds over the finitely many
signatures gives $g_r$ independent of $L$.
\end{proof}

\pagebreak[3]
\begin{lemma}[Error from the complexity cutoff]\label{ana:high-tail}
Put $L_b=\max(1,2b)$. For every integer $r\ge1$ there is a constant
$A_r$ such that, for all $b>0$ and $g\ge g_r$,
\begin{equation}\label{ana:high-tail-general}
 \|\nu_g-\nu_g^{\le r}\|_{\TV(W_b)}
 \le A_r L_b^{5r+9}e^{2b+L_b}g^{1-r}.
\end{equation}
In particular, for $g\ge g_3$,
\begin{equation}\label{ana:high-tail-three}
 \|\nu_g-\nu_g^{\le3}\|_{\TV(W_b)}
 \le C(1+b)^{24}e^{4b}g^{-2}.
\end{equation}
\end{lemma}
\begin{proof}
Each component of $S(p)$ is the disk-filled support of the geodesics
it contains. If the geodesics are disjoint, take small disjoint regular
neighborhoods $N_1,N_2$. A disk complementary to $N_1$ misses $N_2$,
since $N_2$ is connected and contains an essential curve. The same holds
with the indices interchanged. Conversely, a disk complementary to
$N_1\cup N_2$ has its boundary on just one neighborhood and remains
complementary to that neighborhood alone. Thus the disk fillings agree.
If the geodesics intersect, their union is connected
and the assertion is immediate.

For a discarded pair in $W_b$, the one or two geodesics on a component
of complexity greater than $r$ have total length at most $2b$. Thus
$X\in E_r(L_b)$. Let $K_b(X)$ count primitive unoriented geodesics of
length at most $b$ on $X$. On each surface $X$, the count used in
\eqref{geom:fixed-genus-domination} bounds the number of discarded
ordered pairs by
\[
 K_b(X)(K_b(X)-1)\mathbf1_{E_r(L_b)}(X)
 \le [205(2g-2)e^b]^2\mathbf1_{E_r(L_b)}(X).
\]
Taking expectations and using \eqref{ana:event} proves
\eqref{ana:high-tail-general}, with $A_r=410^2B_r$.  The omitted measure
is positive, so its mass is its total variation.  Finally
$L_b\le2(1+b)$ and $2b+L_b\le4b+1$ give
\eqref{ana:high-tail-three} with $C=e\,2^{24}A_3$.
\end{proof}

\subsection{Uniform kernel bounds and absolute convergence}

The kernel \eqref{geom:kernel} integrates only over the selected
components, so changing the complementary genera leaves it unchanged.
We also use $\Gamma$ for the graph template when the complementary
genera are unspecified.

Fix a template $\Gamma$ with at least one edge and each selected
component of complexity at most three. By Lemma~\ref{geom:perimeter},
$d_\Gamma=|E|\le10$.
The possible signatures at the selected vertices are
\[
 (0,3),(1,1),(0,4),(1,2),(0,5),(1,3),(2,1).
\]
For $v\in P$ put $s_v=|J_v|$ and $k_v=2h_v-2+n_v$. We use the domain
$D_{\Gamma,b}$ of \eqref{geom:cuff-domain} and the measure
$d\lambda_\Gamma(t)=\prod_e t_e\,dt_e$. By Lemma~\ref{geom:perimeter},
$K_\Gamma(t;W_b)=0$ outside $D_{\Gamma,b}$.

\begin{lemma}[Uniform kernel bound on $W_b$]\label{ana:kernel}
There is a constant $C_0\ge1$ depending only on the seven signatures
above such that, for every such template and every $b>0$,
\begin{equation}\label{ana:kernel-bound}
 K_\Gamma(t;W_b)\le C_0e^{2b}(1+b)^{16}
 \quad\text{for all }t\in(0,\infty)^E.
\end{equation}
If $\zeta$ is a finite signed measure on $D_{\Gamma,b}$, then
\begin{equation}\label{ana:kernel-operator}
 \left\|\int K_\Gamma(t;\,\cdot\cap W_b)\,d\zeta(t)\right\|_{\TV}
 \le C_0e^{2b}(1+b)^{16}\|\zeta\|_{\TV}.
\end{equation}
The one-point and two-point coefficient integrals in
Section~\ref{sec:coefficients} are absolutely convergent on $(0,b]$
and $W_b$, respectively, and define measures consistently as $b$
varies.
\end{lemma}
\begin{proof}
Integrating the bound preceding \eqref{geom:fixed-genus-domination}
with $H=\mathbf1_{W_b}$ over the selected moduli spaces gives
\begin{equation}\label{ana:fiber-bound}
 K_\Gamma(t;W_b)\le
 \prod_{v\in P}(205k_ve^b)^{s_v}
 \prod_{v\in P}V_{h_v,n_v}(x_v(t)).
\end{equation}
There are at most two interior labels, so $\sum_{v\in P}s_v\le2$.
Each selected volume polynomial has degree
$6h_v-6+2n_v=3k_v-n_v\le8$ in the boundary lengths.
There are at most two such factors, each evaluated at lengths at
most $4b$ on $D_{\Gamma,b}$. This gives the power $16$ in
\eqref{ana:kernel-bound}. When $P=\varnothing$, the kernel is a
unit point mass, so $K_\Gamma(t;W_b)\le1$.

For a Borel function $H$ supported in $W_b$ with $|H|\le1$,
\[
 \left|\int K_\Gamma(t;H)\,d\zeta(t)\right|
 \le\int K_\Gamma(t;W_b)\,d|\zeta|(t).
\]
Taking the supremum over $H$ proves \eqref{ana:kernel-operator}.

The $\lambda_\Gamma$-mass of $D_{\Gamma,b}$ is
\begin{equation}\label{ana:simplex-mass}
 \lambda_\Gamma(D_{\Gamma,b})
 =\frac{(4b)^{2d_\Gamma}}{(2d_\Gamma)!}\prod_e w_e^{-2}.
\end{equation}
To see this, set $u_e=w_et_e$ and integrate $\prod_e u_e$ over
$\sum u_e\le4b$.

For a single label the perimeter bound is $2b$. On a selected
component there are at most $205k_v e^b$ primitive unoriented
interior geodesics of length at most $b$. For a simple geodesic
the kernel is a point mass at the cuff length.

For a bounded test $H$ supported in $W_b$ we have
$K_\Gamma(t;|H|)\le\|H\|_\infty K_\Gamma(t;W_b)$.
Where the kernel contributes, each cuff length is at most $4b$ for
a pair and $2b$ for a single label. The weights in Section~\ref{sec:coefficients} are bounded on
these ranges because $S$ and $C$ in \eqref{eq:m0} extend continuously
to zero and the fixed volumes are polynomials. Thus
\eqref{ana:kernel-bound}, \eqref{ana:simplex-mass} and their one-point
analogues give absolute convergence. The defining integrals do not
depend on the choice of window containing the support of the test.
\end{proof}

We will approximate the complementary volume factors uniformly in $t$.
For bounded real-valued Borel weights $w,\widetilde w$ on
$D_{\Gamma,b}$, apply \eqref{ana:kernel-operator} with
$d\zeta=(w-\widetilde w)\,d\lambda_\Gamma$. The difference of the two
weighted kernel integrals has total variation on $W_b$ at most
\begin{equation}\label{ana:weight-replacement}
 C_0e^{2b}(1+b)^{16}\lambda_\Gamma(D_{\Gamma,b})
 \sup_{D_{\Gamma,b}}|w-\widetilde w|.
\end{equation}

\emph{Short cuffs.}
To see how the integral behaves near zero, integrate $t_e\,dt_e$
up to $\delta>0$, apply \eqref{ana:simplex-mass} to the other
variables and sum over $e$. This gives
\begin{equation}\label{ana:thin-mass}
 \lambda_\Gamma\{t\in D_{\Gamma,b}:\min_e t_e\le\delta\}
 \le\frac{\delta^2}{2}\frac{(4b)^{2d_\Gamma-2}}{(2d_\Gamma-2)!}
       \sum_e\prod_{f\ne e}w_f^{-2}.
\end{equation}
For $d_\Gamma=1$ the zero-dimensional integral equals one.
In $\Pi_3$ and $M_6$ the only cuff has length $u$. Since $S$ is
bounded on $[0,4b]$, \eqref{ana:kernel-bound} and \eqref{ana:thin-mass}
bound the contribution of $0<u\le\delta$ to each of $\Pi_3(W_b)$ and
$M_6(W_b)$ in \eqref{eq:Pi} and \eqref{eq:mixed} by $O_b(\delta^2)$.

\subsection{Summing over complementary genera}

Fix a graph template $\Gamma$ satisfying the component cutoff $r=3$.
As the labeled genus assignment in \eqref{geom:genus-assignments}
varies at fixed $g\ge3$, only the complementary volumes change in
the integrand of \eqref{geom:unfolding-formula}. Number the complementary
vertices $1,\ldots,m$ and write $(q_j,n_j)$ for the signature at
vertex $j$. Set
\[
 N=2g-2,\qquad K=\sum_{v\in P}k_v,\qquad m=|Q|,
 \qquad c_j=2q_j-2+n_j\quad(j\in Q).
\]
Stability and the Euler identity give
\begin{equation}\label{ana:euler}
 c_j\ge1,\qquad \sum_{j=1}^m c_j=N-K.
\end{equation}
By Lemma~\ref{geom:perimeter}, $K\le6$, $m\le11$ and $n_j\le20$.
For the classification of pairs and the large-genus estimates take
$N>6$. Then $N-K>0$, so every admissible assignment has $m\ge1$.
Define its rank by
\begin{equation}\label{ana:rank}
 \rho=N-\max_j c_j
       =K+\sum_{j\ne j_*}c_j,
\end{equation}
where $j_*$ is any maximizing complementary vertex. As in
\cite[Definition~5.17]{AMI}, $\rho$ is the total complexity outside
a complementary component of maximal complexity. In particular,
$\rho\ge K+m-1$.

If $\rho\le1$, then $c_{j_*}\ge N-1>N/2$, so $j_*$ is unique.
Write $(g-d_*,n_*)$ for its signature. Since $c_{j_*}=N-\rho$,
we have $2d_*=\rho+n_*$. Fix the template, the vertex $j_*$ and
the genera of the other complementary vertices. As $g$ varies,
only the genus at $j_*$ changes. The resulting graphs form a
\emph{family} with $d_*$ and $n_*$ fixed. We identify families
related by a label-preserving template isomorphism as in
\eqref{geom:genus-assignments}.

By \cite[Theorem~1.2]{MZ}, there are constants $A_\pm>0$ such that
for every stable signature $(q,n)$ with $0\le n\le20$,
\begin{equation}\label{ana:volume-comparison}
 A_-(4\pi^2)^{c-1}\frac{(c-1)!}{\sqrt c}
 \le V_{q,n}(0)\le
 A_+(4\pi^2)^{c-1}\frac{(c-1)!}{\sqrt c},
 \qquad c=2q-2+n\ge1.
\end{equation}
For each fixed $n$ and large $q$, the factors $\sqrt q$ and $\sqrt c$
are comparable. The range of $n$ is finite, so we can absorb the
remaining stable signatures into $A_\pm$. This includes genus-zero
pieces and the one-holed torus with the normalization
\eqref{eq:torus-normalization}. The lower bound also applies to the
denominator $V_g$ with $c=N,n=0$.

\pagebreak[3]
With two complementary components, excluding the endpoints of the
factorial sum can save a power of $g$. We need both estimates below.
\begin{lemma}[Factorial convolutions]\label{ana:factorials}
For integers $A\ge0$, $m\ge1$,
\begin{equation}\label{ana:factorial-full}
 \sum_{\substack{a_1+\cdots+a_m=A\\a_j\ge0}}\prod_j a_j!
 \le3^{m-1}A!.
\end{equation}
For $A\ge2$,
\begin{equation}\label{ana:factorial-interior}
 \sum_{a=1}^{A-1}a!(A-a)!\le4(A-1)!.
\end{equation}
\end{lemma}
\begin{proof}
For two factors divide by $A!$.  When $A\ge2$ the two endpoints
contribute two, and each interior binomial coefficient is at least $A$.
Thus $\sum_{a=0}^A\binom Aa^{-1}\le3$. The cases $A=0,1$ are direct, and
induction by convolution proves \eqref{ana:factorial-full}.
For \eqref{ana:factorial-interior} check $A=2,3$ directly.  When
$A\ge4$, the two terms $a=1,A-1$ contribute $2/A$ after division by
$A!$.  The other $A-3$ reciprocal binomial coefficients sum to at most
$2(A-3)/(A(A-1))\le2/A$.  Multiplication by $A!$ concludes the proof.
\end{proof}

Anantharaman and Monk bound the contribution of realizations of
large rank \cite[Lemma~5.21]{AMI} and adapt the estimate to include
additional cylinders \cite[Lemma~B.2]{AMGap}. In their analysis of
a single nonsimple geodesic, Hide, Macera and Thomas
\cite[Lemma~2.13]{HMT} also truncate the sum over complementary
genera. At $k=1$ their cutoff is $\max_j(c_j-1)\le 2g-5$,
equivalently $\rho\ge2$.

\pagebreak[3]
\begin{proposition}[Truncating the sum over complementary genera]\label{ana:genus-sum}
Fix a graph template $\Gamma$ satisfying the component cutoff $r=3$.
For the admissible assignments to its numbered complementary vertices,
we have
\begin{equation}\label{ana:all-genus-sum}
 \sum_{\mathbf q\ \mathrm{admissible}}
 \frac{\prod_{j=1}^m V_{q_j,n_j}(0)}{V_g}
 =O_\Gamma\bigl(g^{-(K+m-1)}\bigr),
\end{equation}
and
\begin{equation}\label{ana:omitted-genus-sum}
 \sum_{\substack{\mathbf q\ \mathrm{admissible}\\\rho\ge2}}
 \frac{\prod_{j=1}^m V_{q_j,n_j}(0)}{V_g}
 =O_\Gamma(g^{-2}).
\end{equation}
We now sum over all templates satisfying the cutoff.
Let $\nu_g^{\rm ret}$ be the contribution to $\nu_g^{\le3}$ from
pairs whose genus assignments have rank at most one. There are
$C>0$ and $g_0$ such that for every $b>0$ and $g\ge g_0$,
\begin{equation}\label{ana:positive-omission}
 0\le\nu_g-\nu_g^{\rm ret},\qquad
 \|\nu_g-\nu_g^{\rm ret}\|_{\TV(W_b)}
 \le C(1+b)^{36}e^{4b}g^{-2}.
\end{equation}
\end{proposition}
\begin{proof}
Fix a template and take $N\ge\max(2K,K+m)$. If there are no admissible
assignments, both sums vanish. Otherwise $m\ge1$. Put
$\alpha_{\Gamma,\mathbf q}=\prod_jV_{q_j,n_j}(0)/V_g$.
By \eqref{ana:euler} and \eqref{ana:volume-comparison}, absorbing
$(4\pi^2)^{-(K+m-1)}$ into $C_\Gamma$, we obtain
\[
 \alpha_{\Gamma,\mathbf q}\le C_\Gamma
 \frac{\sqrt N}{\prod_j\sqrt{c_j}}
 \frac{\prod_j(c_j-1)!}{(N-1)!}.
\]
Since some $c_j\ge(N-K)/m$ and all the other $c_j$ are at least one,
\[
 \frac{\sqrt N}{\prod_j\sqrt{c_j}}
 \le\sqrt{\frac{mN}{N-K}}\le\sqrt{2m}
 \qquad(N\ge2K).
\]
Put $u_j=c_j-1$, so $\sum_j u_j=A=N-K-m$. Each tuple $(u_1,\ldots,u_m)$
determines at most one admissible assignment since
$q_j=(u_j+3-n_j)/2$. All summands are nonnegative, so we can drop
the parity and genus restrictions and sum over all nonnegative
integer tuples of sum $A$.
By \eqref{ana:factorial-full},
\begin{equation}\label{ana:sum-factorial-ratio}
 \sum_{\mathbf q}\alpha_{\Gamma,\mathbf q}
 \le C_\Gamma\frac{(N-K-m)!}{(N-1)!}.
\end{equation}
The factorial ratio is the reciprocal of a product of $K+m-1$
consecutive integers ending at $N-1$, with the empty product equal to
one. This proves \eqref{ana:all-genus-sum}.

For the sum over assignments of rank at least two,
\eqref{ana:all-genus-sum} gives \eqref{ana:omitted-genus-sum}
immediately if $K+m-1\ge2$.
Otherwise the only possibilities are $(K,m)=(0,1),(1,1),(0,2)$.
The first two have rank zero and one, respectively, and no omitted
assignments. For $(K,m)=(0,2)$ we have $\rho=\min(c_1,c_2)$.
Thus $\rho\ge2$ excludes both endpoints of the sum over
$u_1+u_2=N-2$. Applying \eqref{ana:factorial-interior} gives
\[
 \sum_{\rho\ge2}\alpha_{\Gamma,\mathbf q}
 \le C_\Gamma\frac{(N-3)!}{(N-1)!}=O_\Gamma(g^{-2}).
\]

To pass from volumes with all boundary lengths set to zero to the
pair measure, we use the bound
$V_{q,n}(x)\le V_{q,n}(0)\exp(\frac12\sum_i x_i)$
from \cite[equation~(2.9)]{AMI}.
Each edge $e$ has $2-a_e$ complementary flags. It either meets a selected
vertex or carries a label, so $2-a_e\le a_e+2m_e$ even for a loop at
a complementary vertex. Hence on $D_{\Gamma,b}$,
\begin{equation}\label{ana:boundary-exponential}
 \frac12\sum_{j\in Q}\sum_i x_{j,i}(t)
 =\sum_e(1-a_e/2)t_e
 \le\frac12\sum_e(a_e+2m_e)t_e\le2b.
\end{equation}
The product of complementary volumes is consequently at most
$e^{2b}\prod_jV_{q_j,n_j}(0)$. By \eqref{ana:kernel-bound},
$K_\Gamma(t;W_b)\le Ce^{2b}(1+b)^{16}$. Since $2|E|\le20$,
\eqref{ana:simplex-mass} gives $\lambda_\Gamma(D_{\Gamma,b})\le C(1+b)^{20}$.
In the unfolding formula, summing over labeled genus assignments
as in \eqref{geom:genus-assignments} introduces the factor
$1/|\mathfrak A_0|\le1$. Applying \eqref{ana:omitted-genus-sum}
and summing over the finitely many templates gives
\[
 \|\nu_g^{\le3}-\nu_g^{\rm ret}\|_{\TV(W_b)}
 \le C(1+b)^{36}e^{4b}g^{-2}.
\]
Adding Lemma~\ref{ana:high-tail} proves
\eqref{ana:positive-omission}.
\end{proof}

In Section~\ref{sec:collision-probability} we associate to each
ordered pair of distinct contributing subsurfaces a distinct
omitted pair of geodesics. Estimate \eqref{ana:positive-omission}
applies whether or not their lengths agree.

\subsection{The volume ratio for a fixed genus shift}

For a family of rank at most one, write $(d,n)=(d_*,n_*)$.
The signature at $j_*$ is $(g-d,n)$ and $2d-n=\rho$.
We factor the volume ratio as
\[
 \frac{V_{g-d,n}(z)}{V_g}
 =\frac{V_{g-d,n}(0)}{V_g}\,
  \frac{V_{g-d,n}(z)}{V_{g-d,n}(0)}.
\]
We use the expansion of Mirzakhani and Zograf \cite{MZ} at zero
boundary lengths for the first factor and that of Anantharaman and
Monk \cite{AMV} on a fixed box for the second. For $z_i\to\infty$
with $z_i=O(\sqrt g)$ for every $i$, see Guillermit
\cite[Theorem~5]{Guillermit}.

Put $F_n(z)=\prod_{i=1}^n S(z_i)$ and let $G_n(z)$ be the coefficient
of $h^{-1}$ in the expansion of $V_{h,n}(z)/V_{h,n}(0)$.
By \cite[Theorem~1.5]{AMV},
\begin{align}\label{ana:Gn}
 G_n(z)={}&\frac1{\pi^2}\sum_i
  \left[C(z_i)+1-\left(\frac{z_i^2}{16}+2\right)S(z_i)\right]
        \prod_{j\ne i}S(z_j)\notag\\
 &-\frac1{2\pi^2}\sum_{i<j}
   [C(z_i)C(z_j)+1-2S(z_i)S(z_j)]\prod_{k\notin\{i,j\}}S(z_k).
\end{align}
All values at zero are defined by continuity.

\pagebreak[3]
\begin{lemma}[Fixed-shift volume ratio]\label{ana:fixed-shift}
Fix integers $d\ge0$ and $n\ge1$ with $\rho=2d-n\ge0$, and fix $B>0$.
As $g\to\infty$, uniformly for $z\in[0,B]^n$ including vectors with
repeated coordinates, we have
\begin{equation}\label{ana:fixed-shift-formula}
 \frac{V_{g-d,n}(z)}{V_g}
 =(8\pi^2)^{-\rho}g^{-\rho}
 \left[F_n(z)+\frac{G_n(z)+D_{d,n}F_n(z)}g+O_{d,n,B}(g^{-2})\right],
\end{equation}
where
\begin{equation}\label{ana:scalar-shift}
 D_{d,n}=\frac{\rho(\rho+6)}4+\frac{n(5-n)}{2\pi^2}.
\end{equation}
\end{lemma}
\begin{proof}
With all boundary lengths set to zero, the expansion of Mirzakhani
and Zograf \cite[Theorem~1.2]{MZ} reads
\[
 V_{h,n}(0)=C_{\rm MZ}(4\pi^2)^{2h-3+n}
 \frac{(2h-3+n)!}{\sqrt h}
 \left(1+\frac{c_n^{(1)}}h+O(h^{-2})\right),
\]
with $C_{\rm MZ}$ independent of $n$. In the ratio
$V_{h,k+1}(0)/(8\pi^2 h V_{h,k}(0))$ the leading terms give
$(2h-2+k)/(2h)$. Equating the coefficients of $h^{-1}$ in this
ratio and in \cite[Theorem~1.4, (1.3)]{MZ} gives
\[
 \frac{k-2}{2}+c_{k+1}^{(1)}-c_k^{(1)}
 =\left(\frac12-\frac1{\pi^2}\right)k-\frac54+\frac2{\pi^2}.
\]
Thus $c_{k+1}^{(1)}-c_k^{(1)}=-1/4+(2-k)/\pi^2$. Summing over
$k=0,\ldots,n-1$ gives
\[
 c_n^{(1)}-c_0^{(1)}
 =-\frac n4+\frac{n(5-n)}{2\pi^2}.
\]
For $h=g-d$, the factorials in $V_{h,n}(0)/V_g$ contribute
\[
 \frac{(2g-3-\rho)!}{(2g-3)!}
 =(2g)^{-\rho}
 \left(1+\frac{\rho(\rho+5)}{4g}+O(g^{-2})\right).
\]
Indeed, the shifts in the $\rho$ reciprocal factors contribute
$\tfrac12\sum_{j=0}^{\rho-1}(3+j)=\rho(\rho+5)/4$ to the coefficient
of $g^{-1}$. For $\rho=0$ the product is empty.
The square-root ratio contributes $d/2$ to the coefficient of $g^{-1}$.
Adding $\rho(\rho+5)/4$, $d/2$ and $c_n^{(1)}-c_0^{(1)}$ gives
\eqref{ana:scalar-shift} since $2d-n=\rho$. The common leading
constant cancels, leaving the factor $(8\pi^2g)^{-\rho}$.
Finally, multiply by the normalized volume from \cite[Corollary~1.4]{AMV},
\[
 \frac{V_{g-d,n}(z)}{V_{g-d,n}(0)}
 =F_n(z)+(g-d)^{-1}G_n(z)+O(g^{-2}),
\]
and use $(g-d)^{-1}=g^{-1}+O(g^{-2})$.
\end{proof}

On $D_{\Gamma,b}$ the boundary vector at $j_*$ lies in $[0,4b]^n$.
A loop at $j_*$ contributes its length twice, so we need
\eqref{ana:fixed-shift-formula} also at repeated coordinates.
The other complementary volumes are bounded on $D_{\Gamma,b}$
since their signatures are fixed and every cuff length is at most
$4b$. After multiplying by these volumes and
the symmetry factor, \eqref{ana:weight-replacement} gives an error
$O_b^{\TV}(g^{-\rho-2})$ if we retain both terms in
\eqref{ana:fixed-shift-formula}. At rank zero we need both terms.
At rank one the second term is itself $O_b^{\TV}(g^{-2})$ after
integration, so the leading term suffices.

\subsection{The two-point expansion}\label{sec:two-point-expansion}

By \eqref{ana:rank}, rank zero means $(K,m)=(0,1)$. Both labels
then mark loops at the only vertex $j_*$. At rank one there is
exactly one other vertex. Its component has complexity one and is
a pair of pants or a one-holed torus. If this vertex is complementary, then
$(K,m)=(0,2)$ and both labels mark edges. If it is selected, then
$(K,m)=(1,1)$ and it carries one or both labels in its interior.

In Table~\ref{ana:endpoint-table} the selected vertex $v$ represents
a pair of pants in $\Pi_1,\Pi_2,M_1,\ldots,M_5$ and a one-holed
torus in $\Pi_3,M_6,M_7$. In the two rows with a marked bridge and
a marked loop, the bridge has length $x$ and the loop has length $y$
before transposition. An entry of $2$ in the last column counts a
measure and its transpose. Each $\Pi_i$ already includes both orders.

\begin{table}[!htb]
\centering\small
\setlength{\tabcolsep}{5pt}
\renewcommand{\arraystretch}{1.10}
\begin{tabular}{@{}l>{\raggedright\arraybackslash}p{7.0cm}ccc@{}}
\toprule
Coefficient & Graph & Signature at $j_*$ & $1/|\mathfrak A_\Gamma|$ & Families\\
\midrule
$a_{\cc}\,dx\,dy$ & Two marked loops at $j_*$ & $(g-2,4)$ & $1/4$ & 1\\
\addlinespace
$\mathcal S_{\rm out}$ & Marked bridge to a one-holed torus and marked loop at $j_*$
 & $(g-2,3)$ & $1/2$ & 2\\
$\mathcal S_{\rm in}$ & Marked bridge to a pair of pants carrying a marked loop
 & $(g-1,1)$ & $1/2$ & 2\\
\addlinespace
$\Pi_1$ & Three edges from $v$ to $j_*$
 & $(g-2,3)$ & $1/6$ & 1\\
$\Pi_2$ & Loop at $v$ and bridge to $j_*$
 & $(g-1,1)$ & $1/2$ & 1\\
$\Pi_3$ & Single bridge from $v$ to $j_*$
 & $(g-1,1)$ & $1$ & 1\\
\addlinespace
$M_1$ & Three edges from $v$ to $j_*$, one marked
 & $(g-2,3)$ & $1/2$ & 2\\
$M_2$ & Marked loop at $v$ and unmarked bridge
 & $(g-1,1)$ & $1/2$ & 2\\
$M_3$ & Unmarked loop at $v$ and marked bridge
 & $(g-1,1)$ & $1/2$ & 2\\
$M_4$ & Three edges from $v$ to $j_*$ and a marked loop at $j_*$
 & $(g-3,5)$ & $1/12$ & 2\\
$M_5$ & Unmarked loop at $v$, unmarked bridge and marked loop at $j_*$
 & $(g-2,3)$ & $1/4$ & 2\\
$M_6$ & Single marked bridge from $v$ to $j_*$
 & $(g-1,1)$ & $1$ & 2\\
$M_7$ & Unmarked bridge and marked loop at $j_*$
 & $(g-2,3)$ & $1/2$ & 2\\
\bottomrule
\end{tabular}
\caption{Coefficients of $g^{-1}$ for the 22 ordered families.
The first row has rank zero. Of the 21 rank-one families, 13 are
local and eight are exterior. The four exterior measures
$\mathcal S_{\rm out}$, $M_4$, $M_5$ and $M_7$ cancel on centering,
as do their transposes.}
\label{ana:endpoint-table}
\end{table}

\emph{Disjoint simple geodesics.}
Of the graphs in \eqref{geom:simple-pair-A}--\eqref{geom:simple-pair-D},
only the two loops at a single vertex give rank zero. Two parallel
edges give two stable vertices of valence two, each of complexity
at least two. A chain has three vertices of positive complexity.
Both graphs therefore have rank at least two. For a bridge and a
loop the complexities are $2h-1$ and $2(g-h)-1$, so only $h=1$
and $h=g-1$ in \eqref{geom:simple-pair-B} give rank one.

\emph{Two interior labels.}
At rank one both geodesics lie in the unique selected component.
Their union is connected and fills it. Every edge is unmarked
and hence meets $v$. A loop uses two flags at $v$ and each
remaining flag gives an edge to $j_*$. Thus for a pair of pants
there are either three edges to $j_*$ ($\Pi_1$) or a loop at $v$
and a bridge to $j_*$ ($\Pi_2$). A one-holed torus has just one
flag, giving a single bridge ($\Pi_3$).

\emph{One interior label and one marked edge.}
Every unmarked edge again meets $v$. A loop at $j_*$ must therefore
be marked and represents an exterior simple geodesic.

For a pair of pants, a marked edge from $v$ to $j_*$ leaves two
flags at $v$. They give either two further edges to $j_*$ ($M_1$)
or a loop at $v$ ($M_3$). A marked loop at $v$ leaves only a
bridge ($M_2$). If the mark is on a loop at $j_*$, the unmarked
edges are three parallel edges ($M_4$) or a loop at $v$ and a
bridge ($M_5$). For a one-holed torus the unique edge at $v$ is
a bridge. The marked edge is this bridge ($M_6$) or a loop at $j_*$
($M_7$).

By Proposition~\ref{geom:unfolding}, a label fixes the edge it marks
but allows the two ends of a loop to be exchanged. Unmarked parallel
edges may be permuted. Thus only two edges are interchangeable in
$M_1$, whereas in $M_4$ the three parallel edges and the marked loop
give a group of order $3!\cdot2$.

\begin{samepage}
\emph{The rank-zero contribution.}
By \eqref{geom:simple-pair-A} this measure is
\begin{equation}\label{ana:Ig}
 I_g(dx\,dy)=\frac{xy}{4V_g}V_{g-2,4}(x,x,y,y)\,dx\,dy.
\end{equation}
Using $D_{2,4}=2/\pi^2$ in Lemma~\ref{ana:fixed-shift}, we obtain
\begin{equation}\label{ana:acc-volume}
 a_{\cc}(x,y)=\frac{xy}{4}
 \left[G_4(x,x,y,y)+\frac2{\pi^2}S(x)^2S(y)^2\right]
\end{equation}
and hence
\begin{equation}\label{ana:Ig-expansion}
 I_g=\mu_0\otimes\mu_0+g^{-1}a_{\cc}(x,y)\,dx\,dy
     +O_b^{\TV}(g^{-2}).
\end{equation}
The cancellation in \eqref{ana:smooth-cancellation} will show that
\eqref{ana:acc-volume} agrees with \eqref{eq:acc}.
\end{samepage}

\emph{The rank-one contributions.}
For each ordered family $\mathcal F$ of rank one, let $\Gamma(g)$
be its graph at genus $g$ and $P_{\mathcal F,g}=P_{\Gamma(g),g}$
its contribution in \eqref{geom:unfolding-formula}.
Lemma~\ref{ana:fixed-shift} and \eqref{ana:weight-replacement} give
$P_{\mathcal F,g}=g^{-1}L_{\mathcal F}+O_b^{\TV}(g^{-2})$.
To compute $L_{\mathcal F}$, multiply the integral by $g$ and
use the uniform limit at $j_*$
\[
 \frac{gV_{g-d_*,n_*}(z)}{V_g}
 \longrightarrow \frac{1}{8\pi^2}\prod_{i=1}^{n_*} S(z_i).
\]
The kernel, the other volumes, the edge factors and the symmetry
factor are unchanged.

For the $h=1$ and $h=g-1$ terms of $B_g(x,y)$ in
\eqref{geom:simple-pair-B}, the scaled volume ratios have the
respective limits
\[
 \frac{gV_{g-2,3}(x,y,y)}{V_g}\longrightarrow
 \frac{S(x)S(y)^2}{8\pi^2},\qquad
 \frac{gV_{g-1,1}(x)}{V_g}\longrightarrow
 \frac{S(x)}{8\pi^2}.
\]
Multiplying by $xyV_{1,1}(x)/2$ and $xy/2$, respectively, gives $\mathcal S_{\rm out}$ in \eqref{eq:Sout}
and $\mathcal S_{\rm in}$ in \eqref{eq:Sin}.

For $M_5$, let $t$ and $s$ be the loop lengths at $v$ and $j_*$,
respectively, and $u$ the bridge length. The boundary vectors are
$(t,t,u)$ at $v$ and $(u,s,s)$ at $j_*$. With the filling geodesic
first, the kernel evaluated on $H$ is $F_H(t,t,u;s)$. The volume
ratio contributes $S(u)S(s)^2/(8\pi^2)$ and the two loop reversals
give a factor $1/4$. Together with the cuff measure $tus\,dt\,du\,ds$
this gives $M_5$ in \eqref{eq:exterior}.

The same substitution gives the other rank-one entries in
Table~\ref{ana:endpoint-table}. Including the indicated transposes
gives $\sum_{\mathcal F}L_{\mathcal F}=Q_1$ by \eqref{eq:Q1}.

\emph{Summing the contributions.}
Set $R_g=\nu_g-\nu_g^{\rm ret}$. The exact support partition and
\eqref{ana:positive-omission} give
\[
 \nu_g=I_g+\sum_{\mathcal F}P_{\mathcal F,g}+R_g,
 \qquad R_g\ge0,
 \qquad \|R_g\|_{\TV(W_b)}=O_b(g^{-2}).
\]
Summing the rank-one expansions and using \eqref{ana:Ig-expansion}
gives
\begin{align}
 \nu_g&=\mu_0\otimes\mu_0+\frac1g
       \bigl[a_{\cc}(x,y)\,dx\,dy+Q_1\bigr]
       +O_b^{\TV}(g^{-2}),\label{ana:raw-expansion}\\
 \|g(\nu_g-I_g)-Q_1\|_{\TV(W_b)}&=O_b(g^{-1}).\label{ana:positive-limit}
\end{align}
Thus $Q_1$ is the total variation limit of the positive measures
$g(\nu_g-I_g)$ on each fixed window. Neither estimate requires a
joint density for $\nu_g$. The bound \eqref{ana:positive-omission}
on the omitted mass holds for all $b>0$ with a common genus
threshold. The remainder in \eqref{ana:raw-expansion} also includes
the errors from expanding the retained contributions. We estimate
these for fixed $b$ by \eqref{ana:weight-replacement} and the
volume expansion on $[0,4b]^n$.

\subsection{The one-point expansion}\label{sec:one-point-expansion}

We now compute the intensity $\mu_g$ through order $g^{-1}$. The
four summands of $\sigma$ in \eqref{eq:sigma} will be the first
factors of the four product measures in \eqref{ana:exterior-products},
with the exterior simple geodesic second. A simple geodesic has
annular support. A nonsimple geodesic has one selected component
of complexity $K$.

\emph{Nonsimple geodesics.}
There are $O_b(g)$ primitive unoriented geodesics of length at most
$b$ on each surface, so a cutoff at complexity two suffices here.
Take $r=2$ and $L=\max(1,b)$ in
\eqref{ana:event}. For $g\ge g_2$ the expected number with $K>2$
and length at most $b$ is bounded by
$205(2g-2)e^b B_2 L^{19} e^L g^{-3}$. Thus the discarded mass is
\begin{equation}\label{ana:one-high-tail}
 O\bigl((1+b)^{19}e^{2b}g^{-2}\bigr).
\end{equation}
For $g\ge3$, each remaining nonsimple geodesic $\gamma$ has
$K\in\{1,2\}$ and hence $K<2g-2$. Its support is proper, and
\eqref{geom:euler} gives $m\ge1$. The
\hyperlink{geom-single-curve}{single-curve record} specifies the
selected component and its boundary identifications. The perimeter argument of
Lemma~\ref{geom:perimeter} gives a total boundary length of at most
$2\ell_\gamma\le2b$, counting both occurrences of any repeated cuff.

The selected signature is $(0,3),(1,1),(0,4)$ or $(1,2)$, so there
are at most four cuffs. The proof of \eqref{ana:all-genus-sum}
applies to these one-label templates as well. The volume comparison
\eqref{ana:volume-comparison} uses only the signatures, and the
factorial bound \eqref{ana:factorial-full} depends only on $m$
and $A=N-K-m$. Thus
\[
 \frac{1}{V_g}\sum_{\mathbf q\ \mathrm{admissible}}
 \prod_{j=1}^{m}V_{q_j,n_j}(0)
 =O_\Gamma\bigl(g^{-(K+m-1)}\bigr).
\]
This normalized sum is $O_\Gamma(g^{-2})$ if $K=2$ or if $K=1$ and
$m\ge2$.

The complementary boundary lengths sum to at most $2b$, so the
exponential factor in the volume bound is at most $e^b$. The selected
volume polynomial has degree at most four for the signatures above.
There are at most $205Ke^b$ primitive interior geodesics of length at
most $b$ on the selected component. Multiplying the volume by this
bound gives at most $Ce^b(1+b)^4$.
With at most four cuff lengths the simplex has mass at most $C(1+b)^8$
by the one-point analogue of \eqref{ana:simplex-mass}. Thus the total
mass discarded in this step is at most $C(1+b)^{12}e^{2b}g^{-2}$.

For $K=m=1$ let $\mu_{g,P}$, $\mu_{g,\sg}$ and $\mu_{g,T}$ denote
the contributions from an ordinary pair of pants with connected
complement, a self-glued pair of pants and a one-holed torus,
respectively. In the self-glued case, identifying the two boundary
circles representing the same cuff recovers the torus. The
one-label version of Proposition~\ref{geom:unfolding} gives
\begin{align}\label{ana:one-nonsimple-exact}
 \mu_{g,P}(f)&=\frac1{6V_g}\int A_f(\mathbf r)V_{g-2,3}(\mathbf r)
                    \,d\lambda_3(\mathbf r),\notag\\
 \mu_{g,\sg}(f)&=\frac1{2V_g}\int A_f(t,t,u)V_{g-1,1}(u)\,tu\,dt\,du,\notag\\
 \mu_{g,T}(f)&=\frac1{V_g}\int B_f(u)V_{g-1,1}(u)\,u\,du.
\end{align}
The graph factors are the same as for $\Pi_1,\Pi_2,\Pi_3$ in
Table~\ref{ana:endpoint-table}. The torus involution is already
accounted for in $B_f$ by \eqref{eq:torus-normalization}.
Lemma~\ref{ana:fixed-shift} and the one-label version of
Lemma~\ref{ana:kernel} give
\begin{equation}\label{ana:one-nonsimple-leading}
 \mu_{g,P}=g^{-1}\eta_P+O_b^{\TV}(g^{-2}),\quad
 \mu_{g,\sg}=g^{-1}\eta_{\sg}+O_b^{\TV}(g^{-2}),\quad
 \mu_{g,T}=g^{-1}\eta_T+O_b^{\TV}(g^{-2}).
\end{equation}

\emph{Simple geodesics.}
Applying Lemma~\ref{ana:fixed-shift} with $D_{1,2}=3/\pi^2$ to the
nonseparating term in \eqref{geom:simple-one-point} gives
\begin{equation}\label{ana:j1-volume}
 j_1(x)=\frac{x}{2}\left[G_2(x,x)+\frac3{\pi^2}S(x)^2\right],
 \qquad
 \mu_g^{\mathrm{ns}}=\mu_0+g^{-1}j_1(x)\,dx+O_b^{\TV}(g^{-2}).
\end{equation}
Substitute \eqref{ana:Gn} into \eqref{ana:j1-volume} and factor
out $x/(2\pi^2)$. Since $C(x)^2-1=x^2S(x)^2/4$, the terms
$-x^2S(x)^2/8-(C(x)^2+1)/2$ combine to give $-C(x)^2$.
This yields \eqref{eq:j1}.

In the separating sum in \eqref{geom:simple-one-point}, the terms
$h=1$ and $h=g-1$ are equal and together cancel the factor $1/2$.
Their combined measure is
\[
 \frac{xV_{1,1}(x)V_{g-1,1}(x)}{V_g}\,dx
 =g^{-1}s_{\rm sep}(x)\,dx+O_b^{\TV}(g^{-2}).
\]
For $2\le h\le g-2$ the complementary complexities are $2h-1$
and $2(g-h)-1$. The indices $2h-2$ and $2(g-h)-2$ are positive
and sum to $N-2$, where $N=2g-2$. As in the $(K,m)=(0,2)$ case
of \eqref{ana:omitted-genus-sum}, \eqref{ana:factorial-interior}
gives the factorial ratio $(N-3)!/(N-1)!$.
Together with $V_{h,1}(x)\le e^{x/2}V_{h,1}(0)$, this bounds the total
mass of these terms on $(0,b]$ by
\[
 Cg^{-2}\int_0^b xe^x\,dx\le Cb^2e^b g^{-2}.
\]
The omitted nonsimple geodesics ($K\ge2$ or $K=1$ with $m\ge2$)
and the separating terms with $2\le h\le g-2$ thus have total mass
at most $C(1+b)^{19}e^{2b}g^{-2}$. For fixed $b$ we also include
the errors in expanding the retained terms. Combining the
contribution of $h=1$ and $h=g-1$ with
\eqref{ana:one-nonsimple-leading} and \eqref{ana:j1-volume} gives
\begin{equation}\label{ana:one-expansion}
 \mu_g=\mu_0+g^{-1}\bigl[j_1(x)\,dx+\sigma\bigr]
       +O_b^{\TV}(g^{-2}).
\end{equation}

\hypertarget{ana-absolute-continuity}{\emph{Absolute continuity.}}
For every $g\ge3$, each marked length on Teichm\"uller space is real
analytic and nonconstant.
Indeed, some simple closed curve intersects the given class essentially,
as one sees by taking a filling family of simple curves. Pinching that
curve forces the marked length to diverge by the collar lemma.
Since Teichm\"uller space is connected, the critical set of this
nonconstant analytic function has measure zero. On its complement,
submersion coordinates and the smooth WP density show by Fubini's
theorem that the inverse image of every Lebesgue-null set is null.
Taking a countable union over classes and charts gives $\mu_g\ll dx$.
By \eqref{ana:one-expansion}, $g(\mu_g-\mu_0)$ converges in total
variation on $(0,b]$ to $\mu_1=j_1(x)\,dx+\sigma$.
Absolute continuity is preserved under this convergence. Hence
$\mu_1$ and $\sigma$ are absolutely continuous, and so is each positive
summand of $\sigma$ by domination.

\emph{Comparison with Anantharaman and Monk.}
Their one-point expansion gives an independent identification
of $\mu_1$. They count oriented primitive
geodesics \cite[Remark~2.1 and Proposition~6.2]{AMI}, so their
density gives
\begin{equation}\label{ana:one-density}
 \mu_g(dx)=\frac{V_g^{\rm all}(x)}{2V_g}\,dx.
\end{equation}
Apply \cite[Theorem~6.3]{AMI} with $A=\epsilon=1$ and truncation
order $N=1$ in their notation. For fixed $b>0$, take $g$ sufficiently
large that the window $(0,b]$ lies in $(0,\log g]$.
The definition of $O^w$ in \mbox{\cite[Section~2.1]{AMI}}
bounds the integral of the absolute error on this window by
$O_b(g^{-2})$. The identity after (9.19) in \cite{AMI} gives
$xf_0^{\rm all}(x)=4\sinh^2(x/2)$, hence $f_0^{\rm all}/2=m_0$.
Since $\mu_g$ and $\mu_0$ are finite on $(0,b]$, the error bound
and \eqref{ana:one-density} imply that $f_1^{\rm all}$ is integrable
there. Dividing the expansion by two gives
\begin{equation}\label{ana:one-import}
 \mu_g=\mu_0+\frac1{2g}f_1^{\rm all}(x)\,dx
       +O_b^{\TV}(g^{-2}).
\end{equation}

Subtract \eqref{ana:one-import} from \eqref{ana:one-expansion},
multiply by $g$ and let $g\to\infty$ in total variation on
$(0,b]$. This gives
\begin{equation}\label{ana:one-matching}
 \mu_1=j_1(x)\,dx+\sigma=\tfrac12 f_1^{\rm all}(x)\,dx.
\end{equation}

\subsection{The two cancellations and the connected two-point measure}

\emph{Exterior terms.}
For a bounded nonnegative Borel test $H$ supported in $W_b$, put
$f_s(x)=H(x,s)$. By \eqref{eq:pants-mark-kernel} and
\eqref{eq:torus-mark-kernel}, the inner sums use $f_s$ as their
one-point test. For example, Tonelli's theorem and
\eqref{eq:etasg} give $M_5(H)=\int\eta_{\sg}(f_s)\,\mu_0(ds)$,
since $\mu_0(ds)=sS(s)^2\,ds/2$. In this way
\eqref{eq:Sout}--\eqref{eq:exterior} give
\begin{equation}\label{ana:exterior-products}
 \mathcal S_{\rm out}=(s_{\rm sep}\,dx)\otimes\mu_0,
 \quad M_4=\eta_P\otimes\mu_0,
 \quad M_5=\eta_{\sg}\otimes\mu_0,
 \quad M_7=\eta_T\otimes\mu_0.
\end{equation}
Absolute convergence by Lemma~\ref{ana:kernel} extends the identities
to bounded complex Borel tests on $W_b$. For arbitrary nonnegative
Borel tests, truncate both the test and the window and apply
monotone convergence.

Adding the transposes and using \eqref{eq:sigma} gives
\begin{equation}\label{ana:Q1-split}
 Q_1=Q_{\loc}+\sigma\otimes\mu_0+\mu_0\otimes\sigma.
\end{equation}

\emph{The contribution of $I_g$.}
To simplify \eqref{ana:acc-volume}, write $S_z=S(z)$ and $C_z=C(z)$
for $z=x,y$. In \eqref{ana:Gn} split the indices of $(x,x,y,y)$ into
$\{1,2\}$ and $\{3,4\}$. Four of the six index pairs meet both sets, so
\begin{align*}
 G_4(x,x,y,y)
 &=S_y^2G_2(x,x)+S_x^2G_2(y,y)\\
 &\quad-\frac{2}{\pi^2}(C_xC_y+1-2S_xS_y)S_xS_y.
\end{align*}
Subtracting $j_1(x)m_0(y)+m_0(x)j_1(y)$ from \eqref{ana:acc-volume}
cancels the two $G_2$ terms by \eqref{ana:j1-volume}. With $xy/4$ factored
out, the scalar difference $D_{2,4}-2D_{1,2}=-4/\pi^2$
cancels the coefficient of $S_x^2S_y^2$ from the four mixed pairs.
This leaves $-xy(C_xC_y+1)S_xS_y/(2\pi^2)$, which is \eqref{eq:Kcc}.
Consequently
\begin{equation}\label{ana:smooth-cancellation}
 a_{\cc}(x,y)-j_1(x)m_0(y)-m_0(x)j_1(y)=K_{\cc}(x,y).
\end{equation}

\begin{proof}[Completion of the proof of Theorem~\ref{thm:expansion}]
Restrict the one-point measures to $(0,b]$ and write
$r_g=\mu_g-\mu_0-g^{-1}\mu_1$, so
$\|r_g\|_{\TV}\le C_{\mu,b}g^{-2}$. Both $\mu_0$ and $\mu_1$ have
finite total variation on $(0,b]$. Products of signed measures satisfy
$\|\lambda\otimes\eta\|_{\TV}\le\|\lambda\|_{\TV}\|\eta\|_{\TV}$.
Subtracting $\mu_0\otimes\mu_0+g^{-1}\Sym(\mu_1\otimes\mu_0)$
from $\mu_g\otimes\mu_g$ leaves the exact remainder
\begin{equation}\label{ana:tensor-remainder}
 g^{-2}\mu_1\otimes\mu_1
 +\Sym(r_g\otimes\mu_0)
 +g^{-1}\Sym(r_g\otimes\mu_1)
 +r_g\otimes r_g.
\end{equation}
By the product bound and the estimate on $r_g$, the remainder is
$O_b(g^{-2})$ in total variation.

Subtract this tensor expansion from \eqref{ana:raw-expansion} and
substitute $\mu_1=j_1(x)\,dx+\sigma$ from \eqref{ana:one-expansion}.
The two products containing $\sigma$ cancel by \eqref{ana:Q1-split}.
Equation~\eqref{ana:smooth-cancellation} gives the remaining density
$K_{\cc}$, so
\[
 \kappa_g=g^{-1}\bigl[K_{\cc}(x,y)\,dx\,dy+Q_{\loc}\bigr]
           +O_b^{\TV}(g^{-2}),
\]
where $Q_{\loc}$ is the sum in \eqref{eq:Qlocal}.
Equations~\eqref{ana:one-expansion} and \eqref{ana:raw-expansion}
give the other two estimates of Theorem~\ref{thm:expansion}.
Taking maxima over the three estimates gives a common constant
$C_b$ and genus threshold $g_b$.
The densities $a_{\cc}$ and $K_{\cc}$ are symmetric. Each $\Pi_i$ counts
both orders, and the remaining terms in $Q_1$ and $Q_{\loc}$ occur in
transpose pairs. Thus $\nu_1$ and $\kappa_1$ are symmetric.
By Lemma~\ref{ana:kernel} and the defining formulas, each of
$\mu_1,\nu_1,\kappa_1$ has consistent restrictions as $b$ varies.
\end{proof}

\begin{proof}[Proof of Corollary~\ref{cor:covariance}]
In $N_fN_h$, the terms with $\gamma=\eta$ give $N_{fh}$.
Distinct geodesics of equal length remain in the sum over
$\gamma\ne\eta$. Taking expectations and subtracting the product of
the means gives
\[
 \operatorname{Cov}_g(N_f,N_h)=\mu_g(fh)+\kappa_g(f\otimes h).
\]
Apply the one- and two-point estimates of Theorem~\ref{thm:expansion},
using $\|fh\|_\infty,\|f\otimes h\|_\infty
\le\|f\|_\infty\|h\|_\infty$.
\end{proof}

\section{Exact collisions and effective coefficient formulas}
\label{sec:effective}

Fix $b>0$. In Section~\ref{sec:trace-identities} we identify the pairs of
distinct classes that contribute to the diagonal part of $\kappa_1$.
The proof of Theorem~\ref{thm:collisions} uses the
\hyperlink{eff-pants-filling}{filling argument} in
Proposition~\ref{eff:pants-cutoff}, the marking and unfolding in
Section~\ref{sec:torus-marking} and the criterion for filling in
Lemma~\ref{eff:witness}. It requires no bounds on word length.

To prove Theorem~\ref{thm:effective}, we replace the geodesic sums in
eleven of the thirteen terms of \eqref{eq:Qlocal} by finite sums over
words. The other two terms already have explicit densities. The main
difficulty is to bound word length on a one-holed torus uniformly as
its boundary shrinks. For effective enumeration we take $b$ rational.
Section~\ref{sec:trace-integrals} combines the lists with the trace
criterion to give rational enclosures for $\kappa_1(R)$ and $c(I)$.

\subsection{A uniform word bound for pairs of pants}

On a pair of pants $P$, choose peripheral generators $\mathsf a,\mathsf b$
around the first two boundary circles so that the third oriented boundary
represents $(\mathsf{ab})^{-1}$. We use sans serif letters for generators
and their inverses, with $\mathsf A=\mathsf a^{-1}$ and
$\mathsf B=\mathsf b^{-1}$. Write $|w|_{\mathrm{cyc}}$ for the cyclically
reduced length of $w$ in these generators. As in Section~\ref{sec:intro},
a class is primitive if it is not a proper power. A word representing
such a class need not belong to a free basis.

\begin{proposition}[Uniform cutoff for the pants kernels]\label{eff:pants-cutoff}
Let $b>0$. For every pair of pants with positive boundary lengths and every primitive
nonperipheral class $w$,
\begin{equation}\label{eff:pants-bound}
 \ell_w\le b\quad\Longrightarrow\quad
 |w|_{\mathrm{cyc}}<18b^2e^{b/2}+2.
\end{equation}
For rational $b>0$, use the initial cutoff
\begin{equation}\label{eff:pants-N}
 N_P=\left\lceil18b^2\cdot3^{\lceil b/2\rceil}+2\right\rceil.
\end{equation}
One can enumerate a finite set $\mathcal F_P$ of primitive nonperipheral
unoriented classes, independent of the metric and invariant under all
six permutations of the boundary circles. For $\operatorname{supp}H\subset W_b$, restricting
$U_H$ to ordered pairs of distinct classes in $\mathcal F_P$ and $F_H$
to single classes in $\mathcal F_P$ leaves both kernels unchanged for
every metric, including those with equal boundary lengths.
\end{proposition}

\begin{proof}
Let $\gamma$ be the geodesic in the class $w$ and let
$\operatorname{SI}_P(w)$ be the minimum number of transverse double
points of a generic representative in $P$. Identify the interior of
$P$ with the doubly punctured plane, using the peripheral generators
above. Chas--Phillips \cite[Theorem~1.5 and Corollary~1.6]{ChasPhillips}
give \mbox{$|w|_{\mathrm{cyc}}\le2\operatorname{SI}_P(w)+2$}.
In the closed genus-two double of $P$, $\gamma$ remains primitive and
has the same length by Lemma~\ref{geom:primitive-transfer}.
Let $I(\gamma)$ count pairs of intersecting branches of $\gamma$,
so a point with $m$ preimages contributes $\binom m2$.
Shen--Wang \cite[Theorem~1.3]{ShenWang} give
$I(\gamma)<9\ell(\gamma)^2e^{\ell(\gamma)/2}$.
Distinct branches of a primitive geodesic cannot coincide on a segment.
A small generic perturbation in $P$ resolves each multiple crossing
into at most one crossing per pair of branches. Hence
$\operatorname{SI}_P(w)\le I(\gamma)$, and the two inequalities
give \eqref{eff:pants-bound}. The cutoff in \eqref{eff:pants-N}
suffices since $e<3$.

\emph{Enumeration and relabeling.}
Fix an order on the four letters. Enumerate the nonempty cyclically
reduced words of length at most $N_P$. For each word keep the
lexicographically least of all rotations of the word and its inverse.
Discard proper powers and the peripheral classes of
$\mathsf a,\mathsf b,\mathsf{ab}$. Denote the resulting set by
$\mathcal C_P$. By \eqref{eff:pants-bound} this set already contains
every contributing class. To make the list invariant under relabeling
the boundary circles, use the substitutions
\[
 s:(\mathsf a,\mathsf b)\longmapsto(\mathsf b,\mathsf a),\qquad
 t:(\mathsf a,\mathsf b)\longmapsto(\mathsf a,\mathsf{BA}).
\]
On peripheral classes, $s$ exchanges the first two boundary circles
and $t$ exchanges the last two. We have $s^2=1$,
$t^2=\operatorname{Inn}_{\mathsf a}$ and $(st)^3=1$. Thus all six
permutations act on conjugacy classes.
Let $\mathcal F_P$ be the union of the images of $\mathcal C_P$ under
$1,s,t,st,ts,sts$. Cyclically reduce the images and keep one representative
of each unoriented class, even if its cyclic length exceeds $N_P$.
The resulting set has cardinality at most
$6\sum_{j=1}^{N_P}4\cdot3^{j-1}=12(3^{N_P}-1)$.

\hypertarget{eff-pants-filling}{\emph{Filling on a pair of pants.}}
Every nonperipheral closed geodesic fills $P$. Indeed, adjoin the
complementary disks to a regular neighborhood of its image. Every
noncontractible simple closed curve in $P$ is boundary-parallel, so the
resulting connected subsurface is either a peripheral annulus or
isotopic to $P$. The annulus would make the class peripheral. A
second nonperipheral geodesic cannot lie in a complementary disk or
boundary annulus of the first, so the two geodesics meet. The disk-filled
support of their union is connected and contains a nonperipheral
geodesic. By the same classification it is isotopic to $P$.
Thus all classes in $\mathcal F_P$ are admissible, and terms outside
the window vanish.
\end{proof}

The same list gives finite sums for all eight terms in
$\Pi_1+\Pi_2+\Sym(M_1+M_2+M_3)$.

\subsection{Unfolding over short simple geodesics}\label{sec:torus-marking}

To integrate the sums defining $T_H$ and $E_H$, we use a short simple
geodesic on the one-holed torus $Y$ as an auxiliary mark. Let
$n_{2b}(Y)$ count the unoriented essential nonperipheral simple
geodesics of length at most $2b$ on $Y$. By Lemma~\ref{eff:short-mark},
$n_{2b}(Y)\ge1$ whenever $Y$ is filled by one or two geodesics of
length at most $b$ each. Averaging over these marks with weight
$1/n_{2b}(Y)$ recovers the original integrand even when several
marks have the same length.

Let $u$ be the boundary length. Define the collar half-width
$\mathfrak w$ and the lower bound $s_b$ by
\begin{equation}\label{eff:collar}
 \mathfrak w(t)=\arsinh\frac1{\sinh(t/2)}
 =\log\coth(t/4),\qquad s_b=2\mathfrak w(b).
\end{equation}

\pagebreak[3]
\begin{lemma}[Bounds for simple geodesics on a one-holed torus]\label{eff:short-mark}
Suppose $Y$ carries a filling closed geodesic of length at most $b$, or two
closed geodesics that jointly fill $Y$, each of length at most $b$.
Every essential nonperipheral simple closed geodesic has length at
least $s_b$. At least one such simple geodesic has length at most
$2b$, or at most $b$ in the single-geodesic case.
\end{lemma}

\begin{proof}
Every essential nonperipheral simple closed geodesic $\alpha$ is
crossed by one of the given geodesics. Otherwise $\alpha$, or a
parallel copy if $\alpha$ is itself a constituent, would miss the
union, contradicting filling. By the collar lemma on the closed
double, each crossing traverses a segment of length at least
$2\mathfrak w(\ell_\alpha)$ in the collar. Thus
$\sinh(\ell_\alpha/2)\sinh(b/2)\ge1$, or equivalently $\ell_\alpha\ge s_b$.

For the upper bound, take the crossings of the union as vertices of
an embedded graph $\Gamma$. Its total edge length is at most the sum
$L$ of the given lengths. The torus $Y$ is obtained from a regular
neighborhood of $\Gamma$ by adjoining disks and boundary annuli.
Each attaches along a single circle, so these attachments neither join
components nor add homology generators. Thus $\Gamma$ is connected and
$H_1(\Gamma;\Z)\to H_1(Y;\Z)$ is surjective. Some fundamental cycle with respect
to a spanning tree has nonzero image. This simple cycle has length at
most $L$. Straightening it gives a simple closed geodesic without increasing
its length. Nonzero homology excludes trivial and peripheral classes.
\end{proof}

Write $Y(u,x,\tau)$ for the torus obtained by identifying the first
two boundary circles of $P(x,x,u)$ with Fenchel--Nielsen twist
$\tau\in\R$. The resulting simple geodesic of length $x$ is the
auxiliary mark. Orient it to obtain the generator $\mathsf a$.
At zero twist the seam joining the two copies of the cut curve
closes to a simple dual curve $\mathsf b$. Transport the marking
$(\mathsf a,\mathsf b)$ continuously as $\tau$ varies over $\R$.
For torus words, $|w|_{\mathrm{cyc}}$ denotes cyclically reduced
length in this basis. In the unfolding integral we use one period
$-x/2\le\tau<x/2$.

\pagebreak[3]
\begin{lemma}[Unfolding over a short simple geodesic]\label{eff:short-unfold}
Let $F$ be an integrable function on $\mathcal M_{1,1}(u)$
such that $F=0$ wherever $n_{2b}=0$.  Then
\begin{equation}\label{eff:mark-partition}
 \int_{\mathcal M_{1,1}(u)}F\,\dd\omega_{1,1}
 =\frac12\int_0^{2b}\int_{-x/2}^{x/2}
 \frac{F(Y(u,x,\tau))}{n_{2b}(Y(u,x,\tau))}\,\dd\tau\,\dd x.
\end{equation}
For $\operatorname{supp}H\subset W_b$, the integrands defining $T_H(u)$
and $E_H(u;s)$ in \eqref{eq:torus-pair-kernel}--\eqref{eq:torus-mark-kernel}
vanish wherever $n_{2b}=0$.
\end{lemma}

\begin{proof}
Wherever $F(Y)\ne0$, summing $F(Y)/n_{2b}(Y)$ once over each class
counted by $n_{2b}(Y)$ gives $F(Y)$. Set the quotient to zero where
$n_{2b}=0$. The essential nonperipheral unoriented simple classes form
one mapping class group orbit, since cutting along any of them gives
a pair of pants. Marking the chosen class therefore unfolds the sum
to the quotient by its stabilizer.

The cut surface $P(x,x,u)$ is determined by its boundary lengths.
The boundary circles are unparametrized. Any orientation-preserving
homeomorphism of the pants preserving each boundary setwise is isotopic
to the identity through such maps. Thus the subgroup preserving each copy
of the cut curve is generated by the Dehn twist, which translates $\tau$
by $x$. It has index two in the stabilizer of the unoriented class.
The hyperelliptic involution exchanges the copies and represents the
other coset. This gives the factor $1/2$ in \eqref{eq:torus-normalization}
and hence the measure $\tfrac12\dd x\dd\tau$ in \eqref{eff:mark-partition}.
Throughout this domain the marked geodesic itself contributes to
$n_{2b}$. The vanishing assertion follows from Lemma~\ref{eff:short-mark}.
\end{proof}

For $\Pi_3+\Sym M_6$ on $W_b$, we can restrict the integration to
the following domain, where $x$ stays bounded away from zero even
as $u$ tends to zero.
\begin{equation}\label{eff:retained-domain}
 B_0=\lceil b\rceil,\qquad a_0=3^{-B_0},\qquad
 \mathcal D_b=
 \{0<u\le4b,\ a_0\le x\le2b,\ -x/2\le\tau<x/2\}.
\end{equation}
Indeed, Lemma~\ref{geom:perimeter} gives $u\le4b$. In both filling
cases Lemma~\ref{eff:short-mark} gives
$x\ge s_b=4\operatorname{artanh}(e^{-b/2})\ge4e^{-b/2}\ge a_0$
for every choice of mark. We use $a_0$ because it is rational.
If $a_0>2b$, the domain is empty and both contributions vanish.

\subsection{A uniform word bound and filling tests on a one-holed torus}

\begin{lemma}[A criterion for failure to fill]\label{eff:witness}
A union of one or two nonperipheral closed geodesics of total length
$L$ on a one-holed torus fails to fill it if and only if some
essential nonperipheral simple class has zero geometric intersection
with every constituent. In that case one can choose such a class $\alpha$
with $\ell_\alpha\le2L$.
\end{lemma}

\begin{proof}
Suppose the union does not fill the torus. As in
Lemma~\ref{geom:perimeter}, take thin strips and vertex disks about
its image graph and adjoin the complementary disks. For sufficiently
small widths the resulting subsurfaces are isotopic and no remaining
boundary circle bounds a disk, by the argument after
\eqref{geom:disk-support}.

Some boundary circle of this disk-filled support is nonperipheral
in the torus. Indeed, if all were peripheral, cutting along them
would leave boundary annuli and one genus-one component. Each component
of the support carries a nonperipheral geodesic, so the support
would be the genus-one component and the union would fill the torus.

Let $\alpha$ be the class of a nonperipheral circle so obtained. For an
annular component one can take either boundary circle, parallel
to its nonperipheral core. The chosen circle misses the union,
and $\ell_\alpha$ is at most the total perimeter for every sufficiently
small width. Each edge contributes at most two sides and the vertex
arcs have vanishing total length. Passing to the limit gives
$\ell_\alpha\le2L$. For a single geodesic, see
\cite[Lemma~4.1]{Kudlinska}.

Conversely, if an essential nonperipheral simple class has zero
geometric intersection with every constituent, its geodesic
representative misses the union unless it coincides with a constituent.
In that case use a disjoint parallel copy. Such a curve cannot lie in a
disk or a boundary annulus, so the union does not fill.
\end{proof}

On the domain \eqref{eff:retained-domain} we seek a single list of
words in $\mathsf a,\mathsf b$ for the observed geodesics of length
at most $b$, the auxiliary marks of length at most $2b$ and the simple
curves of length at most $4b$ used to test filling. The last bound
suffices by Lemma~\ref{eff:witness}, since the observed geodesics
have total length $L\le2b$ and hence $2L\le4b$.

\pagebreak[3]
\begin{lemma}[A uniform word bound for tori]\label{eff:torus-cutoff}
Put
\begin{align}
 h&=3^{-2B_0},\qquad C_*=6b+4+4B_0,\label{eff:arc-bound}\\
 N_T&=2\left\lceil 12b/h\right\rceil
     \left\lceil 3C_*/h\right\rceil.\label{eff:torus-N}
\end{align}
For every torus in \eqref{eff:retained-domain}, each interior closed
geodesic $v$ of length at most $4b$ satisfies
$|v|_{\mathrm{cyc}}\le N_T$.
\end{lemma}

\begin{proof}
We read the word for $v$ from its successive crossings of two disjoint
arcs, counted along the parametrization of $v$. As $u$ tends to zero
the arcs can grow arbitrarily long. We bound the lengths of the
portions that can meet $v$ and then count crossings of short pieces.

\emph{The two arcs.}
Write $\partial_1 P$ and $\partial_2 P$ for the first two boundary
circles of $P(x,x,u)$. The seams joining them to the $u$-boundary
have the same length $q$. The right-angled hexagon formula gives
$\cosh q=\coth(x/2)\coth(u/4)$. On each $\partial_i P$ the two seam feet
are $x/2$ apart, so the feet of the seams from the $u$-boundary
match at zero twist.

Take a thin regular neighborhood of $\partial_1 P$ and its seam to the
$u$-boundary. Its frontier in $P$ is an arc from the $u$-boundary
to itself, called the \emph{wave}. Its length tends to
$2q+x$ as the neighborhood shrinks. Cutting along the wave separates
$\partial_1 P$ from $\partial_2 P$ and leaves two annuli. Gluing
these two circles together gives a single annulus.

The \emph{bridge arc} follows the first seam to the glued cuff,
travels a signed distance $\tau$ along the cuff and returns along the
second seam. The seams approach the cuff from opposite sides and meet
at zero twist. For $0<|\tau|\le x/2$ the cuff segment is embedded.
At $\tau=-x/2$ the sign determines which semicircle to take.
The two seam feet on the $u$-boundary lie on different boundary
circles of the resulting annulus, so the bridge cuts it into a disk.
The bridge has length $2q+|\tau|$ and can be smoothed with arbitrarily
little increase in length while remaining disjoint from the wave.

At zero twist, before straightening the arcs, $\mathsf a$ crosses the
bridge once and misses the wave, while $\mathsf b$ crosses the wave
once and misses the bridge. The point $\mathsf a\cap\mathsf b$ lies
in the complementary disk. With this basepoint the loops are dual
to the bridge and the wave, respectively (Figure~\ref{eff:cut-disk}).
As the twist varies, the wave stays fixed in the cut pants and the
bridge varies continuously with the signed displacement $\tau$.

Straighten the two arcs with endpoints free to move on the
$u$-boundary. Both geodesic arcs meet the boundary orthogonally.
The wave has length at most $2q+x$ and the bridge at most $2q+|\tau|$.
They remain disjoint by the bigon criterion.
Geodesic bigons are impossible, and a half-bigon along the boundary
would be a hyperbolic triangle with two right angles.

Straightening preserves the isotopy class of the disjoint arc system.
Transport the dual loops and their common basepoint with the arcs
as the twist varies and the arcs are straightened. Changing
the path used to compare basepoints conjugates the two generators
simultaneously, leaving cyclic word length unchanged. Since the
complement is a disk, we can read a cyclic word for $v$ from its
successive crossings of the straightened arcs. A crossing of the
bridge gives $\mathsf a^{\pm1}$ and a crossing of the wave gives
$\mathsf b^{\pm1}$. The direction of the crossing determines the sign.

\begin{figure}[htbp]
\centering
\begin{tikzpicture}[x=1cm,y=1cm,>=stealth,font=\small]
  \draw[line width=1.2pt]
    (-2,-.8)--(-1.5,-1.3)
    (1.5,-1.3)--(2,-.8)
    (2,.8)--(1.5,1.3)
    (-1.5,1.3)--(-2,.8);
  \draw[thick] (-2,-.8)--(-2,.8) (2,-.8)--(2,.8);
  \draw[thick,->] (-2,.15)--(-2,.55);
  \draw[thick,->] (2,.15)--(2,.55);
  \node[left] at (-2,0) {bridge};
  \node[right] at (2,0) {bridge};
  \draw[thick,dashed] (-1.5,-1.3)--(1.5,-1.3)
    (-1.5,1.3)--(1.5,1.3);
  \draw[thick,->] (.35,-1.3)--(.8,-1.3);
  \draw[thick,->] (.35,1.3)--(.8,1.3);
  \node[above] at (0,1.3) {wave};
  \node[below] at (0,-1.3) {wave};
  \draw (-2,0)--(2,0) (0,-1.3)--(0,1.3);
  \draw[->] (.35,0)--(1,0) node[midway,above] {$\mathsf a$};
  \draw[->] (0,.15)--(0,.85) node[midway,left] {$\mathsf b$};
  \fill (0,0) circle (1.4pt);
\end{tikzpicture}
\caption{The torus cut open along the bridge and the wave.
Matching arrows on opposite sides indicate the gluing. The horizontal
and vertical segments through the central point become the oriented
loops $\mathsf a$ and $\mathsf b$, respectively. The four corner segments form the boundary
of length $u$.}
\label{eff:cut-disk}
\end{figure}
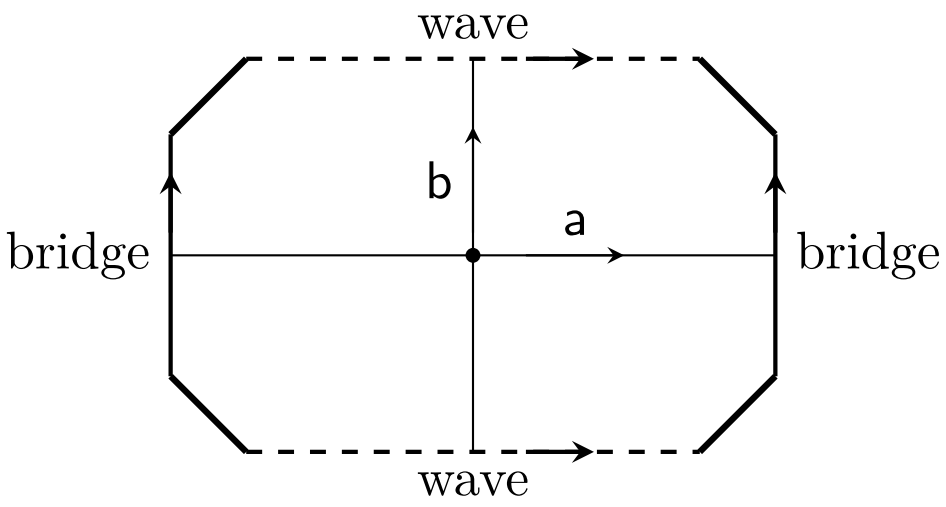

\emph{The boundary collar.}
Put $D=\max\{0,\mathfrak w(u)-2b\}$. The interior geodesic $v$ cannot
lie entirely in the annular collar of the $u$-boundary. From any point
of $v$ inside the collar, follow $v$ in both directions until it first
reaches the outer edge. These two paths have total length at most
$4b$, so one has length at most $2b$. Thus every point of $v$ is at
distance at least $D$ from the boundary.

\emph{Short loops based on $v$.}
We claim that in the closed double every loop of length less than
$h$ based at a point of $v$ is contractible. This will rule out two
crossings between the same two short pieces.

Suppose such a loop is noncontractible. Its underlying primitive
geodesic has length less than $h$. It is simple by
\cite[Theorem~1.3]{ShenWang}, since $h\le1/9$ and
$9h^2e^{h/2}<1$. The two copies of the length-$x$ geodesic and the
$u$-boundary form a pants decomposition of the double. A simple
geodesic different from those cuffs crosses one of them, so its
length is at least $2\mathfrak w(4b)\ge4e^{-2b}>h$. Also $x\ge a_0>h$.
Thus the primitive geodesic must be the $u$-cuff.

The deck transformation of the loop translates by $mu$ for some
integer $m\ge1$. Let $r$ be the distance from a lift of the base
point to its axis and $d$ the displacement of that lift. The axis
projects to the $u$-boundary, so $r\ge D$, while $d<h$ by hypothesis.
The hyperbolic cosine rule in coordinates along the axis gives
\[
 \sinh(d/2)=\cosh r\,\sinh(mu/2)
 \ge e^{-2b}\cosh\mathfrak w(u)\,\sinh(u/2)
 = e^{-2b}\cosh(u/2)\ge h.
\]
Indeed, $\cosh\mathfrak w(u)\le\cosh(D+2b)\le e^{2b}\cosh D$
and $h=3^{-2B_0}\le e^{-2b}$. This contradicts
$\sinh(d/2)<\sinh(h/2)<h$ and proves the claim.
In particular, the injectivity radius of the double along $v$ is
at least $h/2$.

\emph{Counting crossings.}
Both orthogeodesics leave the boundary collar since they are essential
arcs. Trim length $D$ from each end, keeping the new endpoints.
The removed points are at distance less than $D$ from the boundary,
so no intersection with $v$ is lost. By \eqref{eff:collar},
$e^{\mathfrak w(u)}=\coth(u/4)$. The seam formula and $\arcosh z\le\log(2z)$
for $z\ge1$ give
\[
 q\le \log\bigl(2\coth(x/2)\coth(u/4)\bigr)
   \le\mathfrak w(u)+\log(2\coth(a_0/2)).
\]
Since $\mathfrak w(u)-D\le2b$ and $x\le2b$, trimming both ends
removes the only term in the bound that can diverge as $u$ tends to zero.
Using $\coth(a_0/2)=1+2/(e^{a_0}-1)\le1+2/a_0$ and $|\tau|\le x/2$,
we bound the length of each remaining arc by
\[
 2q+x-2D\le 6b+2\log(2+4\cdot3^{B_0})\le C_*.
\]
The last inequality uses $2+4\cdot3^{B_0}\le6\cdot3^{B_0}$ and
$\log 3<\log 6<2$.

Subdivide $v$ and the trimmed arcs into pieces of length at most
$h/3$. We need at most $\lceil12b/h\rceil$ pieces for $v$ and
$\lceil3C_*/h\rceil$ for each arc. Each piece of $v$ meets
each arc piece at most once. Two crossings would form a loop of length at
most $2h/3$ based on $v$, hence a contractible loop by the claim.
Its lift would be a geodesic bigon. Coincident segments are impossible
since the arc reaches the boundary. Assign a crossing at a subdivision
point to one adjacent piece. Counting pairs of pieces for the two arcs
gives \eqref{eff:torus-N}, and cyclic reduction can only shorten the word.
\end{proof}

\emph{The finite list.} To form $\mathcal C_T$,
enumerate the nonempty cyclically reduced torus words of length at
most $N_T$, taking one representative up to rotation and inversion
as for $\mathcal C_P$. Exclude proper powers and the peripheral
commutator class. We first identify the simple classes and then
test for zero geometric intersection with each of them.

\emph{Simplicity.} Choose an orientation of $\alpha\in\mathcal C_T$ and
write its homology vector as $(p,q)$. A simple class must have primitive
homology, so we need only test classes with $\gcd(|p|,|q|)=1$.
For such a vector, use the Euclidean algorithm to construct an
automorphism $\Phi_\alpha$ of $F(\mathsf a,\mathsf b)$ whose induced map on
homology sends $(p,q)$ to $(1,0)$. The Nielsen move
$(\mathsf a,\mathsf b)\mapsto(\mathsf a,\mathsf a^{-k}\mathsf b)$
sends $(p,q)$ to $(p-kq,q)$. We also use interchange of the generators
and, if needed, inversion of $\mathsf a$.
Up to inner automorphisms these moves are induced by Dehn twists and
possibly orientation-reversing symmetries of the torus. In either
case they preserve simplicity and geometric intersection numbers.

A primitive homology vector determines a unique oriented simple class
on a punctured torus \cite[Section~2, first paragraph]{McShaneRivin}. Replacing
the boundary circle by a puncture preserves the nonperipheral simple
classes and their homology vectors. Thus for $\gcd(|p|,|q|)=1$,
$\alpha$ is simple exactly when $\Phi_\alpha(\alpha)$ is conjugate to $\mathsf a$.
For example, $\mathsf{aabAB}$ has homology $(1,0)$ but cyclic length
five, so it is not conjugate to $\mathsf a$ and is not simple.
Write $\mathcal S_T\subset\mathcal C_T$ for the classes that pass this test.

\emph{Zero geometric intersection.} Write $i(\alpha,v)$ for the geometric
intersection number of the classes $\alpha,v$. For $\alpha\in\mathcal S_T$,
apply $\Phi_\alpha$ to both classes and cut along $\mathsf a$. The two
copies of the cut curve generate the fundamental group of the cut
pair of pants. Using the dual path $\mathsf b$ to connect their
basepoints gives, up to conjugacy, the subgroup
\begin{equation}\label{eff:cut-subgroup}
 \langle\mathsf a,\mathsf b\mathsf a\mathsf b^{-1}\rangle
 \subset F(\mathsf a,\mathsf b).
\end{equation}
A loop disjoint from the cut curve lies in the cut surface, and a
boundary loop can be pushed into its interior. Thus $i(\alpha,v)=0$
exactly when $\Phi_\alpha(v)$ is conjugate into this subgroup.

To test this condition, take two vertices with an $\mathsf a$-loop
at each and a single $\mathsf b$-edge from the first to the second,
read as $\mathsf B$ in reverse. Loops based at the first vertex
represent precisely the subgroup in \eqref{eff:cut-subgroup}.
Each letter labels at most one outgoing edge per vertex, so adjacent
inverse letters retrace an edge, even at the ends of a closed path.
Cyclically reduced conjugates differ only by rotation. Thus if
$i(\alpha,v)=0$, any cyclically reduced representative of $\Phi_\alpha(v)$
labels a closed path, possibly based at the second vertex. Conversely,
moving the basepoint to the first vertex conjugates the loop into
the subgroup.

Cyclically reduce $\Phi_\alpha(v)$ and delete all occurrences of
$\mathsf a$ and $\mathsf A$ without any further cancellation.
Since these letters can be read at either vertex, $i(\alpha,v)=0$
exactly when the remaining sequence is empty or alternates between
$\mathsf b$ and $\mathsf B$ and has even length.
In particular, $i(\alpha,\alpha)=0$ since the sequence is empty.

For $\alpha=\mathsf a$ take $\Phi_\alpha$ to be the identity.
Then $\mathsf{aabAB}$ gives $\mathsf{bB}$ and passes the test,
whereas $\mathsf{bbaBBa}$ gives $\mathsf{bbBB}$ and fails it,
even though $\mathsf{bbBB}$ reduces to the empty word.
For a pair, test both words separately with the same $\alpha$.
The paths may start at different vertices.

\emph{Finite filling tests.}
For $v,w\in\mathcal C_T$, let $\chi_b(v)$ be one if $i(\alpha,v)>0$
for every $\alpha\in\mathcal S_T$, and zero otherwise. Define
$\chi_b(v,w)$ similarly, requiring $i(\alpha,v)>0$ or $i(\alpha,w)>0$
for every $\alpha\in\mathcal S_T$. The choice between $v$ and $w$
may depend on $\alpha$.

Suppose the parameters lie in $\mathcal D_b$ and each selected
geodesic has length at most $b$. By Lemma~\ref{eff:torus-cutoff},
$\mathcal S_T$ contains every essential nonperipheral simple class
of length at most $4b$. Lemma~\ref{eff:witness} therefore shows that
the two tests detect individual and joint filling on this window.
A filling union is connected by the argument in Lemma~\ref{eff:short-mark}.

For $Y=Y(u,x,\tau)$ with $(u,x,\tau)\in\mathcal D_b$,
write $\widetilde T_H(Y)$ and $\widetilde E_H(Y;u)$ for the sums
in \eqref{eq:torus-pair-kernel}--\eqref{eq:torus-mark-kernel} before
integration over $\mathcal M_{1,1}(u)$, with $s=u$ in the second sum.
The list $\mathcal S_T$ also contains every class counted by $n_{2b}(Y)$.
For $\operatorname{supp}H\subset W_b$ we obtain
\begin{align}
 n_{2b}(Y)&=\sum_{\alpha\in\mathcal S_T}\1_{\{\ell_\alpha(Y)\le2b\}},
 \label{eff:finite-mark}\\
 \widetilde T_H(Y)&=\sum_{\substack{v,w\in\mathcal C_T\\v\ne w}}
       \chi_b(v,w)H(\ell_v(Y),\ell_w(Y)),\nonumber\\
 \widetilde E_H(Y;u)&=\sum_{v\in\mathcal C_T}\chi_b(v)H(\ell_v(Y),u).
 \label{eff:finite-torus-kernels}
\end{align}
Here $n_{2b}(Y)\ge1$ because the marked geodesic $\mathsf a$ has length $x\le2b$.

\begin{proposition}[Torus integrals with finite sums]\label{eff:omission}
For bounded Borel $H$ supported in $W_b$ we have
\begin{equation}\label{eff:retained-formulas}
 \begin{split}
 \Pi_3(H)&=\frac1{16\pi^2}
 \int_{\mathcal D_b}\frac{\widetilde T_H(Y)}{n_{2b}(Y)}
 uS(u)\,\dd u\,\dd x\,\dd\tau,\\
 M_6(H)&=\frac1{16\pi^2}
 \int_{\mathcal D_b}\frac{\widetilde E_H(Y;u)}{n_{2b}(Y)}
 uS(u)\,\dd u\,\dd x\,\dd\tau .
 \end{split}
\end{equation}
Formula~\eqref{eff:retained-formulas} requires no lower cutoff on $u$.
\end{proposition}

\begin{proof}
In \eqref{eq:Pi} and \eqref{eq:mixed}, apply \eqref{eff:mark-partition}
to the integrands defining $T_H(u)$ and $E_H(u;u)$. Multiplying
$1/(8\pi^2)$ by the factor $1/2$ in \eqref{eff:mark-partition}
gives $1/(16\pi^2)$.
By the argument after \eqref{eff:retained-domain} we may restrict
both integrals to $\mathcal D_b$. Substituting
\eqref{eff:finite-mark}--\eqref{eff:finite-torus-kernels} gives
\eqref{eff:retained-formulas}. The sum defining $\widetilde T_H$ already includes
both $(v,w)$ and $(w,v)$, so no further factor of two is needed.
\end{proof}

\subsection{Trace identities and length collisions}
\label{sec:trace-identities}

To prove Theorem~\ref{thm:collisions}, we determine when two distinct
interior classes have equal lengths throughout the parameter space
of $\Pi_i$.
In this subsection and the next,
$X,Y,Z$ denote the traces of $A,B,AB$, respectively, for
$A,B\in\mathrm{SL}_2(\mathbb C)$. We evaluate $\mathsf a,\mathsf b$
at $A,B$, so the inverse letters $\mathsf A,\mathsf B$ evaluate
to $A^{-1},B^{-1}$. Each word $w$ has a universal trace polynomial
$p_w\in\Z[X,Y,Z]$ satisfying $\operatorname{tr}w(A,B)=p_w(X,Y,Z)$
for all such $A,B$. For $U,V\in\mathrm{SL}_2(\mathbb C)$ we use
\begin{equation}\label{eff:trace-recursion}
 A^{-1}=XI-A,\quad B^{-1}=YI-B,\quad
 \operatorname{tr}(UV)+\operatorname{tr}(UV^{-1})
       =\operatorname{tr}U\operatorname{tr}V.
\end{equation}
To compute $p_w$, first eliminate inverse letters by \eqref{eff:trace-recursion}.
By cyclicity of the trace we may treat the first and last letters as
adjacent. Whenever two adjacent letters agree, use Cayley--Hamilton to
replace $A^2$ by $XA-I$ or $B^2$ by $YB-I$. Each resulting word is shorter. Any remaining word
of length at least two alternates cyclically and hence is a power of
$AB$ up to rotation. The traces $t_j=\operatorname{tr}((AB)^j)$ satisfy
$t_0=2$, $t_1=Z$ and $t_{j+1}=Zt_j-t_{j-1}$ for $j\ge1$.
See \cite[Theorem~A and Section~2.2]{Goldman09}.

Trace is invariant under conjugation and inversion. For the hyperbolic
holonomies considered here, the length of $w$ is $2\arcosh(|p_w|/2)$.
Thus at a given metric the lengths of $v,w$ agree exactly when
$p_v^2-p_w^2=0$.

For an ordinary pair of pants, start with lifts for which all three
peripheral traces are negative \cite[Theorem~4.1.1]{Goldman09}.
Replacing $A,B$ by $-A,-B$ makes $X,Y$ positive and leaves $Z$
negative. The trace domain is
\begin{equation}\label{eff:pants-traces}
 X=2\cosh(r_1/2)>2,\qquad Y=2\cosh(r_2/2)>2,\qquad
 Z=-2\cosh(r_3/2)<-2.
\end{equation}
For a self-glued pair of pants substitute $Y=X$ before comparing
the trace polynomials. The independent coordinates are $X>2$ and $Z<-2$.

For the identity test on a one-holed torus, use the marking of
Section~\ref{sec:torus-marking} with $u,x>0$ and $\tau\in\R$.
Write $k=\operatorname{tr}[A,B]$ for the signed trace of the boundary
commutator. With $K_0>0$ the trace coordinates satisfy
\begin{align}
 K_0^2&=1+\frac{\cosh^2(u/4)}{\sinh^2(x/2)},&
 X&=2\cosh(x/2),\nonumber\\
 Y&=2K_0\cosh(\tau/2),&
 Z&=2K_0\cosh((x+\tau)/2),\label{eff:torus-traces}\\
 k(X,Y,Z)&=X^2+Y^2+Z^2-XYZ-2=-2\cosh(u/2).\nonumber
\end{align}
These formulas follow, for example, from the determinant-one matrices
\[
 A=\begin{pmatrix}e^{x/2}&0\\0&e^{-x/2}\end{pmatrix},\qquad
 B(\tau)=\begin{pmatrix}
 K_0e^{\tau/2}&J_0e^{\tau/2}\\
 J_0e^{-\tau/2}&K_0e^{-\tau/2}
 \end{pmatrix},\qquad J_0^2=K_0^2-1.
\]
Here $A$ represents the simple geodesic of length $x$ and $B(0)$ its perpendicular
dual, of length $2\arcosh K_0$ at zero twist
\cite[Proposition~3.1]{ALPS}. Choose the sign of the twist so that
$B(\tau)=A^{\tau/x}B(0)$, where $A^{\tau/x}$ translates by signed
distance $\tau$ along the axis of $A$.
To invert the trace map, first recover $x=2\arcosh(X/2)$.
With $s=\sinh(x/2)$ and $D=(Z-XY/2)/s$, we have
\begin{equation}\label{eff:trace-inverse}
 D=2K_0\sinh(\tau/2),\quad
 K_0=\tfrac12\sqrt{Y^2-D^2},\quad
 \tau=2\operatorname{artanh}(D/Y),\quad
 \cosh(u/4)=s\sqrt{K_0^2-1}.
\end{equation}
Thus the map is injective for $u,x>0$. The Jacobian determinant
of $(Y,Z)$ with respect to $(u,\tau)$ at fixed $x$ is $2K_0(K_0)_u s$.
Expanding the full determinant along the first row multiplies this
minor by $-s$. Hence
\begin{equation}\label{eff:trace-jacobian}
 2K_0(K_0)_u=\frac{\sinh(u/2)}{4s^2},\qquad
 \det\frac{\partial(X,Y,Z)}{\partial(u,x,\tau)}
       =-\frac14\sinh(u/2)\ne0.
\end{equation}
By \eqref{eff:trace-jacobian} the trace map on $u,x>0$, $\tau\in\R$,
has open image. A polynomial vanishing on this image must therefore
vanish identically in all three variables.

\pagebreak[3]
\begin{lemma}[Trace identities for the three parameter spaces]\label{eff:actual-identities}
Fix two distinct interior classes $v,w$. If the corresponding polynomial
identity below holds, their lengths agree throughout the parameter
space. Otherwise the equality set is Lebesgue-null in the independent
parameters. For $\Pi_3$ this assertion concerns $(u,x,\tau)$ jointly,
with $u$ varying.
\begin{equation}\label{eff:identity-tests}
 \begin{array}{ll}
 \Pi_1,\Pi_3:&p_v(X,Y,Z)=p_w(X,Y,Z),\\
 \Pi_2:&p_v(X,X,Z)=p_w(X,X,Z).
 \end{array}
\end{equation}
\end{lemma}

\begin{proof}
For ordinary and self-glued pants, \eqref{eff:pants-traces} gives
smooth changes of variables in three and two dimensions,
respectively. For tori use \eqref{eff:trace-jacobian}. In each
case the parameter measure is absolutely continuous in the trace
coordinates.

Length equality is equivalent to $p_v^2=p_w^2$ at the given point.
If this is a polynomial identity, then $p_v=\pm p_w$ in the relevant
polynomial ring. At $A=B=I$ every word has trace $2$, even after
the substitution $Y=X$. This algebraic evaluation at $(2,2,2)$
excludes the minus sign.

A nonzero polynomial has a Lebesgue-null zero set. Expand it in the
last variable. By induction the common zero set of the coefficients
is null, and on every other fiber there are only finitely many roots.
The claim follows by Fubini's theorem. Apply this to $p_v^2-p_w^2$
and take the countable union over all pairs for which the polynomial
is nonzero. The resulting set remains null under restriction and
multiplication of the measure by bounded Borel weights. In particular,
$n_{2b}\ge1$ on the unfolded domains of \eqref{eff:mark-partition},
so the weight $1/n_{2b}$ preserves joint nullity as $u$ varies.
\end{proof}

\begin{proposition}[The local mixed terms give no mass to the diagonal]\label{eff:mixed-null}
We have
$M_1|_\Delta=M_2|_\Delta=M_3|_\Delta=M_6|_\Delta=0$,
and the same holds for their transposes.
\end{proposition}

\begin{proof}
Every interior class on a pair of pants fills it, so
$2\ell_w\ge r_1+r_2+r_3$. For $M_2$ this gives
$\ell_w(t,t,u)\ge t+u/2>t$ at every metric.

For each of $M_1,M_3,M_6$, it suffices to exclude a polynomial identity
by evaluating at one metric in the full parameter domain, regardless of
the length window. For $M_1$ the perimeter bound at $(1,1,1)$ gives
$\ell_w>r_1$, so $p_w^2-X^2$ is not identically zero. For $M_3$, taking
$t=u=1$ gives $\ell_w>u$, so $p_w(X,X,Z)^2-Z^2$ is not identically zero.
For $M_6$, take $u=x=1$, $\tau=0$. By Lemma~\ref{eff:witness},
a class that fills the torus crosses the
chosen simple geodesic of length $x=1$. Its length is therefore at
least $2\mathfrak w(1)>1=u$. Hence $p_w^2-k^2$ is not identically zero.
The zero-set argument of Lemma~\ref{eff:actual-identities} applies to
each word. Taking the countable union over words proves the result.
\end{proof}

\begin{proof}[Proof of Theorem~\ref{thm:collisions}]
The terms $K_{\cc}(x,y)\,\dd x\,\dd y$ and $\Sym\mathcal S_{\mathrm{in}}$
are absolutely continuous and give no diagonal mass. By
Proposition~\ref{eff:mixed-null} the mixed terms also vanish on $\Delta$.
Hence $\kappa_1|_\Delta=(\Pi_1+\Pi_2+\Pi_3)|_\Delta$. Its pushforward
under $\iota^{-1}$ is the nonnegative locally finite measure $c$ in
\eqref{eq:collision-formula}. Lemma~\ref{eff:actual-identities} gives
the trace criterion.

Section~\ref{sec:exact-collisions} gives $\E_g C_\varphi=\kappa_g(H_\varphi)$
and $\|H_\varphi\|_\infty=\|\varphi\|_\infty$. Applying the total variation
bound \eqref{eq:connected-TV} to $H_\varphi$ gives
\eqref{eq:collision-asymptotic}.
\end{proof}

\hypertarget{eff-null-lengths}{\emph{Null sets of lengths.}}
Let $A\subset(0,b]$ be a Lebesgue-null Borel set and put
$E=(A\times(0,b])\cup((0,b]\times A)$. For $g\ge3$,
\hyperlink{ana-absolute-continuity}{absolute continuity of $\mu_g$}
in Section~\ref{sec:one-point-expansion} gives $\mu_g(A)=0$.
Almost surely no counted geodesic has length in this fixed set $A$.
Thus both $\nu_g$ and $\mu_g\otimes\mu_g$ vanish on $E$.
By \eqref{eq:connected-TV},
\[
 |\kappa_1|(E)\le\|\kappa_1-g\kappa_g\|_{\TV(W_b)}\longrightarrow0.
\]
Hence $|\kappa_1|$ vanishes on both coordinate strips over $A$.
Since $\iota(A)\subset E$, \eqref{eq:collision-formula} also gives
$c(A)=0$. Thus $c$ is absolutely continuous.

For the diagonal part of $\Pi_3$, the next lemma allows us to test
one representative for filling among all classes with the same
trace polynomial.

\pagebreak[3]
\begin{lemma}[Filling and trace equivalence on a one-holed torus]
\label{eff:common-filling}
Two interior classes on a one-holed torus with the same universal
trace polynomial have the same geometric intersection number with
every essential nonperipheral simple closed curve on the torus.
They fill jointly if and only if each fills individually.
\end{lemma}

\begin{proof}
Fix an essential nonperipheral simple closed curve $\alpha$ on the
torus and choose a simple dual curve $\beta$ with $i(\alpha,\beta)=1$.
Embed the torus in its closed genus-two double. In a doubled metric,
the geodesic representatives of the torus classes are also geodesics
in the double. Their geometric intersection numbers are therefore
the same on both surfaces.

Now let $h$ be an arbitrary marked hyperbolic metric on the double.
Lift the holonomies of the two free generators of the torus group
to $\mathrm{SL}_2(\R)$. Since the trace identity is universal, the
two classes $v,w$ satisfy $\ell_h(v)=\ell_h(w)$ for every such $h$.
Writing $v=v_0^m$ and $w=w_0^n$ with primitive roots in the double
and $m,n>0$, we obtain
$m\ell_h(v_0)=n\ell_h(w_0)$.

Take marked metrics $h_j\to[\alpha]$ in Thurston's compactification
of the Teichm\"uller space of the double. Divide the last equality
for $h=h_j$ by $\ell_{h_j}(\beta)$ and pass to the limit.
Since $i(\alpha,\beta)=1$, the length-ratio formula
\cite[Theorem~5.2]{Leininger} gives
\[
 i(v,\alpha)=m\,i(v_0,\alpha)=n\,i(w_0,\alpha)=i(w,\alpha),
\]
where intersections are counted with multiplicity.
Thus $v$ and $w$ have zero intersection with exactly the same
essential nonperipheral simple classes. By Lemma~\ref{eff:witness},
the pair fills precisely when this common set is empty, which is
also the criterion for each class to fill individually.
\end{proof}

\subsection{Finite trace integrals and rational enclosures}
\label{sec:trace-integrals}

\emph{Collision integrals.}
Fix a rational $b>0$. For a bounded Borel function $\varphi$
supported in $(0,b]$, write
\[
 c_P(\varphi)=\Pi_1(H_\varphi),\qquad
 c_{\sg}(\varphi)=\Pi_2(H_\varphi),\qquad
 c_T(\varphi)=\Pi_3(H_\varphi).
\]
Thus $c=c_P+c_{\sg}+c_T$. By Lemma~\ref{eff:actual-identities},
pairs with different trace polynomials in \eqref{eff:identity-tests}
have equal lengths only on a null set. We therefore partition
$\mathcal F_P$ by equality of $p_w(X,Y,Z)$ for ordinary pants
and of $p_w(X,X,Z)$ for self-glued pants. Denote the two partitions
by $\mathcal B_P$ and $\mathcal B_{\sg}$, respectively. For tori
let $\mathcal B_T$ be the partition of $\mathcal C_T$ by equality
of $p_w(X,Y,Z)$.

Each block $G$ contains $|G|(|G|-1)$ ordered pairs of distinct
classes before the filling test. Write $p_G$ for its common
polynomial evaluated at the current trace coordinates.
For $i\in\{P,\sg,T\}$ put
\[
 J_i=\sum_{G\in\mathcal B_i}|G|(|G|-1)\,d_i(G)\,
       \varphi\bigl(2\arcosh(|p_G|/2)\bigr),
 \qquad
 d_i(G)=\begin{cases}
  1 & i=P,\sg,\\
  \chi_b(v_G)& i=T,
 \end{cases}
\]
where $v_G$ is any member of a torus block $G$.
By Lemma~\ref{eff:common-filling}, the members of $G$ have the same
intersection number with each $\alpha\in\mathcal S_T$. Thus
$\chi_b(v,w)=\chi_b(v_G)$ for all distinct $v,w\in G$.
When the common length is at most $b$, this tests joint filling
on $\mathcal D_b$. Otherwise $\varphi$ vanishes.

Let $\Omega_T$ be the trace image of $\mathcal D_b$. On all of
$\R^3$ define
\[
 N(X,Y,Z)=\sum_{\alpha\in\mathcal S_T}
             \1_{\{|p_\alpha(X,Y,Z)|\le2\cosh b\}}.
\]
On $\Omega_T$, \eqref{eff:finite-mark} and \eqref{eff:trace-inverse}
give $N=n_{2b}\ge1$. Changing variables in \eqref{eq:Pi} for pants
and \eqref{eff:retained-formulas} for tori gives
\begin{align}
 c_P(\varphi)&=\frac1{6\pi^2}
       \int_{X,Y>2,\,Z<-2}J_P\,\dd X\,\dd Y\,\dd Z,
 \label{eff:collision-integrals}\\
 c_{\sg}(\varphi)&=\int_{X>2,\,Z<-2}w_{\sg}(X)J_{\sg}\,\dd X\,\dd Z,
 &w_{\sg}(X)&=\frac{\arcosh(X/2)}{2\pi^2\sqrt{X^2-4}},\nonumber\\
 c_T(\varphi)&=\frac1{2\pi^2}
       \int_{\Omega_T}\frac{J_T}{N}\,\dd X\,\dd Y\,\dd Z.
 \nonumber
\end{align}
For pants use $rS(r)\dd r=2\dd(2\cosh(r/2))$. Since
$Z=-2\cosh(r_3/2)$, the third cuff gives $r_3S(r_3)\dd r_3=2\,|dZ|$
as an equality of positive measures. The repeated cuff of length $t$
contributes $t\dd t=4\arcosh(X/2)\dd X/\sqrt{X^2-4}$ once.
For tori \eqref{eff:trace-jacobian} gives
$uS(u)/\left|\det\frac{\partial(X,Y,Z)}
{\partial(u,x,\tau)}\right|=8$ even as $u$ tends to zero.
The prefactor is therefore $8/(16\pi^2)=1/(2\pi^2)$.

\begin{lemma}[Bounded trace domain]\label{eff:trace-chart}
Put $X_0=2\cosh(a_0/2)$, $X_1=2\cosh b$,
and $k_0=-2\cosh(2b)$. Then
\begin{equation}\label{eff:semialgebraic-domain}
 \Omega_T=\{X_0\le X\le X_1,\ k_0\le k(X,Y,Z)<-2,
                    \ Y\le Z<(X-1)Y\}.
\end{equation}
It lies in a bounded box with rational endpoints. In particular,
\begin{equation}\label{eff:trace-box}
 0<Y,Z\le 2(1+2\cdot3^{B_0}/a_0)3^{2B_0}.
\end{equation}
\end{lemma}

\begin{proof}
By \eqref{eff:trace-inverse}, $D/Y=\tanh(\tau/2)$, so
for fixed $x$ the ratio $Z/Y=X/2+s\tanh(\tau/2)$ increases strictly
with $\tau$.
Since $s\tanh(x/4)=X/2-1$, the included endpoint $\tau=-x/2$
gives $Z=Y$ and the excluded endpoint $\tau=x/2$ gives $Z=(X-1)Y$. Conversely, set $x=2\arcosh(X/2)$.
For $X>2$, the inequalities $Y\le Z<(X-1)Y$ give $(X-2)Y>0$.
Thus $Y>0$ and
\[
 -\tanh(x/4)\le D/Y<\tanh(x/4).
\]
Equation~\eqref{eff:trace-inverse} now determines a unique $\tau\in[-x/2,x/2)$.
The identity $Y^2-D^2=(X^2-2-k)/s^2$ gives
$s^2(K_0^2-1)=(2-k)/4>1$, so the same formulas recover a unique
$u>0$. The strict inequality $k<-2$ excludes the face $u=0$.
The lower bound $k\ge k_0$ gives $u\le4b$, and the bounds on $X$
give $a_0\le x\le2b$.

Finally, $\sinh(a_0/2)\ge a_0/2$ and $\cosh b\le3^{B_0}$ give
$K_0\le1+2\cdot3^{B_0}/a_0$. The arguments of $\cosh$ in
\eqref{eff:torus-traces} have absolute value at most $3b/2$ in the
formulas for $Y,Z$, proving \eqref{eff:trace-box}. Together with
$X\le2\cdot3^{B_0}$ this gives a box with rational endpoints.
\end{proof}

\emph{Rectangle integrals.}
Let $R=I\times J$ with $I,J$ intervals in $(0,b]$. For $\Pi_i(R)$
we sum over all ordered pairs of distinct classes, including those
in different trace blocks. For such pairs on the torus we need the
joint filling test $\chi_b(v,w)$. Two simple curves that meet once
fill the torus together although neither fills it alone.

Table~\ref{eff:trace-density-table} gives the weights for the eleven
terms involving word sums. We integrate over the domains
in \eqref{eff:collision-integrals} with respect to $\dd X\,\dd Y\,\dd Z$
for ordinary pants and tori and $\dd X\,\dd Z$ for self-glued pants.
A trace argument $q$ represents length $2\arcosh(|q|/2)$.
The cuff entries $-Z$ and $-k$ are the magnitudes of the signed
traces in \eqref{eff:pants-traces} and \eqref{eff:torus-traces}.

\begin{table}[!htb]
\centering
\begin{tabular}{lll}
\toprule
Measure & Weight per summand & Trace arguments up to sign \\
\midrule
$\Pi_1$ & $1/(6\pi^2)$ & $p_v,p_w$ \\
$M_1$ & $1/(2\pi^2)$ & $p_v,X$ \\
$\Pi_2$ & $w_{\sg}(X)$ & $p_v,p_w$ \\
$M_2$ & $w_{\sg}(X)$ & $p_v,X$ \\
$M_3$ & $w_{\sg}(X)$ & $p_v,-Z$ \\
$\Pi_3$ & $\chi_b(v,w)/(2\pi^2N)$ on $\Omega_T$ & $p_v,p_w$ \\
$M_6$ & $\chi_b(v)/(2\pi^2N)$ on $\Omega_T$ & $p_v,-k$ \\
\bottomrule
\end{tabular}
\caption{Integration weights and ordered trace arguments.
Use $\mathcal F_P$ for pants and $\mathcal C_T$ for tori.
Set $Y=X$ in $\Pi_2,M_2,M_3$. In each $\Pi$ row sum over ordered
pairs of distinct classes $v,w$. In each $M$ row sum over $v$ with
the cuff second. Including the transpose gives
$M(I\times J)+M(J\times I)$.}
\label{eff:trace-density-table}
\end{table}
By Lemma~\ref{geom:perimeter} every cuff of a contributing pair of pants
has length at most $4b$. Take $B_P=2\cdot3^{2B_0}>2\cosh(2b)$ and
use the rational boxes $[2,B_P]^2\times[-B_P,-2]$ and
$[2,B_P]\times[-B_P,-2]$. Their boundary faces have measure zero.

With $v=\arcosh(X/2)$, the weight $w_{\sg}$ has the continuous extension
\begin{equation}\label{eff:repeated-edge}
 w_{\sg}(X)=\frac{v}{4\pi^2\sinh v},\qquad
 w_{\sg}(2)=\frac1{4\pi^2}.
\end{equation}
It decreases, since $\sinh v-v\cosh v<0$ for $v>0$.

\pagebreak[3]
\begin{proposition}[Rational enclosures]\label{eff:enclosures}
Let $R=I\times J$, where $I,J$ are intervals with positive rational
endpoints. Given $R$ and rational $\varepsilon>0$, an algorithm returns
rationals $L\le U$ such that $L\le\kappa_1(R)\le U$ and $U-L\le\varepsilon$.
The same holds for $c(I)$.
The algorithm also applies to finite rational linear
combinations of rectangle indicators for $\kappa_1$ and of interval
indicators for $c$.
\end{proposition}

\begin{proof}
By the \hyperlink{eff-null-lengths}{null-set argument} after the proof
of Theorem~\ref{thm:collisions}, $|\kappa_1|$ gives zero mass to
the sides of a rectangle and $c$ gives zero mass to points.
We may therefore take $R=[a_1,b_1]\times[a_2,b_2]$.

\emph{Word lists and polynomial identities.}
Choose rational $b\ge\max(b_1,b_2)$. Compute the lists
$\mathcal F_P,\mathcal C_T,\mathcal S_T$ and the filling tests once,
before subdividing any box. For collisions form the blocks by
comparing the integer coefficients of the trace polynomials exactly.

\emph{Interval tests.}
For each summand let $(q_1,q_2)$ be the ordered trace arguments in
its row of Table~\ref{eff:trace-density-table}. On each subbox, for
$i=1,2$, we enclose the indicator of
\begin{equation}\label{eff:thresholds}
 [2\cosh(a_i/2)]^2\le q_i^2\le[2\cosh(b_i/2)]^2.
\end{equation}
For $N$ we test $p_\alpha^2\le(2\cosh b)^2$. These comparisons use
only polynomials in the trace coordinates, so we need never evaluate
a length outside the geometric domain. Use $1$ or $0$ if the
condition is certified true or false throughout the subbox, and
$[0,1]$ otherwise.

Apply the same rule to the six inequalities in
\eqref{eff:semialgebraic-domain}, respecting the strict endpoints.
The subbox lies in $\Omega_T$ if all six are certified true. One
certified failure excludes it. In all remaining cases use $[0,1]$
for the domain indicator. On the entire enclosing box
use $\1_{\Omega_T}/\max(1,N)$. This equals $1/N$ on $\Omega_T$ and
is defined even where $N=0$.

\emph{Computable constants.}
Rational Taylor sums with a geometric tail bound enclose $\cosh$.
For $t>0$, use the series for
$\log t=2\operatorname{artanh}((t-1)/(t+1))$ and rational bisection
for square roots to enclose $\arcosh$ on $[1,\infty)$.
For $\pi$ apply the alternating arctangent series to
$\pi=16\arctan(1/5)-4\arctan(1/239)$.
For $w_{\sg}$, monotonicity and the limiting value in
\eqref{eff:repeated-edge} give convergent endpoint bounds even on a
cell touching $X=2$.

\emph{Subdivision and summation.}
Subdivide each rational box dyadically. At level $d$, enclose the
constants and the endpoint values of $w_{\sg}$ in rational intervals
of width at most $2^{-d}$. Evaluate the polynomials by rational interval
arithmetic. Let $N_-$ count the short-curve tests certified true and
$N_+$ those not certified false.
Then
\[
 \frac1{\max(1,N_+)}\le \frac1{\max(1,N)}
       \le\frac1{\max(1,N_-)}.
\]
Combine these bounds with those for the indicators and densities.
Intersect the enclosure of each individual summand in
Table~\ref{eff:trace-density-table} with $[0,1]$ before applying
any multiplicity. This is valid by \eqref{eff:repeated-edge}, the
constant weights in the table and $1/\max(1,N)\le1$. Multiply the
resulting intervals by the multiplicities and the exact rational
subbox volumes, then sum.

\emph{Convergence and stopping rule.}
Only finitely many polynomials $q_1,q_2,p_\alpha$ occur in the tests,
and the thresholds use only $t\in\{a_1,b_1,a_2,b_2,2b\}$.
At $(2,2,2)$ every word trace equals $2$ and $k=2$. Thus $q^2=4$
there for every trace argument, including $-Z$ and $-k$, also
after setting $Y=X$. Since $t>0$, the polynomial
$q^2-[2\cosh(t/2)]^2$ is nonzero. Each boundary in
\eqref{eff:semialgebraic-domain} also lies in the zero set of a
nonzero polynomial. The finite union of these zero sets is Lebesgue-null.

Fix a point outside this union. As the mesh and the widths of the
constant enclosures tend to zero, the polynomial enclosures on any
subbox containing the point shrink to the corresponding values.
Every comparison there is eventually decided, and the bounds on the
continuous weights converge. Thus the lower and upper step functions
for each summand converge almost everywhere to the same value.
Both are bounded by one on a box of finite volume. By dominated
convergence and finiteness of the lists, the sum of the integrated
widths tends to zero, even if some subboxes still meet a threshold
at every level.

At each level include the elementary terms $K_{\cc}\,\dd x\,\dd y$
and $\Sym\mathcal S_{\mathrm{in}}$ in the enclosure $[L,U]$ for the sum.
Their densities in \eqref{eq:Kcc} and \eqref{eq:Sin} are continuous
on the positive rectangle. For $z>0$ we enclose $\sinh z$ using
$\sqrt{\cosh^2 z-1}$ after intersecting the interval for $\cosh z$
with $[1,\infty)$. The same subdivision gives convergent interval
sums for these terms. Use signed interval arithmetic for $K_{\cc}$,
without intersecting with $[0,1]$. Stop when the width of the
combined enclosure is at most $\varepsilon$. The convergence just
proved guarantees termination.

For $c(I)$ take $\varphi=\1_I$ in \eqref{eff:collision-integrals}
and use one interval test per block.

For a finite rational linear combination, omit zero coefficients
and return $[0,0]$ if all coefficients vanish.
For the remaining $r$ terms $\lambda_j\1_{R_j}$, enclose each mass to
width at most $\varepsilon/(r|\lambda_j|)$. Multiply each
interval by $\lambda_j$, reversing its endpoints if $\lambda_j<0$,
and add the intervals. For $c$, use intervals $I_j$ in place of
rectangles $R_j$.
\end{proof}

\begin{proof}[Completion of the proof of Theorem~\ref{thm:effective}]
Proposition~\ref{eff:pants-cutoff} gives finite sums for the eight
terms on pairs of pants in \eqref{eq:Qlocal}. Proposition~\ref{eff:omission}
does the same for the three terms $\Pi_3+\Sym M_6$. The remaining
two terms are given by \eqref{eq:Sin} and its transpose. Proposition~\ref{eff:enclosures} gives the required
rational enclosures for $\kappa_1(R)$ and $c(I)$.
\end{proof}

\section{Short geodesics and repeated lengths}\label{sec:analytic-examples}

For \(0<b<2\arsinh 1\), the first correction \(\kappa_1\) has a
strictly negative density on \(W_b\). The diagonal part of \(\kappa_1\)
determines the collision measure \(c\) by \eqref{eq:collision-formula}.
We show that \(c\) has support \([L_1,\infty)\), where
\(L_1=2\arcosh 3=4\arsinh 1\). Below \(L_2=2\arcosh 5\), pairs
of figure-eights account for the entire collision density. Even in
this range, a single torus can carry several such pairs. This
explains why the probability of a repeated length and the expected
number of unordered pairs of equal length can differ at first order.

\subsection{The density of \texorpdfstring{\(\kappa_1\)}{κ₁} near the origin}

Recall from \eqref{eq:m0} that \(S(x)=\sinh(x/2)/(x/2)\) and
\(C(x)=\cosh(x/2)\) for \(x>0\).

\begin{proposition}[Negative density for short lengths]
\label{examples:negative-connected}
For every \(0<b<2\arsinh 1\), the restriction of \(\kappa_1\)
to \(W_b\) is absolutely continuous with strictly negative density
\begin{equation}\label{examples:short-density}
 \frac{d\kappa_1}{dx\,dy}
 =\frac{xy}{16\pi^2}
 \left\{S(x)+S(y)-8S(x)S(y)\bigl(C(x)C(y)+1\bigr)\right\}.
\end{equation}
In particular,
\begin{equation}\label{examples:negative-bound}
 \kappa_1(W_{1/4})\le-\frac7{8192\pi^2}<0.
\end{equation}
\end{proposition}

\begin{proof}
Every nonsimple primitive geodesic has length at least
\(L_1\) \cite[Lemma~6.1(i)]{Rudnick23}. The same bound holds on pants
and one-holed tori by passing to the double as in
Lemma~\ref{geom:primitive-transfer}. Thus all primitive geodesics
of length at most \(b\) are simple. For two distinct intersecting
simple closed geodesics of lengths \(\ell_1,\ell_2\), the collar
lemma and \eqref{eff:collar} give
\(\sinh(\ell_1/2)\sinh(\ell_2/2)\ge1\). Since \(\sinh^2(b/2)<1\),
geodesics in distinct unoriented classes in this range are disjoint.

A pair of pants has no simple closed geodesic in its interior, so
\(\Pi_1,\Pi_2,M_1,M_2,M_3\) vanish on \(W_b\).
On a one-holed torus a simple closed geodesic cannot fill by itself,
and two disjoint geodesics have disconnected union.
Thus \(M_6\) and \(\Pi_3\) also vanish, as do the transposes of all
four mixed terms by symmetry of \(W_b\).
In \(\mathcal S_{\mathrm{in}}\), however, a simple interior geodesic
is paired with the torus boundary without any filling requirement.
It follows from \eqref{eq:coeff-relations} and \eqref{eq:Qlocal} that
on \(W_b\)
\[
 \kappa_1=K_{\cc}(x,y)\,dx\,dy+\Sym\mathcal S_{\mathrm{in}}.
\]
By \eqref{eq:Sin}, the two orders give the density
\(xy\{S(x)+S(y)\}/(16\pi^2)\). Adding \eqref{eq:Kcc} yields
\eqref{examples:short-density}.

For \(x,y>0\), one has \(S(x),S(y),C(x),C(y)\ge1\), and therefore
\[
 S(x)+S(y)\le2S(x)S(y),\qquad C(x)C(y)+1\ge2.
\]
Consequently, on \(W_b\) the density in \eqref{examples:short-density}
satisfies
\[
 \frac{d\kappa_1}{dx\,dy}
 \le-\frac{7xy}{8\pi^2}S(x)S(y)
 \le-\frac{7xy}{8\pi^2}<0.
\]
Integration gives \(\kappa_1(W_b)\le-7b^4/(32\pi^2)\).
At \(b=1/4\) this yields \eqref{examples:negative-bound}.
\end{proof}

\pagebreak[3]
\subsection{Support and density of the collision measure}\label{sec:onset}

On \(P(t,t,u)\) consider the two figure-eights that wind around the
\(u\)-boundary and one or the other of the two \(t\)-boundaries.
Write \(L(t,u)\) for their common length. By \eqref{eq:figure-length}
below, this length ranges over \((L_1,\infty)\). For fixed \(L>L_1\),
the possible lengths \(t\) of the identified cuff form an interval
\((0,T(L))\). Counting both orders in \(\Pi_2\), this pair contributes
\(\rho_8(L)\,\dd L\) to \(c\), where
\begin{equation}\label{eq:initial-density}
 T(L)=2\arcosh\!\left(\frac{C(L)}3\right),\qquad
 \rho_8(L)=\frac{\sinh(L/2)}{8\pi^2}
               \int_0^{T(L)}\frac{t}{C(t)}\,\dd t .
\end{equation}
Set \(\rho_8(L)=0\) for \(L\le L_1\).

\pagebreak[3]
\begin{proposition}[Support and initial density of the collision measure]\label{examples:positive-collisions}
The measure \(c\) is absolutely continuous with support
\([L_1,\infty)\). Its density equals \(\rho_8\) almost everywhere
on \((0,L_2)\) and is strictly larger than \(\rho_8\) almost everywhere
on \((L_2,\infty)\). As \(s\downarrow0\),
\begin{equation}\label{eq:onset}
 c((L_1,L_1+s])=\frac{s^2}{3\pi^2}+O(s^3).
\end{equation}
\end{proposition}

\begin{proof}
Absolute continuity follows from the \hyperlink{eff-null-lengths}{null-set
argument} after the proof of Theorem~\ref{thm:collisions}.

\emph{The two figure-eights.}
Choose peripheral generators \(\mathsf a,\mathsf b\) around the two
\(t\)-boundaries of \(P(t,t,u)\) so that the third oriented boundary
represents \(\mathsf d=(\mathsf{ab})^{-1}\). As in
Section~\ref{sec:exact-collisions}, the two words are
\(\mathsf{aab}=\mathsf a\mathsf d^{-1}\) and
\(\mathsf{abb}=\mathsf d^{-1}\mathsf b\). Each figure-eight winds in
opposite directions around its two boundary circles. The hyperelliptic
involution of the resulting one-holed torus exchanges the two copies
of the identified cuff and hence the two figure-eights
\cite[proof of Lemma~2.8]{Anderson}.

The homology vectors \((2,1)\) and \((1,2)\) have coprime coordinates.
Neither is a multiple of \((1,0)\), \((0,1)\) or \((1,1)\), and they
are neither equal nor opposite. Thus the classes are primitive,
nonperipheral and distinct up to inversion. By the
\hyperlink{eff-pants-filling}{filling argument} in the proof of
Proposition~\ref{eff:pants-cutoff}, the geodesics intersect and
together fill the pants. The argument of Lemma~\ref{geom:primitive-transfer}
shows that they remain primitive and distinct after gluing.

In the coordinates \eqref{eff:pants-traces} put \(X=Y=2C(t)\) and
\(V=-Z=2C(u)\). The traces \(XZ-Y\) and \(YZ-X\) from
\eqref{eff:trace-recursion} both reduce to \(-X(V+1)\).
This is an instance of Horowitz's observation on exchanging
generators of equal trace \cite[discussion after Example~5.2, p.~643]{Horowitz}.
Taking absolute values, we find that the common length \(L(t,u)\)
satisfies Rivin's identity \cite[(16) and the discussion following it]{Rivin}
\begin{equation}\label{eq:figure-length}
 C(L(t,u))=C(t)(V+1),\qquad V=2C(u).
\end{equation}

By \eqref{eq:Pi}, the two orders of each equal-length pair in
\(\Pi_2\) together have weight
\[
 \frac{tuS(u)}{8\pi^2}\,\dd t\,\dd u
 =\frac{t}{4\pi^2}\,\dd t\,\dd V .
\]
For the two figure-eights, \eqref{eq:figure-length} gives
\(2\,\dd V=\sinh(L/2)\,\dd L/C(t)\) at fixed \(t\).
The condition \(V>2\) is equivalent to \(L>L_1\) and \(0<t<T(L)\).
Integrating in \(t\) gives \eqref{eq:initial-density}. Equivalently,
with \((\ell_1,\ell_2)=(u,t)\) in the notation of
\cite[(7.8) and proof of Lemma~7.4]{AMI}, we have
\(\rho_8=(4\pi^2)^{-1}\operatorname{Int}^{\rm tor}_1[1]\).
Thus \(c\ge\rho_8(L)\,\dd L\) as measures.

\emph{Why only this pair contributes to the density below \(L_2\).}
By Shen \cite[Definition~1.1, Theorem~1.2 and the observation following it]{Shen},
a closed geodesic with at least two self-intersections, counted with
multiplicity, has length at least \(L_2\). Doubling gives the same bound
for interior primitive geodesics on pants and one-holed tori.
Thus every nonsimple primitive geodesic of length less than \(L_2\)
has exactly one transverse double point.

Neither a simple closed geodesic nor a figure-eight can fill a
one-holed torus by itself. The regular neighborhood of a figure-eight
is a pair of pants, since each lobe uses adjacent half-edges at the
crossing. If the geodesic filled the torus, the
complement of this neighborhood would consist of disks and boundary
annuli. Both the neighborhood and the torus have Euler characteristic
\(-1\), so there could be no disks. The only remaining component
would be the annulus at the torus boundary, which can meet just one
of the three boundary circles of the neighborhood.

By Lemma~\ref{eff:actual-identities}, only pairs with a trace identity
contribute to the diagonal of \(\Pi_3\). Each member of such a filling pair
must itself fill the torus by Lemma~\ref{eff:common-filling}.
Thus \(\Pi_3\) gives no diagonal mass below \(L_2\).

On a pair of pants the only candidates are the three figure-eights
\cite[remark after (2.3) in Section~2.4]{HeShenWuXue}.
Their traces, up to sign, are \(XY-Z,\ XZ-Y,\ YZ-X\).
No two agree up to sign as polynomials on ordinary pants.
When \(Y=X\) and \(Z=-V\), their magnitudes are
\(X^2+V,\ X(V+1),\ X(V+1)\). The first two differ by
\((X-1)(X-V)\), which vanishes only on the null set \(t=u\).
Thus for \(t\ne u\) exactly one unordered pair among the three
figure-eights on \(P(t,t,u)\) has equal lengths.
Hence \(c=\rho_8(L)\,\dd L\) on \((0,L_2)\).
Since \(c\ge\rho_8(L)\,\dd L\) everywhere and \(\rho_8(L)>0\)
for \(L>L_1\), the support of \(c\) is \([L_1,\infty)\).

\emph{Mass near \(L_1\).}
As \(s\downarrow0\), we have \(C(L_1+s)=3+\sqrt2\,s+O(s^2)\).
For \(T=T(L_1+s)\), using \(C(T)=1+T^2/8+O(T^4)\) and
\(\int_0^T t/C(t)\,\dd t=T^2/2+O(T^4)\) in \eqref{eq:initial-density} gives
\[
 T^2=\frac{8\sqrt2}{3}s+O(s^2),\qquad
 \rho_8(L_1+s)=\frac{2s}{3\pi^2}+O(s^2).
\]
Integration gives \eqref{eq:onset}.

\emph{Additional pairs above \(L_2\).}
The first pair in \eqref{eq:additional-pairs} suffices to show that
the density exceeds \(\rho_8\) almost everywhere above \(L_2\).
We use both pairs to bound \(c([4,5])\) from below.
By \eqref{eff:trace-recursion},
\[
 p_{\mathsf a^2\mathsf b^{-1}}=X(XY-Z)-Y,\qquad
 p_{\mathsf a^2\mathsf d^{-1}}=(X^2-1)Z-XY.
\]
Interchanging the first two cuffs takes the class of \(v\) to that
of \(w\) in each row. In the second row, swapping the generators
takes \(\mathsf a^2\mathsf d^{-1}=\mathsf a^3\mathsf b\) to
\(\mathsf b^3\mathsf a\), a cyclic rotation of
\(\mathsf b^2\mathsf{ab}=\mathsf b^2\mathsf d^{-1}\).
Setting \(Y=X\) and \(Z=-V\) gives
\begin{equation}\label{eq:additional-pairs}
 \begin{array}{ccl}
 v&w&\lvert p_v\rvert=\lvert p_w\rvert\\[2pt]
 \mathsf a^2\mathsf b^{-1}&\mathsf b^2\mathsf a^{-1}&X(X^2+V-1)\\
 \mathsf a^2\mathsf d^{-1}&\mathsf b^2\mathsf d^{-1}&(X^2-1)V+X^2
 \end{array}
\end{equation}
The word \(\mathsf a^2\mathsf b^{-1}\) in the first row appears
in the list of candidates for \(k=2\) in
\cite[Section~5.3, p.~25]{ParlierVoXu}.
The homology vectors in the first column are \((2,-1)\) and
\((3,1)\). Those in the second have the coordinates interchanged.
Together with \((2,1)\) and \((1,2)\), these vectors distinguish all
six classes up to inversion and exclude powers and peripheral classes.
As for the figure-eights, the
\hyperlink{eff-pants-filling}{filling argument} in
Proposition~\ref{eff:pants-cutoff} applies to each pair, and the
argument of Lemma~\ref{geom:primitive-transfer} shows that the six
classes remain primitive and distinct after gluing.

For fixed \(t>0\) the common length \(L\) in the first row satisfies
\[
 2C(L)=X(X^2+V-1),\qquad \frac{dV}{dL}=\frac{\sinh(L/2)}{X}>0.
\]
The condition \(V>2\) becomes \(X(X^2+1)<2C(L)\).
As \(t\downarrow0\), the left side tends to \(10=2C(L_2)\).
For every \(L>L_2\) the inequality therefore holds on an open
interval of positive \(t\). Changing variables in \(t\,\dd t\,\dd V/(4\pi^2)\)
and integrating in \(t\) gives a positive additional density for each
such \(L\). Since the remaining contributions are nonnegative,
\(dc/dL>\rho_8\) almost everywhere on \((L_2,\infty)\).
\end{proof}

\paragraph*{A lower bound for \(c([4,5])\).}
We prove \(c([4,5])>11/(10\pi^2)\) by retaining three unordered
pairs in \(\Pi_2\), each counted in both orders. The remaining
terms in \eqref{eq:collision-formula} are nonnegative. We first
estimate the figure-eight contribution and then show that the two
rows of \eqref{eq:additional-pairs} together contribute at least
\(1/(16\pi^2)\).
Write \(q_i=C(i)\) for \(i=4,5\). We use the elementary bounds
\[
 3<q_4<3+\frac{2/3}{1-2/15}=\frac{49}{13},
 \qquad
 q_5>\sum_{k=0}^4\frac{(5/2)^{2k}}{(2k)!}>\frac{49}{8}.
\]
Indeed, starting with \(2^4/4!\), the ratio of consecutive terms
in the series for \(\cosh 2\) is at most \(2/15\).

\emph{The figure-eight contribution.}
For \(q>3\) put
\(\Phi(q)=\pi^2\int_0^{2\arcosh q}\rho_8(L)\,\dd L\).
By \eqref{eq:figure-length}, for fixed \(t\) we integrate over
\(2<V\le q/C(t)-1\). This interval has length
\((q/C(t)-3)_+\), where \(z_+=\max\{z,0\}\). Setting \(r=\tanh(t/4)\)
and using \(C(t)=(1+r^2)/(1-r^2)\), we obtain
\[
 \Phi(q)=\frac14\int_0^\infty t\left(\frac{q}{C(t)}-3\right)_+\,\dd t
 =4\int_0^1\bigl(q-3-(q+3)r^2\bigr)_+
       \frac{\operatorname{artanh}r}{1-r^4}\,\dd r.
\]
For \(0\le r<1\), the coefficient of \(q\) inside the positive
part is \(1-r^2>0\). Subtracting the positive part at \(q_4\) from
that at \(q_5\) therefore gives a nonnegative function of \(r\).
In the integral for \(\Phi(q_5)-\Phi(q_4)\) we may thus use
\[
 \frac{\operatorname{artanh}r}{1-r^4}
 \ge \left(r+\frac{r^3}{3}+\frac{r^5}{5}\right)(1+r^4)
 \ge r+\frac{r^3}{3}+\frac65r^5
 \qquad(0\le r<1).
\]
Put \(h=h(q)=(q-3)/(q+3)\) and \(D(q)=(q+3)h^2=(q-3)^2/(q+3)\).
For \(j=0,1,2\) we have
\[
 4(q+3)\int_0^{\sqrt h}(h-r^2)r^{2j+1}\,\dd r
 =\frac{2D(q)h^j}{(j+1)(j+2)}.
\]
Integrating the polynomial lower bound in \(r\) against the weight
in \(\Phi(q)\) gives \(D(q)B(q)\), where \(B(q)=1+h(q)/9+h(q)^2/5\).
Since \(D(q_4)>0\) and \(B\) is increasing,
\[
 \Phi(q_5)-\Phi(q_4)\ge D(q_5)B(q_5)-D(q_4)B(q_4)
 \ge \bigl(D(q_5)-D(q_4)\bigr)B(q_5).
\]
Both \(h\) and \(D\) increase on \(q>3\), so the bounds on
\(q_4,q_5\) give \(h(q_5)>1/3\) and
\(D(q_5)-D(q_4)>625/584-25/286>49/50\).
Substituting these bounds in the preceding inequality gives
\[
 \Phi(q_5)-\Phi(q_4)>
 \frac{49}{50}\left(1+\frac1{27}+\frac1{45}\right).
\]

\emph{The two additional pairs.}
For each row of \eqref{eq:additional-pairs} we exhibit a triangle
on which the common length lies in \([4,5]\). In this estimate write
\(x=X-2\) and \(y=V-2\). At \(x=0\) the trace magnitudes are \(10+2y\)
and \(10+3y\). They reach \(49/4<2q_5\) at \(y=9/8\) and \(y=3/4\),
respectively. With these vertical intercepts, a common horizontal
intercept of \(1/7\) suffices for both rows. We take
\[
 \mathcal T_j=\{0<x<1/7,\quad 0<y<a_j(1-7x)\},
 \qquad a_1=\frac98,\quad a_2=\frac34.
\]
Both trace magnitudes increase in each variable and extend to the
value \(10\) at the origin. On the sloping sides of the respective
triangles they are
\[
 \frac{49}{4}-\frac{13x}{8}-\frac{15x^2}{8}+x^3,\qquad
 \frac{49}{4}-\frac{3x}{4}-\frac{69x^2}{4}-\frac{21x^3}{4}.
\]
Both expressions are at most \(49/4\), since \(x^3\le x^2/7\)
on the first edge and all nonconstant terms on the second are
nonpositive. As \(2q_4<10<49/4<2q_5\), each pair has common length
in \([4,5]\) on its triangle.

The weight for each pair is \(t\,\dd t\,\dd V/(4\pi^2)\).
Since \(\dd X=\sinh(t/2)\,\dd t\), \(\tanh(t/2)\le t/2\) and
\(X\le 2+1/7=15/7\) on either triangle, we have
\[
 \frac{t\,\dd t}{4}=\frac{t}{4\sinh(t/2)}\,\dd x
 \ge\frac{\dd x}{X}\ge\frac7{15}\,\dd x.
\]
Since the two rows count distinct pairs, we may add their
contributions even where the triangles overlap. Each triangle has
area \(a_j/14\), so the two pairs contribute at least
\(\frac{7}{15\pi^2}\frac{a_1+a_2}{14}=\frac{1}{16\pi^2}\).
Adding the figure-eight contribution
\((\Phi(q_5)-\Phi(q_4))/\pi^2\) gives
\begin{equation}\label{eq:quantitative}
 c([4,5])>\frac1{\pi^2}
 \left\{\frac{49}{50}\left(1+\frac1{27}+\frac1{45}\right)
       +\frac1{16}\right\}
 >\frac{11}{10\pi^2}>\frac{11}{100},
\end{equation}
where the expression in braces equals \(11/10+31/54000\) and the
last inequality uses \(\pi^2<10\).

Equations \eqref{eq:quantitative} and \eqref{examples:negative-bound}
give the bounds in \eqref{eq:analytic-signs}, and
\eqref{eq:collision-formula} identifies \(c([4,5])\) with the positive
mass of \(\kappa_1\) on \(\iota([4,5])\).

\subsection{Collision counts and the probability of a repeated length}\label{sec:collision-probability}

In \eqref{eq:quantitative} we added contributions from different
pairs even when they occurred on the same torus. In the first-order
coefficient for the probability of a repeated length, each such
torus counts only once.

Let \(Y\) be a pair of pants or a one-holed torus and let
\(I\subseteq(0,\infty)\) be a bounded Borel set. Recall from
Section~\ref{sec:exact-collisions} that \(D_I(Y)\) counts ordered pairs
of distinct nonsimple primitive unoriented geodesics in the interior
of \(Y\) with a common length in \(I\). On a torus we count the
pairs from \(\Pi_2\) and \(\Pi_3\) together, with no cut distinguished.
In \(\Pi_2\) both geodesics are disjoint from the same essential
nonperipheral simple closed geodesic. In \(\Pi_3\) they jointly
fill the torus.

Define a measure \(\Lambda\) on the disjoint union of the two moduli
spaces with variable boundary lengths and unlabeled boundaries.
For nonnegative Borel \(F\), put
\begin{equation}\label{eq:subsurface-measure}
\begin{aligned}
 \Lambda(F)
 &=\frac1{48\pi^2}\int F(P(\mathbf r))S_3(\mathbf r)\,d\lambda_3\\
 &\quad+\frac1{8\pi^2}\int_0^\infty uS(u)
     \int_{\mathcal M_{1,1}(u)}F(Y)\,d\omega_{1,1}(Y)\,du .
\end{aligned}
\end{equation}
In the first integral \(\mathbf r\) ranges over all ordered triples
of positive lengths as in \eqref{eq:lambda3}. Since \(F\) ignores the
boundary labels, the coefficient includes the factor \(1/6\) for their
permutations. In the second integral \(d\omega_{1,1}\) already accounts
for the torus involution by \eqref{eq:torus-normalization}.

\begin{theorem}[Collision counts and probabilities]\label{thm:probability}
Fix $b>0$. As $g\to\infty$, uniformly over Borel sets $I\subseteq(0,b]$
and all $A\subseteq\{1,2,\ldots\}$,
\[
 \mathbb P_g(C_I\in A)=g^{-1}\Lambda\{D_I\in A\}+O_b(g^{-2}).
\]
In particular, with $p(I)=\Lambda\{D_I>0\}$,
\[
 \mathbb P_g(C_I>0)=g^{-1}p(I)+O_b(g^{-2}).
\]

The measure $c$ satisfies $c(I)=\Lambda(D_I)$.
Put $L_*=2\arcosh(3\sqrt2)$. Then $p(I)\le c(I)/2$, with strict
inequality precisely when $I\cap(L_*,\infty)$ has positive Lebesgue
measure. In particular, ${0<p([4,5])<c([4,5])/2}$.
\end{theorem}

\begin{proof}
\emph{Counting subsurfaces.}
For $g\ge3$, sum over the embedded pairs of pants and one-holed
tori in $X$ that have geodesic boundary and connected complement.
Count each image $Y$ once.

Each nonsimple primitive geodesic in the interior of such a $Y$
determines $Y$ uniquely (see
\hyperlink{geom-single-curve}{\emph{Recovering a subsurface from one curve}}
after Proposition~\ref{geom:cut-record}).
In particular, when its record has a repeated cuff, identifying the
two copies of that cuff recovers the whole torus.

For fixed $I$, let $N_I$ count the subsurfaces $Y$ with $D_I(Y)>0$
and let $D$ be the total number of ordered pairs counted on them.
Thus
\[
 N_I=\sum_Y\1_{\{D_I(Y)>0\}},\qquad D=\sum_Y D_I(Y).
\]
By uniqueness and the finiteness of the set of geodesics of length
at most $b$ on $X$, only finitely many terms are nonzero.

On marked charts $D_I$ is a countable sum of Borel functions.
The bound preceding \eqref{geom:fixed-genus-domination} gives
$D_I(Y)\le(205e^b)^2$ for both types of subsurface.
If $D_I(Y)>0$, choose a geodesic $\gamma$ from a counted pair.
As in Section~\ref{sec:one-point-expansion}, apply the perimeter
argument of Lemma~\ref{geom:perimeter} to $\gamma$ alone.
The perimeter of $Y$ is at most $2\ell_\gamma\le2b$. If the record of
$\gamma$ has a repeated cuff of length $t$, the cut pair of pants
satisfies $2t+u\le2\ell_\gamma$, where $u$ is the torus boundary length.

Since $0\notin A$, the two tests $F=D_I$ and $F=\1_{\{D_I\in A\}}$
both vanish for perimeter greater than $2b$ and are bounded uniformly
in $I$ and $A$.
Apply the \hyperlink{geom-subsurface-unfolding}{unfolding formula}
for a distinguished subsurface in Section~\ref{sec:graph-symmetries}
to $\E_g\sum_Y F(Y)$.
For a torus the graph has just one edge and no nontrivial
automorphism.
The factors $S_3(\mathbf r)/(48\pi^2)$ and $S(u)/(8\pi^2)$
in \eqref{eq:subsurface-measure} are replaced, respectively, by
\[
 \frac{V_{g-2,3}(\mathbf r)}{6V_g}\qquad\text{and}\qquad
 \frac{V_{g-1,1}(u)}{V_g}.
\]
The shifts $(d,n)=(2,3)$ and $(1,1)$ both give $2d-n=1$.
By Lemma~\ref{ana:fixed-shift} with $B=2b$, these ratios differ
from $g^{-1}$ times the corresponding factors in
\eqref{eq:subsurface-measure} by $O_b(g^{-2})$ uniformly on the
perimeter range. The measures $d\lambda_3$ and $uV_{1,1}(u)\,du$
have finite mass there. Integration therefore gives, uniformly in
$I$ and $A$,
\[
 \E_g\sum_Y F(Y)=g^{-1}\Lambda(F)+O_b(g^{-2}).
\]

\emph{Pairs from distinct subsurfaces.}
Geodesics chosen from different contributing subsurfaces may have
different lengths. We therefore use the estimate for omitted pairs
before centering. For $g$ sufficiently large, let $R_b$ count all
ordered pairs of distinct geodesics with length vector in $W_b$
omitted from the families defining $\nu_g^{\rm ret}$ in
Proposition~\ref{ana:genus-sum}.
By \eqref{ana:positive-omission},
\[
 \E_g R_b=(\nu_g-\nu_g^{\rm ret})(W_b)=O_b(g^{-2}).
\]
We claim that almost surely
\[
 N_I(N_I-1)\le R_b,\qquad 0\le C_I-D\le R_b.
\]

For each $Y$ with $D_I(Y)>0$, choose one geodesic from a pair counted
by $D_I(Y)$. An ordered pair of distinct subsurfaces gives an ordered
pair of chosen geodesics with lengths in $(0,b]$. This map is injective
even if the subsurfaces overlap, since each chosen geodesic determines
its subsurface. The only retained families allowing two nonsimple
geodesics are those of $\Pi_1,\Pi_2,\Pi_3$ in Table~\ref{ana:endpoint-table}. In each, both geodesics
determine the same subsurface, namely the whole torus in the case of
$\Pi_2$. Thus all $N_I(N_I-1)$ pairs from distinct subsurfaces are omitted.

\emph{Retained collisions involving a simple geodesic.}
Lemma~\ref{geom:primitive-transfer} and uniqueness give $D\le C_I$.
Every retained collision in $I$ between nonsimple geodesics is counted
in $D$. It remains to show that the expected number of retained
collisions in $(0,b]$ involving a simple geodesic is zero.

For disjoint simple geodesics the two lengths are separate integration
variables. In the exterior terms the exterior length is a separate
variable. In both cases equality holds on a null set. For the local
mixed terms apply Proposition~\ref{eff:mixed-null}. The interiors
of pairs of pants contain no simple closed geodesics, which excludes
$\Pi_1$ and $\Pi_2$. In $\Pi_3$, outside the exceptional set of
Lemma~\ref{eff:actual-identities}, equality of lengths implies a trace
identity. Since the pair fills the torus, both geodesics must then
fill it individually by Lemma~\ref{eff:common-filling}. Neither can
be simple.

After the cuff identifications, the exact formula
\eqref{geom:unfolding-formula} uses the same cuff coordinates and
WP measures on the selected pieces. The cuff lengths have a joint
density, and the complementary volumes multiply these measures by
finite weights. Thus the exceptional sets remain null at finite
genus. Almost surely there is no retained collision involving a
simple geodesic anywhere in $(0,b]$. On this event,
$0\le C_I-D\le R_b$ simultaneously for all Borel $I\subseteq(0,b]$.

\emph{The count distribution.}
Taking expectations gives $\E_g C_I-\E_g D=O_b(g^{-2})$.
Apply \eqref{eq:collision-asymptotic} with $\varphi=\1_I$ and compare
the coefficient of $g^{-1}$ with that in the unfolding formula for
$F=D_I$. This gives $c(I)=\Lambda(D_I)$.

For the distribution we have, almost surely,
\[
 \left|\1_{\{C_I\in A\}}-\sum_Y\1_{\{D_I(Y)\in A\}}\right|\le R_b.
\]
Indeed, if $N_I\le1$, the sum equals $\1_{\{D\in A\}}$ since $0\notin A$.
The two indicators can differ only if $|C_I-D|\ge1$, and
$|C_I-D|\le R_b$. If $N_I\ge2$, the left side is at most
$N_I\le N_I(N_I-1)\le R_b$. Taking expectations and applying the unfolding
formula for $F=\1_{\{D_I\in A\}}$ proves the asserted asymptotic
uniformly in $I$ and $A$. Taking $A=\{1,2,\ldots\}$ gives the
probability of a repeated length.

\emph{The threshold for two unordered pairs.}
Each unordered pair contributes twice, so $D_I$ is even and
\[
 \frac{c(I)}2-p(I)=\frac12\int_{\{D_I>0\}}(D_I-2)\,\dd\Lambda\ge0.
\]
The inequality is strict exactly when $\Lambda\{D_I\ge4\}>0$.
The condition $D_I\ge4$ requires two unordered pairs, whose lengths
may coincide. We will construct tori with two distinct repeated
lengths in $I$ when $I\cap(L_*,\infty)$ has positive Lebesgue
measure. This will also prove nonadditivity of $p$.

\emph{At most one pair up to \(L_*\).}
Suppose first that $I\subseteq(0,L_*]$. Since $L_*<L_2$, each
geodesic in a pair counted by $D_I$ is a figure-eight by Shen's
bound in the proof of Proposition~\ref{examples:positive-collisions}.
By the trace argument there, collisions on ordinary pants and
collisions between figure-eights that jointly fill a torus occur
only on $\Lambda$-null sets.
If two figure-eights do not jointly fill the torus,
Lemma~\ref{eff:witness} gives an essential nonperipheral simple
closed geodesic disjoint from both. Cutting along it places them in $P(t,t,u)$.

For a fixed cut, the difference $(X-1)(X-V)$ of the trace
magnitudes in the proof of Proposition~\ref{examples:positive-collisions}
shows that the third figure-eight has a different length unless
$t=u$. The lift of
$\Lambda$ to a marked chart has a smooth positive density in the
Fenchel--Nielsen coordinates $(t,u,\tau)$, so $t=u$ holds on a null
set. There are only countably many isotopy classes of cuts. Thus,
outside a single null set, each cut contributes at most one unordered
figure-eight pair, of length $L(t,u)$.

If $L(t,u)\le L_*$, then \eqref{eq:figure-length} gives
$C(t)\le 3\sqrt2/(2C(u)+1)<\sqrt2$ since $u>0$.
Thus $t<2\arsinh 1$. Distinct essential nonperipheral
simple closed geodesics on a one-holed torus intersect, so the collar
inequality permits at most one such cut. Hence $D_I\le2$ almost
everywhere. The same conclusion holds if $E=I\cap(L_*,\infty)$
is Lebesgue-null, since $\int D_E\,\dd\Lambda=c(E)=0$ by absolute
continuity and therefore $D_E=0$ almost everywhere.

\emph{Two distinct repeated lengths.}
Conversely, suppose $I\cap(L_*,\infty)$ has positive Lebesgue
measure and choose a density point $s$ of this set with $s>L_*$.
On the marked torus in \eqref{eff:torus-traces}, let $x$ be the
length of the chosen simple geodesic and $y=y(u,x,\tau)$ the length
of its simple dual. Cutting along each in turn gives figure-eight
pairs of lengths $L(x,u)$ and $L(y,u)$. At zero twist,
\[
 \sinh(x/2)\sinh(y/2)=\cosh(u/4).
\]
Along the zero-twist family $x=y=2\arsinh\sqrt{\cosh(u/4)}$,
both simple lengths tend to $2\arsinh 1$ as $u\downarrow0$.
This limiting value is the common length of the two simple geodesics
in the extremal configuration on the once-punctured torus described
by Gauglhofer and Parlier
\cite[Section~2, pp.~6--7]{GauglhoferParlier}. By
\eqref{eq:figure-length}, the common figure-eight length
$L(x,u)=L(y,u)$ increases continuously and strictly from $L_*$
to infinity as $u$ increases from zero. Choose the torus where
this length equals $s$.

Keep $\tau=0$ and now vary $x$ and $u$ independently. Differentiating
the zero-twist identity and then evaluating at $x=y$ gives
\[
 y_x=-1,\qquad y_u=\frac{\sinh(u/4)}{2\sinh(x/2)\cosh(y/2)}>0.
\]
Write $a=L_t(x,u)$ and $d=L_u(x,u)$, both positive by
\eqref{eq:figure-length}. The twist is the third coordinate on both
sides of the change of variables. Expanding along the last row
$(0,0,1)$ leaves the minor with rows $(a,d)$ and $(-a,d+a y_u)$.
Hence
\[
 \det\frac{\partial(L(x,u),L(y,u),\tau)}{\partial(x,u,\tau)}
 =a(2d+a y_u)>0 .
\]
By the inverse function theorem, the two figure-eight lengths
$L(x,u),L(y,u)$ and the twist $\tau$ give local coordinates on the
space of marked tori.

Choose an open interval $J$ about $s$ and $\delta>0$ such that the
coordinate image contains $J^2\times(-\delta,\delta)$. Since $s$ is a
density point, $I\cap J$ has positive measure. Removing the diagonal
leaves a set of positive volume
\[
 \bigl((I\cap J)^2\setminus\Delta\bigr)\times(-\delta,\delta).
\]
The lift of $\Lambda$ has a smooth positive density in these
coordinates. Since the projection to moduli is locally a quotient
by a finite group, the corresponding marked tori project to a set of
positive $\Lambda$-measure. Each such torus carries two distinct
repeated lengths in $I$. Each length contributes at least two
ordered pairs, so $D_I\ge4$. This proves the strict inequality.

For $I=[4,5]$, the bounds on $q_4,q_5$ in
Section~\ref{sec:onset} give
\[
 \cosh 2<49/13<3\sqrt2<49/8<\cosh(5/2).
\]
Thus $4<L_*<5$, so $\Lambda\{D_I\ge4\}>0$ and $0<p(I)<c(I)/2$.
\end{proof}

\paragraph*{Nonadditivity of \(p\).}
For $b>L_*$ choose $s\in(L_*,b)$. In the preceding coordinate
construction take $J\subseteq(L_*,b)$. For disjoint nonempty
open intervals $I_1,I_2\subseteq J$,
the product $I_1\times I_2\times(-\delta,\delta)$ gives a set of tori
of positive $\Lambda$-measure with collisions in both intervals.
Since $D_{I_1\cup I_2}=D_{I_1}+D_{I_2}$,
\[
 p(I_1)+p(I_2)-p(I_1\cup I_2)=\Lambda\{D_{I_1}>0,\ D_{I_2}>0\}>0.
\]

\section*{Declaration of AI use}
\addcontentsline{toc}{section}{Declaration of AI use}
The author used ChatGPT (OpenAI), Gemini (Google), and Kimi K3.1 Pro
(Moonshot AI) in developing and reviewing mathematical arguments,
revising the exposition, and performing computational checks of
selected estimates.

\end{document}